\documentclass[10pt,reqno]{amsart}
\usepackage[margin=1.7 cm]{geometry}

\usepackage{latexsym, amsmath, amssymb,amsthm,amsopn,amsfonts}
\usepackage{version}

\usepackage{epsfig,graphics,color,graphicx,graphpap}
\graphicspath{{figures/}}
\usepackage{subfigure}
\usepackage{mathtools, mathrsfs}
\usepackage{todonotes}
\usepackage[font=footnotesize,labelfont=bf]{caption}
\usepackage[noadjust]{cite}

\definecolor{skyblue}{rgb}{0.85,0.85,1}

\definecolor{mitch}{rgb}{0.98,0.9,1}

\newcommand{\Ncr}{N_{\rm{cr}}}
\newcommand{\cncr}{\mathcal{N}_{\rm{cr}}}

\newcommand{\Nsm}{N_{\mathrm{s}}^-}
\newcommand{\Nsp}{N_{\mathrm{s}}^+}
\newcommand{\Nspm}{N_{\mathrm{s}}^\pm}
\newcommand{\Na}{N_{\mathrm{a}}}
\newcommand{\Tp}{T_{\rm{period}}}
\newcommand{\ffd}{F_{\rm{FD}}}
\newcommand{\gfd}{G_{\rm{FD}}}
\newcommand{\Bsym}{B_{\rm{sym}}}
\newcommand{\Bas}{B_{\rm{asym}}}
\newcommand{\Bsymt}{\tilde{B}_{\rm{sym}}}
\newcommand{\Bast}{\tilde{B}_{\rm{asym}}}

\newcommand{\stric}{L_t^\infty H_x^1 \cap L_t^4L_x^\infty}

\usepackage[colorlinks=true,backref=page,citecolor=red,linkcolor={blue}]{hyperref}
\usepackage[capitalise,nameinlink]{cleveref}

\newcommand{\RR}{{\mathbb R}}

\newcommand{\tR}{{\tilde R}}

\newcommand{\HH}{{\mathcal H}}

\newcommand{\sgn}{\operatorname{sgn}}

\renewcommand{\Re}{\mathop{\rm Re}\nolimits}
\renewcommand{\Im}{\mathop{\rm Im}\nolimits}

\newcommand{\dom}{\operatorname{dom}}

\theoremstyle{plain}
\newtheorem{thm}{Theorem}
\newtheorem{prop}{Proposition}[section]

\newtheorem{lem}[prop]{Lemma}
\newtheorem{hypo}[prop]{Hypothesis}

\AddToHook{env/hypo/begin}{\crefalias{prop}{hypo}}
\AddToHook{env/cor/begin}{\crefalias{prop}{cor}}
\AddToHook{env/lem/begin}{\crefalias{prop}{lem}}

\theoremstyle{definition}
\newtheorem{rem}[prop]{Remark}
\newenvironment{remark}
{\pushQED{\qed}
	\rem}
{\popQED%
	\endrem}

\numberwithin{equation}{section}

\AddToHook{env/remark/begin}{\crefalias{prop}{remark}}
\AddToHook{env/defn/begin}{\crefalias{prop}{defn}}

\crefname{appendix}{Appendix}{Appendices}
\Crefname{appendix}{Appendix}{Appendices}
\crefname{hypo}{Hypothesis}{Hypotheses}
\Crefname{hypo}{Hypothesis}{Hypotheses}

\crefname{thm}{Theorem}{Theorems}
\crefname{prop}{Proposition}{Propositions}
\crefname{cor}{Corollary}{Corollaries}
\crefname{lem}{Lemma}{Lemmas}
\crefname{hypo}{Hypothesis}{Hypotheses}
\crefname{remark}{Remark}{Remarks}
\crefname{rem}{Remark}{Remarks}
\crefname{defn}{Definition}{Definitions}

\newcommand{\p}{\partial}

\usepackage{amsxtra}

\newcommand{\de}[2]{\frac{d #1}{d #2 }} 
\newcommand{\e}{\varepsilon}
\newcommand{\Om}{\Omega}

\newcommand{\f}{\frac}
\newcommand{\im}{\implies}
\newcommand{\lam}{\lambda}
\newcommand{\al}{\alpha}
\newcommand{\be}{\beta}
\newcommand{\Lt}{{L_t^\infty}}

\newcommand{\C}{\mathbb{C}}
\newcommand{\R}{\mathbb{R}}

\newcommand{\cL}{\mathcal{L}}
\newcommand{\cM}{\mathcal{M}}
\newcommand{\cN}{\mathcal{N}}
\newcommand{\cO}{{\mathcal O}}

\newcommand{\cR}{\mathcal{R}}

\usepackage{epstopdf}
\title
[Coupled-mode reductions in the cubic-quintic NLS with a double-well potential]
{Coupled-mode reductions in the cubic-quintic NLS with a double-well potential}

\author[M. Curran]
{Mitchell Curran\textsuperscript{1,2,*}}

\author[R. Marangell]
{Robert Marangell\textsuperscript{2}}

\author[J. Marzuola]
{Jeremy L. Marzuola\textsuperscript{3}}

\author[Y. Muda]
{Yuslenita Muda\textsuperscript{4}}

\author[H. Susanto]
{Hadi Susanto\textsuperscript{5}}

\makeatletter
\let\originalsetauthors\@setauthors
\renewcommand{\@setauthors}{%
	\originalsetauthors
	\begin{center}
		\vspace{4pt}\footnotesize
		\textsuperscript{1}Department of Mathematics and Statistics,
		Auburn University, Auburn, AL 36849, USA. \\[1.5pt]
		\textsuperscript{2}School of Mathematics and Statistics,
		University of Sydney, Sydney 2006, Australia. \\[1.5pt]
		\textsuperscript{3}Department of Mathematics,
		University of North Carolina at Chapel Hill, NC 27599, USA. \\[1.5pt]
		\textsuperscript{4}Department of Mathematics, 
		Faculty of Science and Technology, Universitas Islam Negeri Sultan Syarif Kasim, Pekanbaru, 28293, Riau, Indonesia.\\[1.5pt]
		\textsuperscript{5}Department of Mathematics, Khalifa University, PO Box 127788, Abu Dhabi, United Arab Emirates. \\[1.5pt]
		\textsuperscript{*}Corresponding author.
	\end{center}
}
\makeatother

\thanks{MC would like to acknowledge support from the Australian Research Council under grant ARC DP210101102, the Simons Foundation through grant MP-TSM-00002897, as well as NSF grants DMS-2510344 and DMS-2418900. RM would like to acknowledge support from the Australian Research Council under grant ARC DP260100112. YM thanks MoRA (Ministry of Religious Affairs) Scholarship of the Republic of Indonesia for partial financial support. JLM was supported, in part, by NSF Applied Math Grant DMS-1312874 and NSF CAREER Grant DMS-1352353. }

\thanks{\emph{Emails}: {mtc0076@auburn.edu}, {robert.marangell@sydney.edu.au}, {marzuola@email.unc.edu},  {yuslenita.muda@uin-suska.ac.id}, {hadi.susanto@ku.ac.ae}.}



\date{\today}

\begin{document}
	
	\begin{abstract}
		We study the dynamics near nonlinear bound states in the nonlinear Schr\"{o}dinger / Gross-Pitaevskii equation with a cubic-quintic nonlinearity and external double-well potential. For such equations it is known that there is a critical squared $L^2$-norm (optical power) at which there is a symmetry-breaking bifurcation of the ground state. Earlier work of Marzuola and Weinstein showed that, for a cubic focusing nonlinearity, such dynamics are governed, on long but finite time scales, by a reduced (finite-dimensional) system of ODEs, obtained by projecting onto the two discrete eigenmodes of the linear Schr\"{o}dinger operator with double-well potential. In this paper, we investigate how this picture changes when a defocusing quintic term is added to the focusing cubic nonlinearity. We show that the quintic term produces a substantially richer bifurcation structure in the reduced system: in addition to the initial symmetry-breaking bifurcation, further bifurcations involving the symmetric, antisymmetric and asymmetric branches occur as the power is increased. Near the initial critical power, we prove a shadowing theorem \`a la Marzuola and Weinstein. While the higher-power bifurcations lie outside the perturbative regime of the shadowing theorem, numerical continuation of stationary solutions of the PDE exhibits the corresponding bifurcation structure predicted by the reduced model.
	\end{abstract}
	
	\maketitle
	
	
	\setlength{\parskip}{1em}

	\section{Introduction and Outline}
	\label{sec:Intro-and-Outline}
	We consider the  cubic-quintic nonlinear Schr\"odinger/Gross-Pitaevskii (NLS/GP) equation with a linear potential 
	\begin{equation}\label{NLSGP_original}
		i \psi_t = - \psi_{xx}+ V(x)\psi + g \left|\psi \right|^2\psi + h\left|\psi \right|^4\psi.
	\end{equation}
	Here, $\psi=\psi(x,t)$ denotes a wave function, $V$ the external potential and $g$ and $h$ are the cubic and quintic nonlinearity coefficients, respectively.  We consider a focusing ($g=-1$) cubic nonlinearity with positive quintic coefficient ($h>0$), where $h=\cO(1)$. Derivations of NLS/GP equations with the standard Kerr ($|u|^2 u$) nonlinearity exist in the context of optics \cite{Boyd,Moloney-Newell}, and Bose-Einstein condensates (BECs) confined by a magnetically-induced linear potential \cite{ESY,PS:03}. Cubic-quintic nonlinearities arise in a variety of physical settings, such as in glasses and organic optical media whose dielectric response features a self-defocusing quintic correction to the self-focusing cubic Kerr effect \cite{smek00,boud03,zhan02}.

	In this paper, we investigate how the competition between focusing cubic and defocusing quintic nonlinearities changes the bifurcation structure and dynamics predicted by a coupled-mode reduction of \eqref{NLSGP_original}, as compared to the corresponding focusing cubic problem studied in \cite{MW,GMW}. 
	Our study has two complementary aims: to analyze the bifurcation structure and stability of the reduced Hamiltonian ODE system, and to establish a regime in which its time-dependent solutions approximate those of the full NLS/GP equation. We consider a class of symmetric double-well potentials. An example to keep in mind is the following three-parameter family of symmetric double rectangular wells with depth $d$ and well-width $2b$:
	\begin{align}\label{V_x_step_double_well_potential}
		V(x) = V_{\mathrm{step}}(x-L) + V_{\mathrm{step}}(x+L), 
		\qquad 
		V_{\mathrm{step}}(x) = 
		\begin{cases}
			-d, \qquad |x| < b,\\
			0, \qquad \text{elsewhere}
		\end{cases} 
	\end{align}
	which converges as $d\to\infty, b\to0^+, db \to 1$ to a double-delta well at $\pm L$. For the sake of illustration, in this note we will use \eqref{V_x_step_double_well_potential} with  $d=1, L=5$, and $b=1$ in our numerical computations.

	Double-well potentials model coupled parallel waveguides in optics and quantum tunneling in Bose–Einstein condensates. For a focusing cubic nonlinearity, increasing the optical power or particle number can destabilize a symmetric ground state and produce dynamically stable asymmetric states concentrated increasingly in either well \cite{JW}. This symmetry-breaking phenomenon has been studied via the construction and stability analysis of stationary solutions \cite{KKSW,KKP}, the justification of reduced dynamical descriptions \cite{MW,PelPhan,GMW}, and investigations of more complicated well structures \cite{KKC,G_nf}; see also \cite{malo_b13} for a broader account. For the local cubic–quintic equation with a double rectangular-well potential, Birnbaum and Malomed \cite{birn08} numerically investigated families of symmetric, antisymmetric and asymmetric standing waves and their stability. Their results include symmetry restoration at higher power and further bifurcations connecting the stationary branches. Related symmetry-breaking and symmetry-restoring phenomena were studied by Tsilifis, Kevrekidis and Rothos \cite{tsif14}  using a two-mode approximation of a nonlocal cubic–quintic equation.

	These results motivate a detailed analysis of the coupled-mode system for \eqref{NLSGP_original} and of its relation to the full PDE. We derive the reduced Hamiltonian system by projection onto the two discrete eigenmodes of the linear Schr\"odinger operator, retaining the integral coefficients determined by the potential. Under explicit hypotheses on these coefficients, we determine the stationary branches and their stability, including the initial symmetry-breaking bifurcation, a subsequent symmetry-restoring bifurcation, and symmetry breaking along the antisymmetric branch. Near the initial bifurcation, we also prove that small-amplitude periodic orbits of the reduced system are shadowed by solutions of the full PDE over long but finite time intervals. At higher powers, where our shadowing result does not apply, we compare the bifurcation structure of the reduced ODE system with that of the full PDE, obtaining the latter by numerical continuation of standing waves.

	We first recall the Hamiltonian structure and local standing-wave bifurcation picture for (1.1), before introducing the reduced system and summarizing our results. The NLS/GP equation \eqref{NLSGP_original} is a Hamiltonian system  and expressible in the form:
	\begin{equation}
		i  \psi_t =\ \frac{ \delta{\HH}  }{\delta \overline{\psi}},
		\label{Ham-u}
	\end{equation}
	where $\HH$ denotes the Hamiltonian energy:
	\begin{equation}
		\HH[\psi]\ =\ \int \left( |\psi_x |^2 + V |\psi|^2 - \frac{1}{2} |\psi|^4 +  \f{h}{3} |\psi|^6 \right) dx.
		\nonumber\end{equation}
	The conserved squared $L^2$ norm (particle number / optical power)
	is:
	\begin{equation}
		\cN [\psi]\ =\ \int |\psi|^2 dx.
		\label{NNdef}
	\end{equation}
	We  will be interested in the dynamics near special classes of {\it nonlinear bound states} of NLS/GP. Nonlinear bound states are standing wave solutions
	\begin{equation*}
		\psi(x,t)= e^{-i\Omega t}\widehat{\psi}(x),
	\end{equation*}
	where $\widehat{\psi}: \R \to \C$ is a spatially localised solution of
	\begin{equation}\label{SWE}
		(-\partial_{xx}+V(x))\widehat{\psi}-|\widehat{\psi}|^2\widehat{\psi}+h|\widehat{\psi}|^4\widehat{\psi}=\Omega\widehat{\psi}.
	\end{equation}
	Solutions to \eqref{SWE} can be computed at low mass using a Lyapunov-Schmidt reduction near simple discrete eigenvalues of the linear operator $(-\partial_{xx} + V)$ in a similar fashion to the works \cite{KKP,KKSW} and continued to large mass.  We will assume that the negative discrete spectrum of our Schr\"odinger operator, namely the set of values $\Omega < 0$ such that
	\begin{equation}
		(- \partial_{xx} + V(x)) \widehat{\psi}\ =\ \Omega\ \widehat{\psi},\ \ \ \widehat{\psi}\in H^1(\RR),\label{evp}
	\end{equation}
	has a simple, special structure. In this case, there is a least energy ground state eigenfunction $\psi_0$ with corresponding simple eigenvalue $\Omega_0$ \cite{RSv4}. If the separation $L$  between wells is sufficiently large, then $\psi_0$ is a positive symmetric state with equal concentrations in each potential well. In addition, for such $L$ there is an antisymmetric (odd) state $\psi_1$ with energy $\Omega_1$, where $\Omega_0<\Omega_1<0$.  For references on the linear spectral properties of multi-modal potential wells, see \cite{EH,Simon,JW}.

	As in the cubic case, in the cubic-quintic case \eqref{NLSGP_original}, the bifurcation structure of localized standing wave solutions varies with the solution norm. Indeed, considering the set of localized solutions of \eqref{SWE} on the level set
	\begin{equation}
		\int | \widehat \psi |^2 dx = \cN,
		\label{constraintN}
	\end{equation}
	under the large-separation assumptions considered here, the analysis of \cite{KKSW}, extended to the cubic–quintic nonlinearity as indicated in Remark 2.1 therein, yields an initial symmetry-breaking threshold $\cncr$ satisfying
	\begin{equation}
		\cncr = \cO(\Om_1(L) - \Om_0(L)) = \cO(e^{-k L}), \qquad k>0.
	\end{equation}
	Near $\cncr$, the local branches of positive bound states of \eqref{NLSGP_original} have the following properties:
	\begin{enumerate}
		\item If $0<\cN<\cncr$ there is a unique (modulo phase) positive, symmetric and bimodal state.
		\item For $\cN>\cncr$, (modulo phase) there are three positive localised states: a symmetric state and two \emph{asymmetric states}, biased respectively to the right and left wells.
		\item As $\cN$ increases beyond $\cncr$, the symmetry broken state becomes increasingly concentrated in one of the wells \cite{AFGST,KKSW}.
		\item The  symmetric (bimodal) state is dynamically stable for $\cN < \cncr$ and exponentially unstable for  $\cN>\cncr$. The asymmetric states are stable for $\cN > \cncr$.
	\end{enumerate}

\begin{figure}
		\begin{center}
			\subfigure{\includegraphics[width = 8cm]{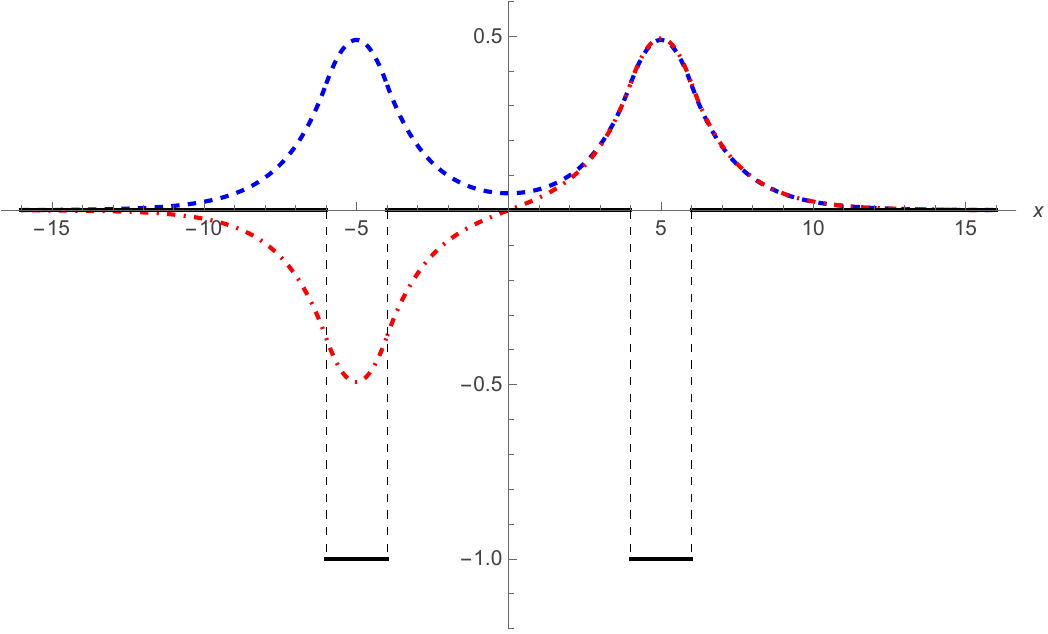}}
		\end{center}
		\caption{Symmetric ground state $\psi_0$  (blue dashed) and antisymmetric first excited state $\psi_1$ (red dot-dashed) eigenfunctions for $\Om_0$ and $\Om_1$ for the potential \eqref{V_x_step_double_well_potential} (solid black) with $d=1, L=5, b=1$.}
		\label{fig:eigfuncs2}
	\end{figure}

	To connect this local PDE bifurcation picture with our reduced model, we now specify the class of double-well potentials and the associated linear spectral assumptions. Following \cite{EH}, we start with a single rapidly decaying even-symmetric potential well centered at zero, $V_0(x)$, for which the Schr\"odinger operator $H_0 = -\partial_x^2 + V_0, \dom(H_0) = H^2(\R)$ has exactly one (simple) eigenvalue $\Omega$.  Then, we construct a double-well potential via
	\begin{eqnarray}
		V_L(x) = V_0 (x-L) + V_0 (x+L), \qquad  L>0,
	\end{eqnarray}
	and define the Schr\"odinger operator
	\begin{equation}
		H_L = -\partial_x^2 + V_L, \qquad \dom(H_L) = H^2(\R) \subset L^2(\R).
		\label{HLdef}
	\end{equation}
	As per \cite[Proposition 8.1]{KKSW}, there exists $L_0>0$ such that for $L>L_0$, $H_L$ has a pair of simple eigenvalues, $\Omega_0 = \Omega_0 (L)$ and $\Omega_1 = \Omega_1 (L)$ with corresponding real-valued eigenfunctions $\psi_0$ (with even symmetry) and $\psi_1$ (with odd symmetry),
	\begin{align}
		H_L \psi_j = \Omega_j \psi_j, \quad  j = 0,1;\quad  \psi_j\in L^2, 	\qquad \Omega_0 < \Omega_1 < 0. \notag
	\end{align}
	We assume throughout that $\psi_{0,1}$ are $L^2$-normalized, $\|\psi_0\|_{L^2}=\|\psi_1\|_{L^2} =1$.  We remark here that for the potential \eqref{V_x_step_double_well_potential} with $d=1, L=5$, and $b=1$ used in our numerical computations, solving the linear eigenvalue problem \eqref{evp} yields
	\begin{equation}\label{Om0_Om1_example}
		\Om_0 \approx -0.45509, \quad \Om_1 \approx -0.45239 \quad \im \Om_{10} \coloneqq \Omega_1 - \Omega_0 \approx 0.00271,
	\end{equation}
	with corresponding eigenfunctions $\psi_0, \psi_1$ in \cref{fig:eigfuncs2}. Throughout this note, we will assume that $L$ is sufficiently large to ensure that $\psi_0$ and $\psi_1$ are the only discrete eigenfunctions of $H_L$, and in addition that $V$ is sufficiently smooth and decaying so as to guarantee the dispersive estimates required for our perturbative analysis. We note that the essential estimates are also satisfied for the piecewise-constant double wells (i.e. \eqref{V_x_step_double_well_potential}) that we explore in our numerical computations.  
	
	Following the approach of \cite{KKSW,MW}, we decompose solutions to \eqref{NLSGP_original} into a time-dependent linear combination of the bound states of $H_L$ plus a dispersive part, 
	\begin{align}\label{decomposition_ansatz}
		\begin{split}
			&\psi(x,t)= c_{0}(t)\psi_{0}(x)+c_{1}(t)\psi_{1}(x)+\cR(x,t), \\
			&\langle \psi_j, \cR(\cdot,t) \rangle  =  0, \ j=0,1.
		\end{split}
	\end{align}
	The NLS/GP equation can then be written as an infinite-dimensional Hamiltonian dynamical system on the variables $c_0,c_1, \cR(x,\cdot)$ (given in the next section) with conserved quantity 
	\begin{equation}\label{N_power_full_system}
		\cN[\psi(\cdot,t)] = |c_0|^2 + |c_1|^2 + \int |\cR(x,t)|^2\,dx,
	\end{equation}
	where the two equations governing the two nonlinear oscillators $c_0, c_1$ are coupled to an equation for a wave field $\cR(x,t)$. Introducing the change of co-ordinates 
	\begin{align}\label{c0_c1_in_polar_coords}
		\begin{cases}
			c_0(t) =A(t) e^{i\theta(t)},\\
			c_1(t) = (\alpha(t) + i \beta(t)) e^{i\theta(t)},\\
			\cR(x,t)= e^{i\theta} R(x,t),
		\end{cases}
		\qquad  \quad \text{where} \quad  A>0,  \quad \al, \be \in \R, \quad  \theta\in R,
	\end{align}
	into this system and setting the dispersive part equal to zero leads to a reduced  \emph{finite}-dimensional Hamiltonian system, wherein the equation for $\theta$ is decoupled from the equations for $\al,\be, A$. Focusing on the $3\times 3$ system in $\al,\be, A$, the quantity 
	\begin{equation}\label{N_finite_diml_conservation_reduced_sys}
		N \coloneqq |c_0|^2 + |c_1|^2 = A^2 + \al^2 +\be^2
	\end{equation}
	is conserved; restricting to the hypersurface in phase space given by \eqref{N_finite_diml_conservation_reduced_sys} leads to a two-dimensional Hamiltonian system in $\al,\be$, see \eqref{closed_al_be_system}. Equilibria of this system represent two-mode approximations to standing waves of the full NLS/GP equation, and undergo a number of bifurcations beyond the initial symmetry breaking bifurcation also present in the cubic case \cite{MW}. 
	
	Our first task will be to establish this bifurcation structure. In particular, in the large $L$ regime and under the assumptions on $h$ and the integral coefficients \eqref{K_integral_coefficients} stated in \eqref{signed_constants_K} -- \eqref{disc_positive}, we establish three threshold powers $N_{\mathrm{s}}^-, N_{\mathrm{s}}^+, N_{\mathrm{a}}$, with $N_{\mathrm{s}}^- \approx \cN_{\rm cr}$, such that:
	\begin{enumerate}
		\item $0<N<\Nsm$: There exists a single stable elliptic fixed point at the origin $\al=\be=0$, corresponding to the stable symmetric state of \eqref{NLSGP_original} for $\cN < \cncr$;
		\item $\Nsm < N < \Nsp$: Two stable elliptic fixed points bifurcate out of the origin onto the $\al$ axis at $N=\Nsm$, while the origin destabilizes to a saddle. The elliptic fixed points correspond to two asymmetric states biased respectively in the left and right wells of the potential $V(x)$, while the saddle corresponds to an unstable symmetric, bimodal solution;
		\item $N > \Nsp$: The origin stabilizes at $N = \Nsp$ as the elliptic fixed points coalesce at the origin, and remains stable.
	\end{enumerate}
	We note that the co-ordinate system \eqref{c0_c1_in_polar_coords} is singular when $A=0$, see \cref{rem_A_nonzero}. Nonetheless, we also establish the following behaviour by directly analyzing the system governing the dynamics of $c_0$ and $c_1$:
	\begin{enumerate}
		\item[(4)] $0<N<\Na$: There exists a stable invariant set $c_0=0$ corresponding to antisymmetric bound states of \eqref{NLSGP_original};
		\item[(5)] $N>\Na$: The invariant set $c_0=0$ destabilizes at $N=\Na$, while simultaneously in the $\al, \be$ system, a pair of elliptic equilibria on the $\al$ axis, traveling toward the origin from $\pm\infty$, enter the validity region $\al^2+\be^2 \leq N$ defined by \eqref{N_finite_diml_conservation_reduced_sys} through \((\alpha,\beta)=(\pm\sqrt{N_a},0)\). The invariant set $c_0=0$ in the complex system remains unstable thereafter, while the elliptic equilibria, corresponding to asymmetric states biased respectively in the left and right wells, remain stable.
	\end{enumerate}
	Our second task will be to establish a shadowing theorem for solutions of the full PDE \eqref{NLSGP_original} in the small power regime. In particular, as in \cite{MW}, we show that there exist solutions of the full NLS/GP equation that are remain close to small-amplitude periodic orbits of the ODE reduction in a neighbourhood of the initial symmetry breaking bifurcation. While we observe bifurcations of both the ODE and PDE system at higher powers, we stress that our dynamical shadowing result holds only at small power, which is needed to control the dispersive error terms on long timescales.

	The paper is organized as follows. In \cref{sec2} we begin by writing the NLS/GP equation \eqref{NLSGP_original} as a dynamical system in the variables $c_0, c_1$ and $\cR$ appearing in the ansatz \eqref{decomposition_ansatz}. After transforming into polar co-ordinates \eqref{c0_c1_in_polar_coords}, in \cref{sec3}, we state the coupled-mode reduced system and focus on standing wave solutions by transforming to a rotating frame. We then give explicit formulas for the equilibria therein and analyze their stability. In \cref{sec:main_theorem} we state the shadowing theorem. In \cref{sec:existence_orbits} we prove the existence of the small amplitude periodic orbits in the ODE system which are the subject of the shadowing theorem, and in \cref{sec:contraction_mapping} we complete the proof of the latter using a contraction mapping argument. In \cref{sec:numerics} we give numerical experiments showcasing the bifurcation structure of the full NLS/GP equation, comparing it to that of the reduced ODE system.

	\section{Coupled mode equations for cubic-quintic nonlinearity}
	\label{sec2}

	\subsection{Bound state and dispersive dynamics, model assumptions}
	
	We first define the projections $P_0, P_1, P_c$ onto the $L^2$-normalized bound states $\psi_0$, $\psi_1$ and the continuous spectral part of $H_L$ as follows:
	\begin{align*}
		P_j f &=\left \langle \psi_j , f \right \rangle_{L^2} \psi_j \ =\  (\pi_j f)\ \psi_j,\ j=0,1,\\
		P_c f &= \ (I - P_0 - P_1) f.
	\end{align*}
	Substituting the ansatz \eqref{decomposition_ansatz} into \eqref{NLSGP_original} (with $g=-1$) and applying the projection operators $P_0$, $P_1$, and $P_c$, we obtain
	\begin{align}\label{c0_c1_ODE_system}
		\begin{split}
			i\dot{{c}}_{0}=& \, \Omega_{0}c_{0} 
			- K_{40}|c_{0}|^2c_{0} 
			- K_{22} \left(2c_{0}|c_{1}|^2+\bar{c}_{0}c_{1}^2\right)
			\\
			&\quad 
			+ h K_{60} |c_{0}|^4c_{0}+ h K_{42} \left(6|c_{0}|^2c_{0}|c_{1}|^2+\bar{c}_{1}^2c_{0}^3+3|c_{0}|^2\bar{c}_{0}c_{1}^2\right)
			+ h K_{24} \left(3c_{0}|c_{1}|^4+2\bar{c}_{0}|c_{1}|^2c_{1}^2\right) \\
			&\qquad 
			+ F_0(c_0,c_1,\bar{c}_0,\bar{c}_1;\cR,\bar{\cR}),\\
			i\dot{c}_{1}=&\, \Omega_{1}c_{1}
			- K_{04} |c_{1}|^2c_{1} 
			- K_{22} \left(2c_{1}|c_{0}|^2+\bar{c}_{1}c_{0}^2\right) \\
			&\quad 
			+ h K_{06} |c_{1}|^4c_{1}
			+ h K_{24} \left(6|c_{1}|^2c_{1}|c_{0}|^2 + \bar{c}_{0}^2c_{1}^3+3|c_{1}|^2\bar{c}_{1}c_{0}^2\right)
			+ h K_{42} \left(3 c_{1}|c_{0}|^4 + 2\bar{c}_{1}|c_{0}|^2c_{0}^2\right)\\
			&\qquad 
			+ F_1(c_0,c_1,\bar{c}_0,\bar{c}_1;\cR,\bar{\cR}),\\
			i\dot{\cR}-H_L\cR = & 
			P_cF_b(c_0,c_1,\bar{c}_0,\bar{c}_1) +
			P_cF_\cR(c_0,c_1,\bar{c}_0,\bar{c}_1;\cR,\bar{\cR}),
		\end{split}
	\end{align}
	where  
	\begin{align}\label{K_integral_coefficients}
		\begin{gathered}
			K_{40} = \int\psi_{0}^4 dx, \quad 
			K_{22} = \int\psi_{0}^2 \psi_1^2 dx,  \quad 
			K_{04} = \int\psi_{1}^4 dx, \\
			K_{60} = \int\psi_{0}^6 dx, \quad 
			K_{06} = \int\psi_{1}^6 dx, \quad 
			K_{42} = \int\psi_{0}^4\psi_{1}^2dx, \quad 
			K_{24} = \int\psi_{0}^2\psi_{1}^4 dx,
		\end{gathered}
	\end{align}
	and
	\begin{align}
		\begin{split}\label{Fb}
			F_b(c_0,c_1,\bar{c}_0,\bar{c}_1) =  \,&-|c_0|^2 c_0 \psi_0^3 - (c_0^2 \bar{c}_1 + 2 |c_0|^2 c_1) \psi_0^2 \psi_1 - (c_1^2 \bar{c_0} + 2 c_0 |c_1|^2) \psi_0 \psi_1^2 - |c_1|^2 c_1 \psi_1^3  \\
			& \quad +h |c_0|^4 c_0 \psi_0^5 
			+ h |c_1|^4 c_1 \psi_1^5 
			+ h c_0^3 \bar{c}_1^2 \psi_0^3 \psi_1^2 
			+ h \bar{c}_0^2 c_1^3 \psi_0^2 \psi_1^3 
			+ 2h |c_0|^2 c_0^2 \bar{c}_1 \psi_0^4 \psi_1  \\ 
			&\qquad 
			+ 2h \bar{c}_0 |c_1|^2 c_1^2 \psi_0 \psi_1^4 
			+ 3h |c_0|^4 c_1 \psi_0^4 \psi_1 
			+ 3h c_0 |c_1|^4 \psi_0 \psi_1^4 
			+ 3h |c_0|^2 \bar{c}_0 c_1^2 \psi_0^3 \psi_1^2 \\
			&\qquad \quad + 3h c_0^2 |c_1|^2 \bar{c}_1 \psi_0^2 \psi_1^3 
			+ 6h |c_0|^2c_1 |c_1|^2 \psi_0^2 \psi_1^3 
			+ 6h |c_0|^2 c_0 |c_1|^2 \psi_0^3 \psi_1^2,
		\end{split}
	\end{align}
	and $F_j=\pi_jF_\cR$, $j=0,1,$ where 
	\begin{subequations} \label{FR}
		\begin{align}
			\begin{split}
				F_\cR(c_0,c_1,\bar{c}_0,\bar{c}_1;\cR,\bar{\cR})&= -\xi_1 \cR - \xi_2 \bar{\cR} -	\xi_3 \cR^2  - \xi_4 |\cR|^2  - \xi_5|\cR|^2 \cR \\
				&\qquad \qquad\quad + \xi_6 \bar{\cR}^2 + \xi_7 \cR^3 + \xi_8|\cR|^2 \bar{\cR} + \xi_9 |\cR|^4 + \xi_{10} |\cR|^2 \cR^2 + h |\cR|^4 \cR ,
			\end{split}
		\end{align}
		and
		\begin{align}
			\begin{split}
				\xi_1 &= 2|c_0|^2 \psi_0^2 + 2 |c_1|^2 \psi_1^2 + 2 (c_0 \bar{c}_1 + c_1 \bar{c}_0) \psi_0 \psi_1-3h|c_0|^4\psi_0^4-3h|c_1|^4\psi_1^4 \\
				&\quad-3h(c_0^2\bar{c}_1^2+\bar{c}_0^2c_1^2)\psi_0^2\psi_1^2-6h(|c_0|^2c_0\bar{c}_1+|c_0|^2 \bar{c}_0 c_1) \psi_0^3 \psi_1\\
				&\qquad-6h(\bar{c}_0|c_1|^2c_1+c_0|c_1|^2\bar{c}_1)\psi_0\psi_1^3-12h|c_0|^2|c_1|^2\psi_0^2\psi_1^2, \\
				\xi_2 & =  c_0^2 \psi_0^2 + c_1^2 \psi_1^2 + 2 c_0 c_1 \psi_0 \psi_1- 2h|c_0|^2 c_0^2 \psi_0^4 - 2h|c_1|^2 c_1^2 \psi_1^4 \\
				& \quad -2h c_0^3 \bar{c}_1 \psi_0^3 \psi_1-2h c_1^3 \bar{c}_0 \psi_0 \psi_1^3 - 6h (c_0^2 |c_1|^2 + |c_0|^2c_1^2)\psi_0^2\psi_1^2-6h |c_0|^2 c_0 c_1 \psi_0^3 \psi_1 - 6h c_0 |c_1|^2 c_1 \psi_0 \psi_1^3, \\
				\xi_3 &=  \bar{c}_0 \psi_0 + \bar{c}_1 \psi_1 - 3h c_0 \bar{c}_1^2 \psi_0 \psi_1^2 - 3h \bar{c}_0^2 c_1 \psi_0^2 \psi^1 - 3h |c_0|^2 \bar{c}_0 \psi_0^3\\
				&\qquad - 3h |c_1|^2 \bar{c}_1 \psi_1^3 - 6h |c_0|^2 \bar{c}_1 \psi_0^2 \psi_1 - 6h |c_1|^2 \bar{c}_0 \psi_0 \psi_1^2, \\
				\xi_4 &=  2 c_0 \psi_0 + 2 c_1 \psi_1 - 6h c_0^2 \bar{c}_1 \psi_0^2 \psi_1 - 6h \bar{c}_0 c_1^2 \psi_0 \psi_1^2 - 6h |c_0|^2 c_0 \psi_0^3  \\
				& \qquad  - 6h |c_1|^2 c_1 \psi_1^3 - 12h |c_0|^2 c_1 \psi_0^2 \psi_1 - 12h c_0 |c_1|^2 \psi_0 \psi_1^2, \\
				\xi_5&= 1 - 6h |c_0|^2 \psi_0^2 - 6h |c_1|^2 \psi_1^2 - 6h (c_0 \bar{c}_1 + \bar{c}_0 c_1)\psi_0 \psi_1, \\
				\xi_6&=  h c_0^3 \psi_0^3 + 3h c_0^2 c_1 \psi_0^2 \psi_1 + 3h c_0 c_1^2 \psi_0 \psi_1^2 + h c_1^3 \psi_1^3, \\
				\xi_7&=  h \bar{c}_0^2 \psi_0^2 + h \bar{c}_1^2 \psi_1^2 + 2h \bar{c}_0 \bar{c}_1 \psi_0 \psi_1, \\
				\xi_8&= 3h c_0^2 \psi_0^2 + 3h c_1^2 \psi_1^2 + 6h c_0 c_1 \psi_0 \psi_1, \\
				\xi_9&= 3h (c_0 \psi_0 + c_1 \psi_1), \qquad  \xi_{10} =  2h( \bar{c}_0  \psi_0 + \bar{c}_1 \psi_1).
			\end{split}
		\end{align}
	\end{subequations}
	Our analysis will take place under assumptions on the well-separation parameter $L$ and the quintic coefficient $h$. First, we assume that $L$ is large. Consequently, we may assume that the integral coefficients \eqref{K_integral_coefficients} satisfy
	\begin{align}\label{signed_constants_K}
		\begin{gathered}
			3K_{22}-K_{40}>0, \qquad 3K_{22} - K_{04}>0, \qquad  6K_{22} - K_{40} - K_{04}>0, \qquad 10K_{42}-K_{60}-5K_{24}>0, \\  
			5K_{42} - K_{60}>0, \qquad 5K_{24}-K_{06} >0,  \qquad 10K_{24} - 5 K_{42} - K_{06} >0.
		\end{gathered}
	\end{align}
	Indeed, one can use the asymptotic relation of  $\psi_0$ and $\psi_1$ to the eigenfunction of the single-well Schr\"odinger operator, see \cite[Proposition 8.1]{KKSW}, to show that, as $L\to\infty$, each of the quantities in \eqref{signed_constants_K} approach a positive constant. We also assume that
	\begin{equation}\label{Q0}
		K_{06}  - K_{24} >0, \quad  K_{24} - K_{42} >0, \quad K_{42} - K_{60} > 0, \quad Q_0 \coloneqq K_{60}-K_{06}+15(K_{24}-K_{42}) >0,
	\end{equation}
	and 
	\begin{align}\label{mu_dash_neg_and_Pi_dashdash_pos_assm}
		K_{60}K_{24} - K_{06}K_{42}+ 5 ( K_{24}^2 - K_{42}^2) > 0, \qquad K_{60}K_{24}^2 - K_{06}K_{42}^2 + 5 K_{42}K_{24}( K_{24} - K_{42}) >0.
	\end{align}
	Higher order asymptotic expansions can be used to show that each of the quantities in \eqref{Q0} and \eqref{mu_dash_neg_and_Pi_dashdash_pos_assm} approach zero from above. Such analysis is beyond the scope of our analysis, so we omit the details. 
	Next, we assume that $h$ is not too small relative to the chosen separation $L$; specifically, given $L$ we take
	\begin{equation}\label{h_critical_value}
		h > \max \left \{  \f{(K_{22}-K_{40})^2}{4 \Omega_{10} (K_{42} - K_{60})},  \f{(K_{04}-K_{22})^2}{4 \Omega_{10} (K_{06} - K_{24})} \right \}.
	\end{equation}
	It follows from \eqref{h_critical_value} that the following quadratics are sign-definite:
	\begin{align}\label{more_signed_quadratics}
		\begin{split}
			P_{\mathrm{s}}(N) &\coloneqq  \Omega_{10} + (K_{40} - K_{22}) N  + h(K_{42}-K_{60}) N^2 > 0 \quad \text{for all} \quad  N \geq 0, \\
			P_{\mathrm{a}}(N) &\coloneqq  -\Omega_{10}+(K_{04}-K_{22})N + h (K_{24}-K_{06}) N^2 < 0 \quad  \text{for all} \quad  N \geq 0.
		\end{split}
	\end{align}
	We also assume that 
	\begin{equation}\label{disc_positive}
		D(N) \coloneqq 
		Q_1(N)^2 + 4 h Q_0 Q_{\mathrm{s}}(N) > 0 \quad \text{for all} \quad  N \geq 0,
	\end{equation}
	where
	\begin{align}\label{Q2Q1Q0}
		\begin{split}
			Q_1(N)& \coloneqq 6K_{22}-K_{40}-K_{04}
			+2hN(K_{60}+5K_{24}-10K_{42}),\\
			Q_2(N)& \coloneqq 6K_{22}-K_{40}-K_{04}
			+2hN(K_{06}+5K_{42}-10K_{24}),\\
			Q_{\mathrm{s}}(N)& \coloneqq \Om_{10}-(3K_{22}-K_{40})N
			+h(5K_{42}-K_{60})N^2, \\
			Q_{\mathrm{a}}(N)& \coloneqq \Om_{10} + (3K_{22}-K_{04})N
			- h(5K_{24}-K_{06})N^2.
		\end{split}
	\end{align}
	Numerical evidence shows that for sufficiently large well-separation $L$ and quintic coefficient $h$ satisfying \eqref{h_critical_value}, conditions \eqref{signed_constants_K}- \eqref{disc_positive} all hold for an array of double-well potentials, including \eqref{V_x_step_double_well_potential} used in our numerical examples. Conditions \eqref{more_signed_quadratics} ensure that there are no further bifurcations of the reduced ODE system beyond those described in the introduction. If \eqref{h_critical_value} (and therefore \eqref{more_signed_quadratics}) fails, further bifurcations involving mixed states with $\al=0, A\be\neq 0$ and $A\al \be \neq0$ occur at large $N$. Such states do not represent standing wave solutions, and in this case the bifurcation structure of the reduced ODE system, see \cref{sec3}, fails to replicate that of the full nonlinear PDE.

	\subsection{Polar coordinates}
	
	We now use the change of coordinates
	\begin{equation}\label{alternative_co_ordinates}
		(c_0(t), c_1(t), \bar{c}_0(t), \bar{c}_1(t), \cR(\cdot ,t)) \longmapsto (A(t), \alpha(t), \beta(t), \theta(t), R(\cdot,t))
	\end{equation}
	defined by \eqref{c0_c1_in_polar_coords}; such co-ordinates correspond to solutions of \eqref{NLSGP_original} of the form
	\begin{equation}\label{psi_soln_polar_coords} 
		\psi(x,t) = e^{i\theta(t)}(A(t) \psi_0(x) + (\alpha(t) + i \beta(t)) \psi_1(x) { + R(x, t)}). 
	\end{equation}
	Let us define
	\begin{subequations}\label{Fb1}
		\begin{equation}
			F_b(\al, \be, A) \coloneqq F_c(\al, \be, A) + F_q(\al, \be, A),
		\end{equation}
		where
		\begin{align}
			\begin{split}
				F_c(\al, \be, A)
				&\coloneqq -A^3 \psi_0^3 - (\alpha^2 + \beta^2) (\alpha + i \beta) \psi_1^3 - A (\alpha + i\beta)^2 \psi_0 \psi_1^2 \\
				& \qquad - 2 A (\alpha^2 + \beta^2) \psi_0 \psi_1^2  - A^2 (\alpha - i\beta) \psi_0^2 \psi_1 - 2 A^2 (\alpha + i\beta) \psi_0^2 \psi_1,  \\
				F_q(\al, \be, A)
				& \coloneqq h A^5 \psi_0^5 + h (\alpha^2 + \beta^2)^2 (\alpha + i\beta) \psi_1^5 + h A^3 (\alpha - i \beta)^2 \psi_0^3 \psi_1^2 + h A^2 (\alpha + i \beta)^3 \psi_0^2 \psi_1^3 \\
				& \qquad  + 2h A^4 (\alpha - i\beta) \psi_0^4 \psi_1 + 2h A (\alpha^2 + \beta^2) (\alpha + i \beta)^2 \psi_0 \psi_1^4 \\
				& \qquad \quad + 3h A^4 (\alpha + i \beta) \psi_0^4 \psi_1 + 3h A (\alpha^2 + \beta^2)^2 \psi_0 \psi_1^4  \\
				& \qquad \qquad + 3h A^3 (\alpha + i \beta)^2 \psi_0^3 \psi_1^2 + 3h A^2 (\alpha^2 + \beta^2) (\alpha - i \beta) \psi_0^2 \psi_1^3 \\
				& \qquad \qquad \quad + 6h A^2 (\alpha^2 + \beta^2) (\alpha + i \beta) \psi_0^2 \psi_1^3 + 6h A^3 (\alpha^2 + \beta^2) \psi_0^3 \psi_1^2,
			\end{split}
		\end{align}
	\end{subequations}
	and 
	\begin{subequations}\label{FR1}
		\begin{align}
			\begin{split}
				F_R (\al, \be, A; R, \bar{R}) 
				& \coloneqq -\kappa_1 R -\kappa_2 \bar{R} - \kappa_3 R^2  - \kappa_4 |R|^2 -\kappa_5 |R|^2 R \\
				&\qquad \qquad \qquad \qquad  + \kappa_6 \bar{R}^2 + \kappa_7 R^3 + \kappa_8 |R|^2 \bar{R} + \kappa_9 |R|^4 + \kappa_{10}|R|^2 R^2  + h |R|^4 R.
			\end{split}
		\end{align}
		where 
		\begin{align}
			\begin{split}
				\kappa_1 &= 2 A^2 \psi_0^2 + 4 A \alpha \psi_0 \psi_1 + 2 (\alpha^2 + \beta^2) \psi_1^2 - 3h A^4 \psi_0^4 - 3h (\alpha^2 + \beta^2)^2 \psi_1^4  \\
				& \qquad - 6h A^2 (\alpha^2 - \beta^2) \psi_0^2 \psi_1^2 - 12 h A^3 \alpha \psi_0^3 \psi_1- 12 h A\alpha (\alpha^2 + \beta^2) \psi_0 \psi_1^3 - 12h A^2 (\alpha^2 + \beta^2) \psi_0^2 \psi_1^2, \\
				\kappa_2&= A^2 \psi_0^2 + (\alpha + i \beta)^2 \psi_1^2 + 2 A (\alpha + i \beta) \psi_0 \psi_1 - 2h A^4 \psi_0^4 - 2h (\alpha^2 + \beta^2) (\alpha + i \beta)^2 \psi_1^4 \\
				& \qquad - 2h A^3 (\alpha - i \beta) \psi_0^3 \psi_1  - 2h A (\alpha + i \beta)^3 \psi_0 \psi_1^3 - 12h A^2 \alpha (\alpha + i \beta) \psi_0^2 \psi_1^2  \\
				& \qquad - 6h A^3 (\alpha + i \beta) \psi_0^3 \psi_1 - 6h A (\alpha^2 + \beta^2) (\alpha + i \beta) \psi_0 \psi_1^3, \\
				\kappa_3&=  A \psi_0 + (\alpha - i \beta) \psi_1 - 3h A (\alpha - i \beta)^2 \psi_0 \psi_1^2 - 3h A^2 (\alpha + i \beta) \psi_0^2 \psi_1 - 3h A^3 \psi_0^3 \\
				&\qquad  - 3h (\alpha^2 + \beta^2) (\alpha - i \beta) \psi_1^3 - 6h A^2 (\alpha - i \beta) \psi_0^2 \psi_1  - 6h A (\alpha^2 + \beta^2) \psi_0 \psi_1^2, \\
				\kappa_4& = 2 A \psi_0 + 2 (\alpha + i \beta) \psi_1 - 6h A^2 (\alpha - i \beta) \psi_0^2 \psi_1  - 6h A (\alpha + i \beta)^2 \psi_0 \psi_1^2  \\
				& \qquad - 6h A^3 \psi_0^3 - 6h (\alpha^2 + \beta^2) (\alpha + i \beta) \psi_1^3 - 12h A^2 (\alpha + i \beta) \psi_0^2 \psi_1 - 12h A (\alpha^2 + \beta^2) \psi_0 \psi_1^2, \\
				\kappa_5&= 1 - 6h A^2 \psi_0^2 - 6h (\alpha^2 + \beta^2) \psi_1^2 - 12 h A \alpha \psi_0 \psi_1, \\
				\kappa_6&= h A^3 \psi_0^3 + 3h A^2 (\alpha + i \beta) \psi_0^2 \psi_1 + 3h A (\alpha + i \beta)^2 \psi_0 \psi_1^2 + h (\alpha + i \beta)^3 \psi_1^3, \\
				\kappa_7&= h A^2 \psi_0^2 + h (\alpha - i \beta)^2 \psi_1^2 + 2h A (\alpha - i \beta) \psi_0 \psi_1, \\
				\kappa_8&= 3h A^2 \psi_0^2 + 3h (\alpha + i \beta)^2 \psi_1^2 + 6 h A (\alpha + i \beta) \psi_0 \psi_1, \\
				\kappa_9&= 3h (A \psi_0 + (\alpha + i \beta) \psi_1), \qquad \kappa_{10} = 2h \left ( A\psi_0 + (\al - i \be)\psi_1 \right ).
			\end{split}
		\end{align}
	\end{subequations}
	(Here the $\kappa_i$ are obtained from the $\xi_i$ using the substitutions \eqref{c0_c1_in_polar_coords} and canceling a factor of $e^{i\theta}$.)
	Then, substituting \eqref{psi_soln_polar_coords} into \eqref{c0_c1_ODE_system} yields the system
	\begin{subequations}\label{NLS_polar_exact_system}
		\begin{align}
			\begin{split}\label{alpha1}
				\dot{\alpha} &=\Big [\Omega_1 + \dot{\theta} 
				- \left ( A^2 K_{22} +  (\al^2 + \beta^2) K_{04} \right ) 
				+ h A^4 K_{42} \\
				& \qquad \qquad \qquad \qquad
				+ h \left ( \al^4  + 2 \al^2 \be^2 + \be^4\right ) K_{06}  + 2 h A^2 (3 \al^2 + \be^2 ) K_{24} \Big ] \be + \Im \left (\pi_1 F_R (\al, \be, A; R, \bar{R})\right ),
			\end{split} \\
			\begin{split}\label{beta1}
				\dot{\beta} &= -\Big[
				\Omega_1 + \dot\theta
				- \left ((\alpha^2+\beta^2)K_{04} + 3A^2 K_{22} \right ) 
				+ 5 h A^4 K_{42} \\
				& \qquad \qquad \qquad \qquad + h \left ((\alpha^4 + 2 \alpha^2\beta^2 + \beta^4) K_{06} \right )
				+ 2h A^2 (5 \alpha^2 + 3 \beta^2)K_{24} \Big] \alpha - \Re\left (\pi_1 F_R (\al, \be, A; R, \bar{R}) \right ),
			\end{split} \\
			\begin{split}\label{A1}
				\dot{A} &= - \Big[ 2  \alpha \beta K_{22} - 4 h \alpha \beta \left (\alpha^2 + \beta^2 \right ) K_{24}  - 4 h  \alpha \beta A^2 K_{42} \Big] A + \Im \left (\pi_0 F_R (\al, \be, A; R, \bar{R})\right ),
			\end{split} \\
			\begin{split}\label{theta1}
				\dot\theta & = -\Omega_0 +A^2 K_{40}
				+  \left(3 \alpha ^2+\beta ^2\right) K_{22}
				- h A^4 K_{60} \\
				& \qquad \qquad \qquad \qquad
				- 2 h A^2  \left(5 \alpha ^2 +\beta ^2\right) K_{42}
				- h \left(5 \alpha ^4+6 \alpha ^2 \beta ^2+\beta ^4\right) K_{24} - A^{-1}\Re\left (\pi_0 F_R (\al, \be, A; R, \bar{R})\right),
			\end{split} \\
			\begin{split}\label{R1_eqn}
				i R_t  &= (H_L +\dot\theta) R  + P_c F_b (\al, \be, A) + P_c F_R (\al, \be, A; R, \bar{R}).
			\end{split}
		\end{align}
	\end{subequations}
	The terms containing $\dot\theta$ in \eqref{alpha1}, \eqref{beta1} and \eqref{R1_eqn} can be replaced using \eqref{theta1} to yield
	\begin{subequations}\label{NLS_polar_substituted_system}
		\begin{align}
			\begin{split}\label{alpha_substituted}
				\dot\alpha
				&=\Bigl[\Omega_1-\Omega_0
				+(K_{40}-K_{22})A^2
				+(3K_{22}-K_{04})\alpha^2
				+(K_{22}-K_{04})\beta^2
				+h(K_{42}-K_{60})A^4  \\
				&\qquad 
				+2hA^2\bigl((3K_{24}-5K_{42})\alpha^2
				+(K_{24}-K_{42})\beta^2\bigr) 
				+h(K_{06}-5K_{24})\alpha^4 \\
				&\qquad \qquad
				+2h(K_{06}-3K_{24})\alpha^2\beta^2
				+h(K_{06}-K_{24})\beta^4\Bigr]\beta 
				+\operatorname{Error}_{\alpha}(R,\bar R;\alpha,\beta,A),
			\end{split} \\
			\begin{split} \label{beta_substituted}
				\dot\beta
				&=-\Bigl[\Omega_1-\Omega_0
				+(K_{40}-3K_{22})A^2
				+(3K_{22}-K_{04})\alpha^2
				+(K_{22}-K_{04})\beta^2 
				+h(5K_{42}-K_{60})A^4 \\
				&\qquad \quad
				+2hA^2\bigl(5(K_{24}-K_{42})\alpha^2
				+(3K_{24}-K_{42})\beta^2\bigr)
				+h(K_{06}-5K_{24})\alpha^4  \\
				&\qquad \qquad \quad
				+2h(K_{06}-3K_{24})\alpha^2\beta^2
				+h(K_{06}-K_{24})\beta^4\Bigr]\alpha 
				+\operatorname{Error}_{\beta}(R,\bar R;\alpha,\beta,A),
			\end{split} \\
			\begin{split}\label{A_substituted}
				\dot A
				&=\Bigl[-2K_{22}
				+4h(\alpha^2+\beta^2)K_{24}
				+4hA^2K_{42}\Bigr]\alpha\beta A 
				+\operatorname{Error}_{A}(R,\bar R;\alpha,\beta,A),
			\end{split} \\
			\begin{split}\label{theta_substituted}
				\dot\theta
				&=-\Omega_0+A^2K_{40}+(3\alpha^2+\beta^2)K_{22}
				-hA^4K_{60} 
				-2hA^2(5\alpha^2+\beta^2)K_{42}\\
				&\qquad \qquad
				-h(5\alpha^4+6\alpha^2\beta^2+\beta^4)K_{24} 
				+\operatorname{Error}_{\theta}(R,\bar R;\alpha,\beta,A),
			\end{split} \\
			\begin{split}\label{R_substituted}
				iR_t
				&=(H_L-\Omega_0)R
				+\Bigl[A^2K_{40}+(3\alpha^2+\beta^2)K_{22}
				-hA^4K_{60} 
				-2hA^2(5\alpha^2+\beta^2)K_{42}  \\
				&\qquad \qquad \quad 
				-h(5\alpha^4+6\alpha^2\beta^2+\beta^4)K_{24}\Bigr]R
				+P_cF_b(\alpha,\beta,A)
				+P_cF_R(\alpha,\beta,A;R,\bar R) 
				+\operatorname{Error}_{\theta}(R,\bar R;\alpha,\beta,A)R.
			\end{split}
		\end{align}
	\end{subequations}
	where $F_b (\al, \be, A) $ and $F_R (\al, \be, A ; R, \bar{R})$ are given by \eqref{Fb1} and \eqref{FR1} respectively, and the error terms are given by
	\begin{align}\label{error_vector}
		\begin{split}
			&\text{Error}_\alpha (R, \bar{R}, \sigma) = \Im\Big( \pi_1 F_R(\al,\be,A;R,\bar{R}) \Big) - \be A^{-1} \Re\Big( \pi_0 F_R(\al,\be,A;R,\bar{R}) \Big), \\
			&\text{Error}_\be (R, \bar{R}, \sigma) = -\Re\Big( \pi_1 F_R(\al,\be,A;R,\bar{R}) \Big) + \al A^{-1} \Re\Big( \pi_0 F_R(\al,\be,A;R,\bar{R}) \Big), \\
			&\text{Error}_A (R, \bar{R}, \sigma) = \Im\Big( \pi_0 F_R(\al,\be,A;R,\bar{R}) \Big),\\
			&\text{Error}_\theta (R, \bar{R}, \sigma) = -A^{-1}\Re\Big( \pi_0 F_R(\al,\be,A;R,\bar{R}) \Big).
		\end{split}
	\end{align}
	Formulas for the projections on the right hand side are given in \cref{sec:appendix_error_terms}. Letting $\sigma=(\al,\be,A)$ and defining 
	\begin{equation}\label{v_sigma_phase_equation}
		v(\sigma)
		\coloneqq A^2K_{40}+(3\alpha^2+\beta^2)K_{22}-hA^4K_{60}
		-2hA^2(5\alpha^2+\beta^2)K_{42}
		-h(5\alpha^4+6\alpha^2\beta^2+\beta^4)K_{24},
	\end{equation}
	we write \eqref{NLS_polar_substituted_system} as the abbreviated system
	\begin{equation*}
		\begin{aligned}
			\dot\sigma
			&=F_{\mathrm{FD}}(\sigma)+G_{\mathrm{FD}}(\sigma;R,\bar R), \\
			\dot\theta
			&=-\Omega_0+v(\sigma)+G_\theta(\sigma;R,\bar R), \\
			iR_t
			&=(H_L-\Omega_0)R+v(\sigma)R+P_cF_b(\sigma) 
			+P_cF_R(\sigma;R,\bar R)+G_\theta(\sigma;R,\bar R)R,
		\end{aligned}
	\end{equation*}
	where 
	\begin{subequations}\label{ffd_gfd}
		\begin{align}\label{F_FD_definition}
			\begin{split}
				F_{\mathrm{FD}}(\sigma)
				&=
				\bigg( 
				\Big\{\bigl[\Omega_1-\Omega_0+v(\sigma)
				-A^2K_{22}-(\alpha^2+\beta^2)K_{04}+hA^4K_{42}+h(\alpha^2+\beta^2)^2K_{06}\\
				&\qquad  \,\,
				+2hA^2(3\alpha^2+\beta^2)K_{24}\bigr]\beta\Big\}, 
				\Big\{-\bigl[\Omega_1-\Omega_0+v(\sigma)
				-3A^2K_{22}-(\alpha^2+\beta^2)K_{04}+5hA^4K_{42} \\
				&\qquad  \,\,
				+h(\alpha^2+\beta^2)^2K_{06}
				+2hA^2(5\alpha^2+3\beta^2)K_{24}\bigr]\alpha \Big\},
				\bigl[-2K_{22}+4h(\alpha^2+\beta^2)K_{24}
				+4hA^2K_{42}\bigr]\alpha\beta A \bigg)^\top,
			\end{split}
		\end{align}
		and
		\begin{align}\label{G_FD}
			\gfd(\sigma;R,\bar{R}) &= \begin{pmatrix}
				\text{Error}_\alpha (R, \bar{R}; \al, \be, A) \\
				\text{Error}_\beta (R, \bar{R}; \al, \be, A) \\
				\text{Error}_A (R, \bar{R}; \al, \be, A)
			\end{pmatrix}, 
			\qquad 
			G_\theta (\sigma;R, \bar{R}) = \text{Error}_\theta (R, \bar{R}; \al, \be, A). 
		\end{align}
	\end{subequations}
	The error terms have the following bounds.
	\begin{prop}\label{prop:error_bounds}
		If $|\al|, |\be| \lesssim A$, the error terms \eqref{error_vector} satisfy
		\begin{align}
			\begin{split}
				|\rm{Error}_\alpha | &\lesssim  \left (|\sigma|^2 + |\sigma|^4\right ) \|R\|_\infty +  \left (|\sigma| +|\sigma|^3\right ) \|R\|_\infty^2 +  (1+ |\sigma|^2) \|R\|_\infty^3 +  |\sigma| \|R\|_\infty^4 + \|R\|_\infty^5, 
				\\
				|\rm{Error}_\be | &\lesssim  \left (|\sigma|^2 + |\sigma|^4\right ) \|R\|_\infty +  \left (|\sigma| +|\sigma|^3\right )  \|R\|_\infty^2 + (1+ |\sigma|^2) \|R\|_\infty^3 +  |\sigma| \|R\|_\infty^4 + \|R\|_\infty^5, 
				\\
				|\rm{Error}_A | &\lesssim  \left (|\sigma|^2 + |\sigma|^4\right ) \|R\|_\infty +  \left (|\sigma| +|\sigma|^3\right ) \|R\|_\infty^2 +  (1+ |\sigma|^2)\|R\|_\infty^3 +  |\sigma| \|R\|_\infty^4 + \|R\|_\infty^5, 
				\\
				|\rm{Error}_\theta | &\lesssim A^{-1} \left ( \left (|\sigma|^2 + |\sigma|^4\right )\|R\|_\infty + \left (|\sigma| +|\sigma|^3 \right )  \|R\|_\infty^2 +  (1+ |\sigma|^2)\|R\|_\infty^3 +  |\sigma| \|R\|_\infty^4 + \|R\|_\infty^5\right ).
			\end{split}
		\end{align}
	\end{prop}
	\begin{proof}
		The bounds follow immediately from the formulas for the projections appearing in \eqref{error_vector}, see \cref{sec:appendix_error_terms}.
	\end{proof}

	\begin{lem}\label{lemma_F_DF_esimtate}
		We have the following estimate,
		\begin{align}\label{ffd_difference_jacobian_estimate}
			\begin{split}
				\big|\ffd(\tilde{\sigma} + \eta) - \ffd(\tilde{\sigma}) - D_\sigma \ffd(\tilde{\sigma})\eta \big|  &= \cO\Big( 
				|\eta|^3 + |\tilde{\sigma}| |\eta|^2 
				+  h\left (  |\eta|^5 + |\tilde{\sigma}| |\eta|^4  
				+ |\tilde{\sigma}|^2 |\eta|^3
				+    |\tilde{\sigma}|^3 |\eta|^2 \right  )
				\Big).
			\end{split}
		\end{align}
	\end{lem}
	\begin{proof}
		This follows from a direct computation using the expression for $\ffd$ in \eqref{F_FD_definition} and its Jacobian.
	\end{proof}
	
	\begin{remark}\label{rem_A_nonzero}
		The equation for $\dot\theta$ in \eqref{theta1} was obtained after dividing by $A$. Thus, we note that the co-ordinate system defined by \eqref{c0_c1_in_polar_coords} is only suitable for describing solutions of the form \eqref{psi_soln_polar_coords} for which $A\neq 0$.
	\end{remark}

	\section{Bifurcation of equilibria in the reduced ODE system}
	\label{sec3}
	
	In this section we analyze the finite-dimensional coupled-mode system of ODEs obtained from \eqref{NLS_polar_substituted_system} by setting the dispersive part of the solution, $R(x,t)$, equal to zero. In particular, we obtain formulas for the equilibria of this system that correspond to families of symmetric ($\al=\be=0$) and asymmetric ($\be=0$) solutions of \eqref{NLSGP_original}, and analyze their stability as fixed points of this ODE system as a function of the power $N$.  Recalling that the co-ordinates \eqref{c0_c1_in_polar_coords}, \eqref{alternative_co_ordinates} are singular when $A=0$, cf. \cref{rem_A_nonzero}, we also derive a reduced system suitable for describing the antisymmetric ($c_0=0$) solutions of \eqref{NLSGP_original}, and analyze their stability within this system. We finally give the bifurcation diagram describing all three solutions in the $\Om N$-plane.

	Setting $R=0$ in \eqref{NLS_polar_substituted_system} yields
	\begin{subequations}\label{A_al_be_theta_system}
		\begin{align}\label{ODE_polar2}
			\begin{split}
				\dot\alpha
				&=\Bigl[\Omega_1-\Omega_0
				+(K_{40}-K_{22})A^2
				+(3K_{22}-K_{04})\alpha^2
				+(K_{22}-K_{04})\beta^2
				+h(K_{42}-K_{60})A^4  \\
				&\qquad 
				+2hA^2\bigl((3K_{24}-5K_{42})\alpha^2
				+(K_{24}-K_{42})\beta^2\bigr) 
				+h(K_{06}-5K_{24})\alpha^4 \\
				&\qquad \qquad
				+2h(K_{06}-3K_{24})\alpha^2\beta^2
				+h(K_{06}-K_{24})\beta^4\Bigr]\beta, 
				\\
				\dot\beta
				&=-\Bigl[\Omega_1-\Omega_0
				+(K_{40}-3K_{22})A^2
				+(3K_{22}-K_{04})\alpha^2
				+(K_{22}-K_{04})\beta^2 
				+h(5K_{42}-K_{60})A^4 \\
				&\qquad \quad
				+2hA^2\bigl(5(K_{24}-K_{42})\alpha^2
				+(3K_{24}-K_{42})\beta^2\bigr)
				+h(K_{06}-5K_{24})\alpha^4  \\
				&\qquad \qquad \quad
				+2h(K_{06}-3K_{24})\alpha^2\beta^2
				+h(K_{06}-K_{24})\beta^4\Bigr]\alpha,
				\\
				\dot A
				&=\Bigl[-2K_{22}
				+4h(\alpha^2+\beta^2)K_{24}
				+4hA^2K_{42}\Bigr]\alpha\beta A,
			\end{split}
		\end{align}
		along with the (decoupled) equation for $\theta$,
		\begin{equation}\label{theta_eq_finiteD_system}
			\dot\theta
			=-\Omega_0+A^2K_{40}+(3\alpha^2+\beta^2)K_{22}
			-hA^4K_{60} 
			-2hA^2(5\alpha^2+\beta^2)K_{42}
			-h(5\alpha^4+6\alpha^2\beta^2+\beta^4)K_{24}.
		\end{equation}
	\end{subequations}
	The equations relevant to our analysis are given by the system \eqref{ODE_polar2}. It is easily verified that this system has the conserved quantity
	\begin{equation}\label{N_finite_diml_conservation}
		A^2+\alpha^2+\beta^2 = N
	\end{equation}
	Using this conservation condition, we obtain a closed system for $(\alpha,\beta)$. Recalling that $\Omega_{10} \coloneqq \Omega_1 - \Omega_0$, \eqref{ODE_polar2} thus reduces to:
	\begin{equation}\label{closed_al_be_system}
		\begin{aligned}
			\dot\alpha
			={}&\Bigl\{
			\Omega_{10}
			-(\alpha^2+\beta^2)K_{04}
			+(3\alpha^2+\beta^2) K_{22}
			+(K_{40}-K_{22})(N-\alpha^2-\beta^2)
			+h(\alpha^2+\beta^2)^2 K_{06}
			\\
			&\qquad +h\Bigl[
			2(N-\alpha^2-\beta^2)(3\alpha^2+\beta^2)
			-(5\alpha^2+\beta^2)(\alpha^2+\beta^2)
			\Bigr]K_{24}
			\\
			&\qquad +h\Bigl[
			(N-\alpha^2-\beta^2)^2
			-2(N-\alpha^2-\beta^2)(5\alpha^2+\beta^2)
			\Bigr]K_{42}
			-h(N-\alpha^2-\beta^2)^2K_{60}
			\Bigr\}\beta,
			\\[1ex]
			\dot\beta
			={}&\Bigl\{
			-\Omega_{10}
			+(\alpha^2+\beta^2) K_{04}
			-(3\alpha^2+\beta^2) K_{22}
			+(3K_{22}-K_{40})(N-\alpha^2-\beta^2)
			-h(\alpha^2+\beta^2)^2 K_{06}
			\\
			&\qquad +h\Bigl[
			(5\alpha^2+\beta^2)(\alpha^2+\beta^2)
			-2(N-\alpha^2-\beta^2)(5\alpha^2+3\beta^2)
			\Bigr] K_{24}
			\\
			&\qquad +h\Bigl[
			2(N-\alpha^2-\beta^2)(5\alpha^2+\beta^2)
			-5(N-\alpha^2-\beta^2)^2
			\Bigr] K_{42}
			+h (N-\alpha^2-\beta^2)^2 K_{60}
			\Bigr\}\alpha,
		\end{aligned}
	\end{equation}
	which we can write as the Hamiltonian system
	\begin{equation}\label{Ham_al_be}
		\begin{pmatrix} \dot{\alpha} \\ \dot{\beta} \end{pmatrix} 
		= J\nabla H, 
		\qquad J = \begin{bmatrix}
			0 & 1 \\ -1 & 0
		\end{bmatrix}, 
	\end{equation}
	with Hamiltonian
	\begin{equation}\label{Hamiltonian_full_system_with_Ks}
		\begin{aligned}
			H(\alpha,\beta;N)
			={}&\frac{\Omega_{10}}2(\alpha^2+\beta^2)
			-\frac14\Bigl[
			K_{04}(\alpha^2+\beta^2)^2
			+K_{40}(N-\alpha^2-\beta^2)^2
			+2K_{22}(N-\alpha^2-\beta^2)(3\alpha^2+\beta^2)
			\Bigr]
			\\
			&\qquad \qquad \quad+\frac h6\Bigl[
			K_{06}(\alpha^2+\beta^2)^3
			+K_{60}(N-\alpha^2-\beta^2)^3
			+3K_{24}(N-\alpha^2-\beta^2)
			(\alpha^2+\beta^2)(5\alpha^2+\beta^2)
			\\
			&\qquad \qquad \qquad \qquad\qquad\qquad\qquad\qquad
			+3K_{42}(N-\alpha^2-\beta^2)^2(5\alpha^2+\beta^2)
			\Bigr].
		\end{aligned}
	\end{equation}

	\subsection{Symmetric, asymmetric and antisymmetric equilibria}
	\label{sec:fd-phasespace}
	We now focus on standing wave solutions to \eqref{NLSGP_original} of the form 
	\begin{equation}\label{nonlinear_bound_states}
		\psi(x,t) = e^{-i\Om t}\widehat{\psi}(x)
	\end{equation}
	with frequency $\Om$. These correspond to solutions of the form \eqref{psi_soln_polar_coords} with $\theta(t) = -\Om t$ and $\al(t)=\al_{\rm{eq}}, \be(t)=\be_{\rm{eq}}, A(t)=A_{\rm{eq}}$ all constant (ignoring dispersive terms), provided $A_{\rm{eq}}\neq 0$. In this case, transforming to a rotating frame by introducing the change of variables
	\begin{equation}\label{Theta-def}
		\Theta(t)  \coloneqq \theta(t) + \Omega t,
	\end{equation}
	such solutions are given by equilibria of the reduced system -- obtained from \eqref{NLS_polar_exact_system} by setting $R=0$ -- in this rotating frame, i.e. fixed points of the system
	\begin{subequations}\label{reduced_ODE_sys_rotating_frame}
		\begin{align}
			\begin{split}\label{NLS_rotating_alpha_K}
				\dot{\alpha}
				&=\Bigl[
				\Omega_1-\Omega+\dot{\Theta}
				-A^2K_{22}-(\alpha^2+\beta^2)K_{04}
				+hA^4K_{42}
				+h(\alpha^2+\beta^2)^2K_{06}
				+2hA^2(3\alpha^2+\beta^2)K_{24}
				\Bigr]\beta,
			\end{split}
			\\
			\begin{split}\label{NLS_rotating_beta_K}
				\dot{\beta}
				&=-\Bigl[
				\Omega_1-\Omega+\dot{\Theta}
				-3A^2K_{22}-(\alpha^2+\beta^2)K_{04}
				+5hA^4K_{42}
				+h(\alpha^2+\beta^2)^2K_{06}
				+2hA^2(5\alpha^2+3\beta^2)K_{24}
				\Bigr]\alpha,
			\end{split}
			\\
			\begin{split}\label{NLS_rotating_A_K}
				\dot{A}
				&=-\Bigl[
				2K_{22}
				-4h(\alpha^2+\beta^2)K_{24}
				-4h A^2K_{42}
				\Bigr] \alpha\beta  A,
			\end{split}
			\\
			\begin{split}\label{NLS_rotating_Theta_K}
				\dot{\Theta}
				&=\Omega-\Omega_0
				+A^2K_{40}+(3\alpha^2+\beta^2)K_{22}
				-hA^4K_{60}
				-2hA^2(5\alpha^2+\beta^2)K_{42}
				-h(5\alpha^4+6\alpha^2\beta^2+\beta^4)K_{24}.
			\end{split}
		\end{align}
	\end{subequations}
	Solving for the fixed points where $\dot\al=\dot\be=\dot A=\dot\Theta=0$ yields
	\begin{subequations}\label{system_steadystates}
		\begin{align}
			\begin{split}\label{NLS_equilibrium_alpha_K}
				0
				&=\Bigl[
				\Omega_1-\Omega
				-A^2K_{22}-(\alpha^2+\beta^2)K_{04}
				+hA^4K_{42}
				+h(\alpha^4+2\alpha^2\beta^2+\beta^4)K_{06}
				+2hA^2(3\alpha^2+\beta^2)K_{24}
				\Bigr]\beta,
			\end{split}
			\\
			\begin{split}\label{NLS_equilibrium_beta_K}
				0
				&=\Bigl[
				\Omega_1-\Omega
				-3A^2K_{22}-(\alpha^2+\beta^2)K_{04}
				+5hA^4K_{42}
				+h(\alpha^4+2\alpha^2\beta^2+\beta^4)K_{06}
				+2hA^2(5\alpha^2+3\beta^2)K_{24}
				\Bigr]\alpha,
			\end{split}
			\\
			\begin{split}\label{NLS_equilibrium_A_K}
				0
				&=\Bigl[
				2 K_{22}
				-4h(\alpha^2+\beta^2)K_{24}
				-4h A^2K_{42}
				\Bigr] \alpha\beta A,
			\end{split}
			\\
			\begin{split}\label{NLS_equilibrium_Theta_K}
				0
				&=\Omega-\Omega_0
				+A^2K_{40}+(3\alpha^2+\beta^2)K_{22}
				-hA^4K_{60}
				-2hA^2(5\alpha^2+\beta^2)K_{42}
				-h(5\alpha^4+6\alpha^2\beta^2+\beta^4)K_{24},
			\end{split}
		\end{align}
	\end{subequations}
	whose solutions we consider on the level set \eqref{N_finite_diml_conservation}, i.e. $A^2+\alpha^2+\beta^2=N$. Since we are only interested in solutions of this system with $\be=0$ (corresponding to symmetric or asymmetric solutions), setting $\be=0$ in \eqref{system_steadystates} necessitates that
	\begin{subequations}\label{system_FPs_two_eqns}
		\begin{align}
			\begin{split}\label{NLS_equilibrium_beta_K1}
				0
				&=\Bigl[
				\Omega_1-\Omega
				-3A^2K_{22}- \alpha^2K_{04}
				+5 h A^4K_{42}
				+h \alpha^4K_{06}
				+10 h A^2 \alpha^2 K_{24}
				\Bigr]\alpha,
			\end{split} \\
			\begin{split}\label{NLS_equilibrium_Theta_K1}
				0
				&=\Omega-\Omega_0
				+A^2K_{40}+ 3\alpha^2 K_{22}
				-h A^4K_{60}
				-10 hA^2 \alpha^2K_{42}
				- 5 h\alpha^4 K_{24}.
			\end{split}
		\end{align}
	\end{subequations}
	Solving these equations yields the following.

	\subsubsection*{Symmetric states} Symmetric states have pure even symmetry, so $\alpha = \beta = 0$ and $A\neq 0$. If $\al=0$ then \eqref{system_FPs_two_eqns} reduces to the single equation: 
	\begin{equation}
		h A^4 K_{60} - A^2 K_{40} - \Omega + \Omega_0 = 0.
	\end{equation}
	Now using the conservation law \eqref{N_finite_diml_conservation}, we find that symmetric states exist for all $N>0$ and are described by
	\begin{equation}\label{symmetric_states}
		A_*= \sqrt{N}, \quad  \alpha_*=\beta_*=0,\quad \Omega_* = h K_{60} N^2 - K_{40}  N +\Omega_0.
	\end{equation}
	These solutions correspond via \eqref{psi_soln_polar_coords} to the following family of symmetric bound states of \eqref{NLSGP_original},
	\begin{equation}
		\psi(x,t) \sim e^{-i \left ( h K_{60} N^2 - K_{40}  N +\Omega_0  \right )t} \sqrt{N} \psi_0(x).
	\end{equation}

	\subsubsection*{Asymmetric states}
	Asymmetric states are a superposition of symmetric and antisymmetric states, for which $\be=0$ and $ \al A\neq 0$. In this case, from \eqref{system_FPs_two_eqns} we infer:
	\begin{subequations}\label{system_FPs_two_eqns_asym}
		\begin{align}
			\begin{split}\label{NLS_equilibrium_beta_Kasym}
				0
				&=
				\Omega_1-\Omega
				-3A^2K_{22}- \alpha^2K_{04}
				+5 h A^4K_{42}
				+h \alpha^4K_{06}
				+10 h A^2 \alpha^2 K_{24},
			\end{split} \\
			\begin{split}\label{NLS_equilibrium_Theta_Kasym}
				0
				&=\Omega-\Omega_0
				+A^2K_{40}+ 3\alpha^2 K_{22}
				-h A^4K_{60}
				-10 hA^2 \alpha^2K_{42}
				- 5 h\alpha^4 K_{24}.
			\end{split}
		\end{align}
	\end{subequations}
	Adding the previous two equations gives
	\begin{equation*}
		\begin{aligned}
			0=\Om_{10} +(K_{40}-3K_{22})A^2
			+(3K_{22}-K_{04})\alpha^2 +h(5K_{42}-K_{60})A^4
			+10h(K_{24}-K_{42})A^2\alpha^2
			+h(K_{06}-5K_{24})\alpha^4.
		\end{aligned}
	\end{equation*}
	Substituting $A^2=N-\alpha^2$ and recalling \eqref{Q2Q1Q0}, we obtain the following quadratic equation in $\alpha^2$,
	\begin{align}\label{qaudratic_al_squared}
		&-h \,Q_0\alpha^4+ Q_1(N) \alpha^2 + Q_{\mathrm{s}}(N) = 0.
	\end{align}
	Equation \eqref{qaudratic_al_squared} admits two solutions
	\begin{equation}\label{asymmetric_squared_amplitudes_K}
		\begin{aligned}
			\alpha_{*,\rm{I}}^2
			=\frac{Q_1(N)-\sqrt{Q_1(N)^2+4hQ_0Q_{\mathrm{s}}(N) }}{2\,h\,Q_0}, 
			\qquad 
			\alpha_{*,\rm{II}}^2
			=\frac{Q_1(N)+\sqrt{Q_1(N)^2+4hQ_0Q_{\mathrm{s}}(N) }}{2\,h\,Q_0}.
		\end{aligned}
	\end{equation}
	Each solution yields a different family of asymmetric states; we treat them separately. Taking the first expression in \eqref{asymmetric_squared_amplitudes_K}, using $A^2  =N - \al^2$ and equation \eqref{NLS_equilibrium_Theta_Kasym} to compute $\Om$, the first family is given by \vspace{-1mm}
	\begin{subequations}\label{asymmetric_I}
		\begin{align}
			\alpha_{*,\rm{I}} &= \pm\left ( \frac{Q_1(N)-\sqrt{Q_1(N)^2+4hQ_0Q_{\mathrm{s}}(N) }}{2\,h\,Q_0}\right )^{\f{1}{2}}, \quad  \be_{*,\rm{I}}=0,  \quad A_{*,\mathrm{I}} = \sqrt{N - \alpha_{*,\rm{I}}^2}, \\
			\Om_{*,\mathrm{I}}
			&=\Omega_0 - K_{40} N + h K_{60} N^2
			+\bigl[K_{40}-3K_{22}
			+2hN(5K_{42}-K_{60})\bigr] \alpha_{*,\mathrm{I}}^2
			+h(K_{60}-10K_{42}+5K_{24}) \alpha_{*,\mathrm{I}}^4. \label{Omega_asym_I}
		\end{align}
	\end{subequations}
	Requiring $A,\al\in\R$, the family is admissible provided $0< \al^2 < N$. Since $Q_0, h>0$, cf. \eqref{Q0}, we thus require 
	\begin{equation}\label{al_sq_positive}
		0 < Q_1(N) - \sqrt{Q_1(N)^2+4hQ_0Q_{\mathrm{s}}(N) } < 2h Q_0 N.
	\end{equation}
	Only the lower inequality yields nontrivial restrictions on $N$; under \eqref{disc_positive}, it is equivalent to
	\begin{align}\label{inequalities_N_asymI}
		Q_{\mathrm{s}}(N) < 0 \quad\text{and} \quad Q_1(N) >  0.
	\end{align}
	Defining
	\begin{align}\label{Nsm_Nsp_N1}
		N_{\mathrm{s}}^\pm 
		\coloneqq \frac{ 3K_{22}-K_{40} \pm \sqrt{(3K_{22}-K_{40})^2 - 4 h  (5K_{42}-K_{60})\Om_{10}}}{2 h (5K_{42}-K_{60})}, \qquad N_1 \coloneqq  \f{6K_{22} - K_{40} - K_{04}}{2h(10K_{42} - 5K_{24} - K_{60})},
	\end{align}
	and recalling \eqref{signed_constants_K}, the quadratic $Q_{\mathrm{s}}(N)$ is concave up with roots $N_{\mathrm{s}}^\pm$, while $Q_1(N)$ has root $N_1$ with slope $2h(K_{60}+5K_{24}-10K_{42})<0$. Now assuming \eqref{disc_positive} we claim that $N_{\mathrm{s}}^+ < N_1$. Indeed, $D(N_1) = 4 h Q_0 Q_{\rm s}(N_1) >0$, so $Q_{\rm s}(N_1)>0$. Noting that for large $L$ we have $N_{\rm s}^+ \approx N_1$, the claim follows. Hence, solving \eqref{inequalities_N_asymI} shows that 
	\begin{align}\label{permissible_N_values_asymI}
		\alpha_{*,\rm{I}}^2 > 0 
		\iff 
		N_{\mathrm{s}}^-  < N < N_{\mathrm{s}}^+,
	\end{align}
	where \eqref{signed_constants_K} ensures that $N_{\mathrm{s}}^- >0$. A similar calculation for the second expression in \eqref{asymmetric_squared_amplitudes_K} shows that we have a second family of asymmetric states given by \vspace{-2mm}
	\begin{subequations}\label{asymmetric_II}
		\begin{align}
			\alpha_{*,\rm{II}} &= \pm\left ( \frac{Q_1(N)+\sqrt{Q_1(N)^2+4hQ_0Q_{\mathrm{s}}(N) }}{2\,h\,Q_0}\right )^{\f{1}{2}}, \quad  \be_{*,\rm{II}}=0,  	\quad	A_{*,\mathrm{II}} = \sqrt{N - \alpha_{*,\rm{II}}^2},  \\
			\Om_{*,\mathrm{II}}
			&=\Omega_0 - K_{40} N + h K_{60} N^2
			+\bigl[K_{40}-3K_{22}
			+2hN(5K_{42}-K_{60})\bigr] \alpha_{*,\mathrm{II}}^2
			+h(K_{60}-10K_{42}+5K_{24}) \alpha_{*,\mathrm{II}}^4.
		\end{align}
	\end{subequations}
	Again, we require $0<\al^2_{*,\rm{II}}<N$. Hence
	\begin{equation}
		0<Q_1(N)+\sqrt{Q_1(N)^2+4hQ_0Q_{\mathrm{s}}(N) } < 2h \,Q_0 \, N.
	\end{equation}
	This time, only the upper inequality yields nontrivial restrictions on $N$; it is equivalent to
	\begin{align}\label{inequalities_N_asymII}
		2 h Q_0 N - Q_1(N)>0 \quad\text{and} \quad h Q_0 N^2 - N Q_1(N) - Q_{\mathrm{s}}(N) >0.
	\end{align}
	Expanding terms shows
	\begin{align}\label{ineqs_asymII}
		\begin{split}
			h Q_0 N^2 - N Q_1(N) - Q_{\mathrm{s}}(N) &= h (5K_{24}-K_{06})N^2 - (3K_{22}-K_{04}) N - \Omega_{10} = - Q_{\mathrm{a}}(N),\\ 
			2 h Q_0 N - Q_1(N) &= 2h (10K_{24} - 5 K_{42} - K_{06}) N - (6K_{22} - K_{40} - K_{04}) = - Q_{2}(N),
		\end{split}
	\end{align}
	so \eqref{inequalities_N_asymII} requires negativity of both $Q_{\rm a}(N)$ and $Q_2(N)$. Now denote
	\begin{equation}\label{Na_root}
		N_{\mathrm{a}} \coloneqq 
		\frac{3K_{22}-K_{04}
			+\sqrt{(3K_{22}-K_{04})^2+4h(5K_{24}-K_{06})\Om_{10}}}{2h(5K_{24} - K_{06})}, \qquad N_2 \coloneqq \f{6K_{22} - K_{40} - K_{04}}{2h (10K_{24} - 5 K_{42} - K_{06})}.
	\end{equation}
	Under \eqref{signed_constants_K}, $Q_{\mathrm{a}}(N)$ is concave down and has one positive root given by $N_{\mathrm{a}}$, while the linear function $Q_{2}(N)$ has negative slope and positive root $N_2$. Under \eqref{disc_positive}, we claim $N_2 < N_\mathrm{a}$. Indeed, $D(N_2) = \left ( 2 h Q_0 N_2 - Q_1(N_2)\right )^2 + 4 h Q_0 Q_a(N_2) = 4 h Q_0 Q_a(N_2) >0$, so $Q_{\rm a}(N_2) >0$, as claimed. Hence, solving \eqref{inequalities_N_asymII}, we conclude that 
	\begin{align}\label{permissible_N_values_asymII}
		\alpha_{*,\rm{II}}^2 < N 
		\iff 
		N > N_{\rm{a}}.
	\end{align}
	In summary, the families \eqref{asymmetric_I}, \eqref{asymmetric_II} correspond to the following asymmetric bound states of \eqref{NLSGP_original},
	\begin{equation}
		\psi(x,t) \sim e^{-i\Om_{*}t} \left (A_{*} \psi_0(x) +  \al_{*} \psi_1(x) \right ),
	\end{equation}
	which exist for the $N$ values \eqref{permissible_N_values_asymI} in the case of \eqref{asymmetric_I}, and the $N$ values \eqref{permissible_N_values_asymII} in the case of \eqref{asymmetric_II}.

	\subsubsection*{Antisymmetric states}
	
	These states have pure odd symmetry, hence $c_0=0$. As per \cref{rem_A_nonzero}, the co-ordinate system \eqref{c0_c1_in_polar_coords} is not suitable to describe such solutions, for which $A=0$. Hence we derive explicit formulas by directly analyzing the truncated ODE system \eqref{c0_c1_ODE_system} with $\cR=0$. Indeed, observe that $c_0=0$ is an invariant set therein, along which the dynamics for $c_1$ are:
	\begin{equation}\label{c_1_ODE_antisymmetric}
		i \dot{c}_1 = \left ( \Om_1 - K_{04} |c_1|^2 + h K_{06} |c_1|^4 \right ) c_1.
	\end{equation}
	Recalling the reduced conservation law \eqref{N_finite_diml_conservation_reduced_sys}, $\left |c_1(t) \right |^2 = N$ is constant. Solving \eqref{c_1_ODE_antisymmetric}, we thus obtain
	\begin{equation}
		c_1(t) = c_1(0) e^{-i \left ( \Om_1 - K_{04} N + h K_{06} N^2\right )t}.
	\end{equation}
	For standing wave solutions we can take an initial condition with trivial phase, i.e. $c_1(0)=\sqrt{N}$. We thus find that the antisymmetric states exist for all $N\geq0$ and are given by
	\begin{equation}\label{antisymmetric_Omega_N}
		c_0(t)=0, \qquad c_1(t) = \sqrt{N} e^{-i \Om_* t}, \qquad \Om_* = h K_{06} N^2 - K_{04} N + \Om_1.
	\end{equation}
	These solutions correspond to approximate antisymmetric nonlinear bound states of \eqref{NLSGP_original} of the form
	\begin{equation}\label{antisym_NLS_soln}
		\psi(x,t) \sim e^{-i \left ( h K_{06} N^2 - K_{04} N + \Om_1 \right ) t}
		\sqrt{N}\psi_1(x).
	\end{equation}

	\subsection{Stability analysis}
	
	\label{subsec:stability-finite-dim}
	We now consider the stability of the equilibria obtained in the previous section. Writing \eqref{A_al_be_theta_system} in a rotating frame, or equivalently eliminating $\dot\Theta$ from the equations for $\dot\alpha, \dot\beta$ and $\dot A$ in \eqref{reduced_ODE_sys_rotating_frame} yields
	\begin{equation}\label{NLS_rotating_reduced_system_K}
		\begin{aligned}
			\dot{\alpha}
			&=\Bigl[
			\Omega_{10}
			+(K_{40}-K_{22})A^2
			+(3K_{22}-K_{04})\alpha^2
			+(K_{22}-K_{04})\beta^2
			+2hA^2\Bigl(
			(3K_{24}-5K_{42})\alpha^2
			+(K_{24}-K_{42})\beta^2
			\Bigr)
			\\
			&\qquad \qquad \qquad 
			+h(K_{42}-K_{60})A^4
			+h(K_{06}-5K_{24})\alpha^4
			+2h(K_{06}-3K_{24})\alpha^2\beta^2
			+h(K_{06}-K_{24})\beta^4
			\Bigr]\beta,
			\\[1ex]
			\dot{\beta}
			&=-\Bigl[
			\Omega_{10}
			+(K_{40}-3K_{22})A^2
			+(3K_{22}-K_{04})\alpha^2
			+(K_{22}-K_{04})\beta^2
			\\
			&\qquad \qquad \qquad 
			+h(5K_{42}-K_{60})A^4
			+2hA^2\Bigl(
			5(K_{24}-K_{42})\alpha^2
			+(3K_{24}-K_{42})\beta^2
			\Bigr)
			\\
			&\qquad \qquad \qquad \qquad \qquad \qquad 
			+h(K_{06}-5K_{24})\alpha^4
			+2h(K_{06}-3K_{24})\alpha^2\beta^2
			+h(K_{06}-K_{24})\beta^4
			\Bigr]\alpha,
			\\[1ex]
			\dot{A}
			&=\Bigl[
			-2K_{22}
			+4hK_{24}(\alpha^2+\beta^2)
			+4hK_{42}A^2
			\Bigr]\alpha\beta A,
			\\[1ex]
			\dot{\Theta}
			&=\Omega-\Omega_0
			+K_{40}A^2
			+K_{22}(3\alpha^2+\beta^2)
			-hK_{60}A^4
			-2hK_{42}A^2(5\alpha^2+\beta^2)
			-hK_{24}(5\alpha^4+6\alpha^2\beta^2+\beta^4).
		\end{aligned}
	\end{equation}
	Notice the equations for $\alpha$, $\beta$ and $A$ decouple from the equation for $\Theta$. Linearization about an arbitrary solution
	\begin{eqnarray*}
		(\alpha_*(t), \beta_*(t), A_*(t), \Theta_*(t))
	\end{eqnarray*}
	(which corresponds to a solution $(\alpha_*(t), \beta_*(t), A_*(t), \theta_*(t))$ of \eqref{A_al_be_theta_system}, where $\theta_*(t) = \Theta_*(t) -\Om_*t$), gives the linearised perturbation equation
	\begin{equation}\label{linearised_system}
		\partial_t 
		\begin{bmatrix}
			\delta \alpha \\
			\delta \beta \\
			\delta A \\
			\delta \Theta 
		\end{bmatrix}
		= \begin{bmatrix}
			B_{11} & B_{12} & B_{13} & 0 \\
			B_{21} & B_{22} & B_{23} & 0 \\
			B_{31} & B_{32} & B_{33} & 0 \\
			B_{41} & B_{42} & B_{43} & 0
		\end{bmatrix}
		\begin{bmatrix}
			\delta \alpha \\
			\delta \beta \\
			\delta A \\
			\delta \Theta
		\end{bmatrix}
		\eqqcolon B(t) 
		\begin{bmatrix}
			\delta \alpha \\
			\delta \beta \\
			\delta A \\
			\delta \Theta
		\end{bmatrix},
	\end{equation}
	where the somewhat unwieldy entries $B_{ij}$ are given in \cref{sec:appendix_linearisation}. 
	As will be shown below, there is generally a linear phase drift in the $4\times 4$ system \eqref{linearised_system}, owing to a generalized eigenvector associated with the zero eigenvalue with growth in  $\delta\Theta$. Since the $\delta\Theta$ equation decouples from the equations for $\delta \al, \delta\be$ and $\delta A$, we will also consider the reduced $3\times 3$ system
	\begin{equation} \label{linearised_system_tilde}
		\partial_t 
		\begin{bmatrix}
			\delta \alpha \\
			\delta \beta \\
			\delta A
		\end{bmatrix}
		= \begin{bmatrix}
			B_{11} & B_{12} & B_{13} \\
			B_{21} & B_{22} & B_{23} \\
			B_{31} & B_{32} & B_{33} \\
		\end{bmatrix}
		\begin{bmatrix}
			\delta \alpha \\
			\delta \beta \\
			\delta A
		\end{bmatrix}
		\eqqcolon \tilde B(t) 
		\begin{bmatrix}
			\delta \alpha \\
			\delta \beta \\
			\delta A
		\end{bmatrix},
	\end{equation}
	which is unaffected by the phase drift generated by linear growth in $\delta\Theta$. 
	
	\subsubsection*{Linearized dynamics: symmetric equilibria}
	
	For the symmetric equilibrium given in \eqref{symmetric_states}, the linearization is
	\begin{align}\label{B_sym_section_stability}
		B(t) &= \Bsym \coloneqq 
		\begin{pmatrix}
			0 & B_{12} & 0 & 0 \\
			B_{21} &0&0&0 \\
			0&0&0&0 \\
			0&0& B_{43} & 0
		\end{pmatrix},
		\,\,\,\, 
		\begin{cases}
			B_{12} = P_{\mathrm{s}}(N) = \Omega_{10} + (K_{40} - K_{22}) N  + h(K_{42}-K_{60}) N^2, \\
			B_{21} = -Q_{\mathrm{s}}(N) = - \Omega_{10} + (3K_{22}-K_{40})N - h(5K_{42}-K_{60})N^2, \\
			B_{43} = 2 \sqrt N \,(K_{40} - 2 h K_{60} N),
		\end{cases}
	\end{align}
	which has eigenvalues $\lambda_1=\lambda_2=0$ and 
	\begin{equation}
		\lambda_{3,4} =\pm\sqrt{B_{12}B_{21}} = \pm \sqrt{ -P_{\mathrm{s}}(N) Q_{\mathrm{s}}(N)}.
	\end{equation}
	Recalling that the roots of $Q_{\mathrm{s}}$ are $N_{\mathrm{s}}^\pm$, and under our assumptions \eqref{signed_constants_K} and \eqref{more_signed_quadratics}, it follows that $\lambda_{3,4}\in i\R$ when $0<N< N_{\mathrm{s}}^-$ and $N>N_{\mathrm{s}}^+$, while $\lambda_{3,4}\in \R$ when $N_{\mathrm{s}}^-<N<N_{\mathrm{s}}^+$. Notice that the zero eigenvalue has a nontrivial Jordan block corresponding to the variables $\delta\Theta$ and $\delta A$, and in particular that solutions to the linearized system will undergo phase drift. Ignoring this drift and considering only the fixed-power, reduced system in $(\delta \al, \delta \be)$, it follows that the symmetric state is an unstable saddle if $N_{\mathrm{s}}^-<N<N_{\mathrm{s}}^+$, and is a stable elliptic point if $0<N< N_{\mathrm{s}}^-$ or $N>N_{\mathrm{s}}^+$.

	\subsubsection*{Linearized dynamics: asymmetric equilibria}
	
	For either of the asymmetric equilibria \eqref{asymmetric_I} or \eqref{asymmetric_II} with $\be_*=0$, we have
	\begin{subequations}\label{Basym}
		\begin{align}
			B(t) = \Bas \coloneqq \begin{bmatrix}
				0 & B_{12} & 0  & 0\\
				B_{21} & 0 & B_{23} & 0 \\
				0 & B_{32} & 0 & 0 \\
				B_{41} & 0 & B_{43} & 0 
			\end{bmatrix},
		\end{align}
		where
		\begin{equation}
			\begin{cases}
				B_{12}
				=2A_*^2\left (
				K_{22}-2hK_{42}A_*^2-2hK_{24}\alpha_*^2
				\right ),
				\\
				B_{21}
				=-2\alpha_*^2\left (
				3K_{22}-K_{04}
				+10h(K_{24}-K_{42})A_*^2
				+2h(K_{06}-5K_{24})\alpha_*^2
				\right ),
				\\
				B_{23}
				=-2\alpha_*A_*\left (
				K_{40}-3K_{22}
				+2h(5K_{42}-K_{60})A_*^2
				+10h(K_{24}-K_{42})\alpha_*^2
				\right ),
				\\
				B_{32}
				=-2\alpha_*A_*\left (
				K_{22}-2hK_{42}A_*^2-2hK_{24}\alpha_*^2
				\right ),
				\\
				B_{41}
				=2\alpha_*\left (
				3K_{22}-10hK_{42}A_*^2-10hK_{24}\alpha_*^2
				\right ),
				\\
				B_{43}
				=2A_*\left (
				K_{40}-2hK_{60}A_*^2-10hK_{42}\alpha_*^2
				\right ).
			\end{cases}
		\end{equation}
	\end{subequations}
	The eigenvalues of $\Bas$ are $\lambda_1=\lambda_2=0$ and
	\begin{equation}\label{lambda34_asym}
		\lambda_{3,4} = \pm \sqrt{B_{12}B_{21}+B_{23}B_{32}}.
	\end{equation} 
	Recalling $D(N)$ given by \eqref{disc_positive}, a direct computation shows that for the asymmetric families I and II we have
	\begin{align}\label{B1221_B2332}
		B_{12}B_{21} + B_{23}B_{32} = 
		\begin{cases}
			- 4 \al^2_{*,\mathrm{I}} \, ( N - \al^2_{*,\mathrm{I}}) 
			\,Q_{\rm{as}}^{\rm{I}}(N) \,\sqrt{D(N)},  \\
			4 \al^2_{*,\mathrm{II}} \, ( N - \al^2_{*, \mathrm{II}}) 
			\, Q_{\rm{as}}^{\rm{II}}(N) \, \sqrt{D(N)}, 
		\end{cases}
	\end{align}
	respectively, where
	\begin{align*}
		Q_{\rm{as}}^{\rm{I}}(N) & = K_{22} - 2 h K_{42} (N - \al^2_{*,\mathrm{I}}) - 2 h K_{24}\al^2_{*,\mathrm{I}}, \qquad \al^2_{*,\mathrm{I}} \,\,\,\text{given by \eqref{asymmetric_I}},\\
		Q_{\rm{as}}^{\rm{II}}(N) & = K_{22} - 2 h K_{42} (N - \al^2_{*,\mathrm{II}}) - 2 h K_{24}\al^2_{*,\mathrm{II}}, \qquad \al^2_{*,\mathrm{II}}\,\,\,\text{given by \eqref{asymmetric_II}}.
	\end{align*}
	Owing to the sign condition \eqref{disc_positive} and that $\al_*^2, N - \al_*^2 >0$,  stability is therefore determined by the signs of $Q_{\rm{as}}^{\rm{I}}(N) $ and $Q_{\rm{as}}^{\rm{II}}(N)$ for families I and II respectively. We first show that $Q_{\rm{as}}^{\rm{I}}(N)  >0$ for all $\Nsm < N < \Nsp$. A direct calculation gives
	\begin{align}
		Q_{\rm{as}}^{\rm{I}}(N) = \mu(N) + \f{K_{24} - K_{42}}{Q_0} \sqrt{D(N)}, \qquad Q_{\rm{as}}^{\rm{II}}(N) = \mu(N) - \f{K_{24} - K_{42}}{Q_0} \sqrt{D(N)},
	\end{align}
	where $D(N)$ is given by \eqref{disc_positive} and
	\begin{equation}
		\mu(N) \coloneqq K_{22} - \f{(K_{24} - K_{42})(6 K_{22}-K_{40}-K_{04})}{Q_0} - \f{2 h \left (K_{60}K_{24} - K_{06}K_{42} + 5 ( K_{24}^2 - K_{42}^2)\right )}{Q_0} N.
	\end{equation}
	At the endpoints, it follows from the sign of $P_{\mathrm{s}}$ in \eqref{more_signed_quadratics} that 
	\begin{equation}\label{endpoint_sign_Q_as}
		Q_{\rm{as}}^{\rm{I}}(\Nspm) = P_{\mathrm{s}}(\Nspm) / (2\Nspm) >0.
	\end{equation}
	For the interior points, 
	if $\mu(N)\geq 0$ then immediately $Q_{\rm{as}}^{\rm{I}}(N) >0$ due to \eqref{Q0}. On the other hand, observing that the linear function $\mu(N)$ is decreasing since from \eqref{Q0} and \eqref{mu_dash_neg_and_Pi_dashdash_pos_assm} we have
	\begin{equation}
		\mu'(N) = - \f{2 h \left (K_{60}K_{24} - K_{06}K_{42}+ 5 ( K_{24}^2 - K_{42}^2) \right )}{Q_0} < 0,
	\end{equation}
	it follows that any subset of the interval $(\Nsm, \Nsp)$ upon which $\mu(N)<0$, if nonempty, is of the form $(\ell, \Nsp)$ for some $\ell\in [\Nsm,\Nsp)$. In this case $\mu(\Nsp)<0$, hence $Q_{\rm{as}}^{\rm{II}}(\Nsp) < 0$. Defining 
	\begin{equation}
		\Pi(N) \coloneqq Q_{\rm{as}}^{\rm{I}}(N) Q_{\rm{as}}^{\rm{II}}(N) 
		= \mu(N)^2 - \f{(K_{24} - K_{42})^2}{Q_0^2} D(N),
	\end{equation}
	it follows that $\Pi(\Nsp) = Q_{\rm{as}}^{\rm{I}}(\Nsp) Q_{\rm{as}}^{\rm{II}}(\Nsp) <0$. At the left endpoint, if $\ell > \Nsm$ then $\mu(\ell)=0$, and in this case it is clear that $Q_{\rm{as}}^{\rm{II}}(\ell) <0$ and $Q_{\rm{as}}^{\rm{I}}(\ell) >0$, hence $\Pi(\ell)<0$. Otherwise, if $\ell = \Nsm$, then by \eqref{endpoint_sign_Q_as} we have $Q_{\rm{as}}^{\rm{I}}(\ell) >0$, and again $Q_{\rm{as}}^{\rm{II}}(\ell) <0$ since $\mu(\Nsm) \leq 0$. Hence $\Pi(\ell) <0$. Now combining negativity of $\Pi(N)$ at the endpoints with the fact that
	\begin{equation}\label{Pi_is_convex}
		\Pi''(N) = \f{8h^2\left (K_{60}K_{24}^2 - K_{06}K_{42}^2 + 5 K_{42}K_{24}( K_{24} - K_{42})\right )}{Q_0} > 0,
	\end{equation}
	see \eqref{mu_dash_neg_and_Pi_dashdash_pos_assm}, it follows that $\Pi(N)<0$ for all $(\ell,\Nsp)$. Since $Q_{\rm{as}}^{\rm{II}}(N)<0$ for all $N\in(\ell,\Nsp)$, it follows that $Q_{\rm{as}}^{\rm{I}}(N) = \Pi(N) / Q_{\rm{as}}^{\rm{II}}(N) >0$ for all such $N$. Hence $Q_{\rm{as}}^{\rm{I}}(N)>0$ for all $N\in(\Nsm,\Nsp)$. 
	
	The argument that $Q_{\rm{as}}^{\rm{II}}(N) <0$ for $N > \Na$ is similar. If $\mu(N)\leq 0$ then immediately $Q_{\rm{as}}^{\rm{II}}(N) <0$. On the other hand, since $\mu$ is decreasing, any subset of $(\Na,\infty)$ where $\mu(N)>0$ is an interval $(\Na,\ell)$. Again $\Pi<0$ at the boundaries $\Na,\ell$, and hence throughout by \eqref{Pi_is_convex}. Combining this with $Q_{\rm{as}}^{\rm{I}}(N)>0$ on $(\Na,\ell)$, we obtain negativity of $Q_{\rm{as}}^{\rm{II}}(N) $ on $(\Na,\ell)$ and hence for all $N > \Na$.
	
	In summary, again considering the fixed-power reduced phase space with phase removed, it follows from the arguments above that all asymmetric equilibria (family I for $\Nsm < N < \Nsp$ and family II for $N > \Na$) are stable elliptic points.

	\subsubsection*{Linearised dynamics: antisymmetric equilibria}

	Writing $c_j(t)=e^{-i\Omega_*t}z_j(t)$, $j=0,1$, with frequency $\Om_*= \Om_1 - K_{04} N + h K_{06} N^2$, and setting $\cR=0$, the system \eqref{c0_c1_ODE_system} in a rotating frame is
	\begin{equation}\label{z0z1_system}
		\begin{aligned}
			i\dot z_0 &=\bigl(-\Omega_{10}+K_{04}N-hK_{06}N^2\bigr)z_0
			-K_{40}|z_0|^2z_0
			-K_{22}\bigl(2|z_1|^2z_0+\overline{z}_0z_1^2\bigr)
			\\
			&\quad+hK_{60}|z_0|^4z_0
			+ h K_{42}\Bigl(
			6|z_0|^2|z_1|^2z_0
			+z_0^3\overline{z}_1^{\,2}
			+3|z_0|^2\overline{z}_0z_1^2
			\Bigr)
			+ h K_{24}\Bigl(
			3|z_1|^4z_0
			+2|z_1|^2\overline{z}_0z_1^2
			\Bigr),
			\\[1ex]
			i\dot z_1
			&=\bigl(K_{04}N-hK_{06}N^2\bigr)z_1
			-K_{04}|z_1|^2z_1
			-K_{22}\bigl(2|z_0|^2z_1+\overline{z}_1z_0^2\bigr)
			\\
			&\quad+hK_{06}|z_1|^4z_1
			+hK_{24}\Bigl(
			6|z_1|^2|z_0|^2z_1
			+z_1^3\overline{z}_0^{\,2}
			+3|z_1|^2\overline{z}_1z_0^2
			\Bigr)
			+hK_{42}\Bigl(
			3|z_0|^4z_1
			+2|z_0|^2\overline{z}_1z_0^2
			\Bigr).
		\end{aligned}
	\end{equation}
	Here we used
	\[
	\Omega_0-\Omega_*=-\Omega_{10}+K_{04}N-hK_{06}N^2,
	\qquad
	\Omega_1-\Omega_*=K_{04}N-hK_{06}N^2.
	\]
	The antisymmetric state is the equilibrium $\left ( z_0(t), z_1(t)\right )=(0,\sqrt N)$. Linearizing \eqref{z0z1_system} about these solutions via the complex-valued perturbation
	\begin{equation*}
		z_0 = \delta p_{0} + i \,\delta q_0, \qquad z_1 = \sqrt{N} + \delta p_1  + i \,\delta q_1,
	\end{equation*}
	the linearized dynamics are given by
	\begin{align}
		\de{}{t} \begin{bmatrix}
			\delta p_0 \\ \delta q_0 \\ \delta p_1 \\ \delta q_1
		\end{bmatrix} 
		= 
		\begin{bmatrix}
			0 & B_{12} & 0 & 0 \\
			B_{21} & 0 & 0 \\
			0 & 0 & 0 & 0 \\
			0 & 0 & B_{43} & 0
		\end{bmatrix}
		\begin{bmatrix}
			\delta p_0 \\ \delta q_0 \\ \delta p_1 \\ \delta q_1
		\end{bmatrix}, 
		\quad 
		\begin{cases}
			B_{12} = P_{\mathrm{a}}(N) = -\Omega_{10}+(K_{04}-K_{22})N + h (K_{24}-K_{06}) N^2, \\
			B_{21} = Q_{\mathrm{a}}(N) = \Omega_{10}+(3K_{22}-K_{04})N - h (5K_{24}-K_{06}) N^2, \\
			B_{43} = 2N(K_{04}-2hK_{06}N).
		\end{cases}
	\end{align}
	The eigenvalues of this system are $\lambda_1 = \lambda_2 =0$ and
	\begin{equation}
		\lambda_{3,4} = \pm \sqrt{B_{12} B_{21}} = \pm \sqrt{P_{\mathrm{a}}(N) Q_{\mathrm{a}}(N)}.
	\end{equation}
	Under our assumptions \eqref{signed_constants_K} and \eqref{more_signed_quadratics}, it follows that the antisymmetric equilibrium is an unstable saddle of the fixed-power phase-removed system if $Q_{\mathrm{a}}(N) < 0$, i.e. if $N > \Na$, and is a stable elliptic point if $Q_{\mathrm{a}}(N) > 0$, i.e. if $N < \Na$, cf. \eqref{Na_root}.

	\subsubsection*{Bifurcation diagram}

	\begin{figure}
		\begin{center}
			{\label{fig:BD1}\includegraphics[width = 9cm]{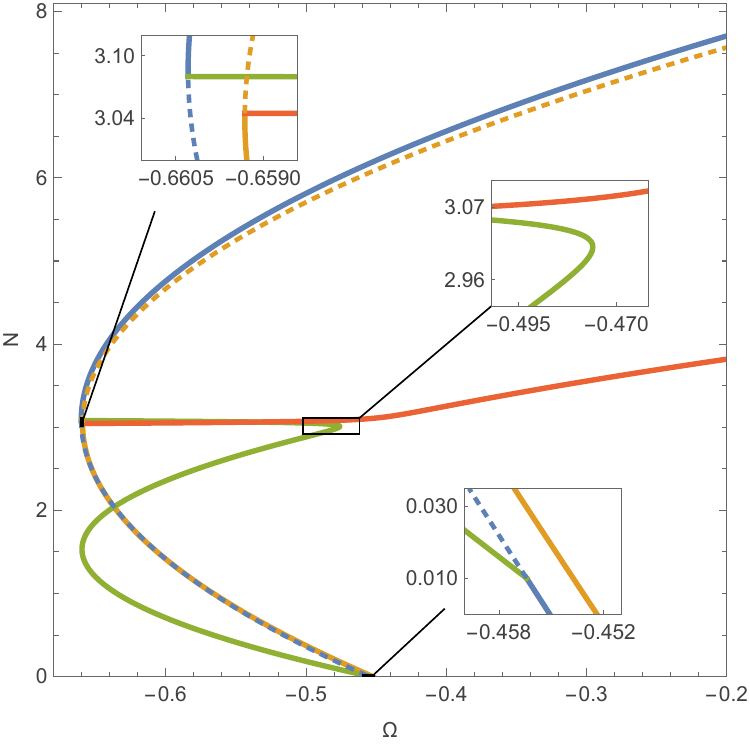} }
			\caption{Bifurcation diagram in the $\Omega N$-plane for the system of ODEs in \eqref{NLS_rotating_reduced_system_K}, with $h=1$,potential $V(x)$ given by \eqref{V_x_step_double_well_potential}, with $d=1, L=5, b=1,$ and $\Om_0, \Om_1$ are given by \eqref{Om0_Om1_example}. The blue and orange branches, bifurcating from $N=0$ at $\Om=\Om_0$ and $\Om = \Om_1$ respectively, describe the symmetric and antisymmetric states \eqref{symmetric_states} and \eqref{antisymmetric_Omega_N}. The green and red branches represent the asymmetric families I and II, \eqref{asymmetric_I} and \eqref{asymmetric_II}, respectively. Asymmetric family I (green) bifurcates out of the symmetric branch at $\Nsm\approx 0.010$ and reconnects to the symmetric branch at $\Nsp\approx 3.080$. At $\Na \approx 3.045$, asymmetric family II, represented by the red branch, bifurcates out of the antisymmetric branch. A dashed line indicates instability while a solid line indicates stability.
			}
			\label{fig_bifurcation_diagram_reduced_system}
		\end{center}
	\end{figure}

	\begin{figure}
		\begin{center}
			\subfigure[$N=0.007$]{\label{fig:phase1}\includegraphics[width = 0.3\linewidth]{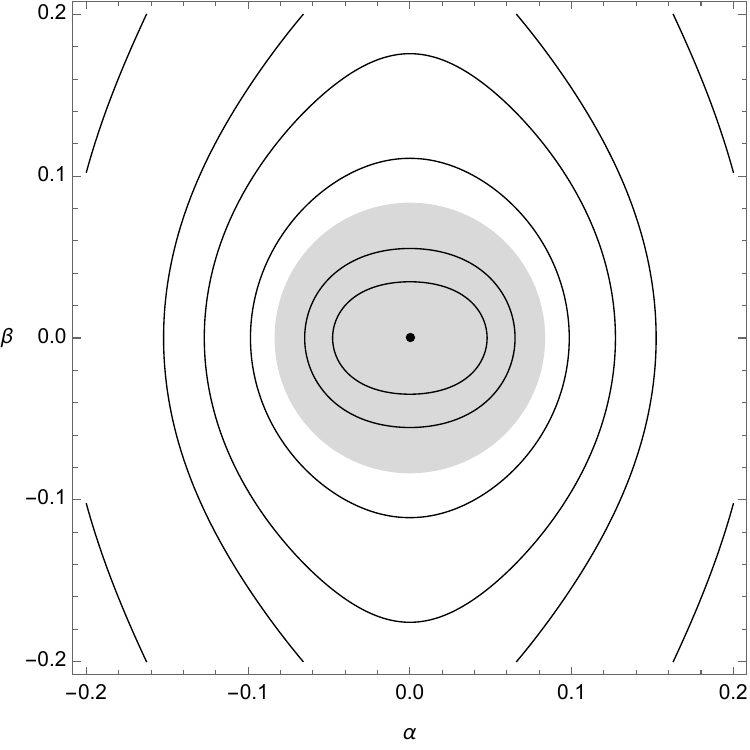}}
			\subfigure[$N=1$]{\label{fig:phase2}\includegraphics[width = 0.3\linewidth]{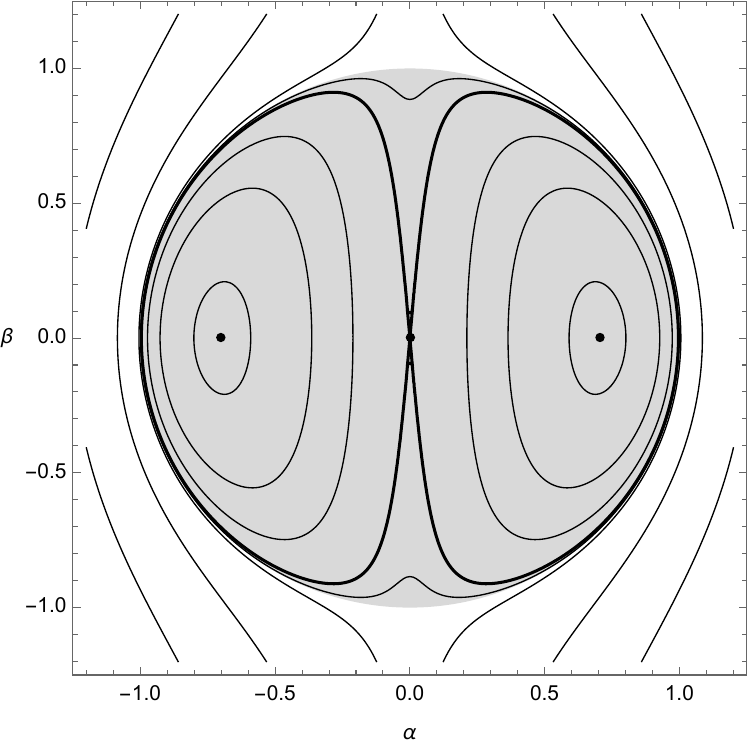}}
			\subfigure[$N=3$]{\label{fig:phase3}\includegraphics[width = 0.295\linewidth]{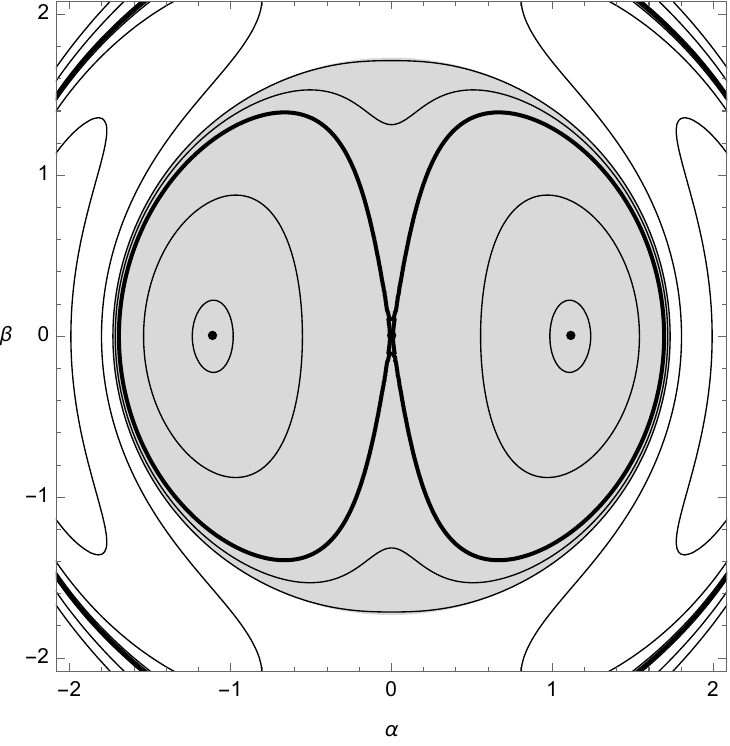}} \\
			\subfigure[$N=3.05$]{\label{fig:phase4}\includegraphics[width = 0.3\linewidth]{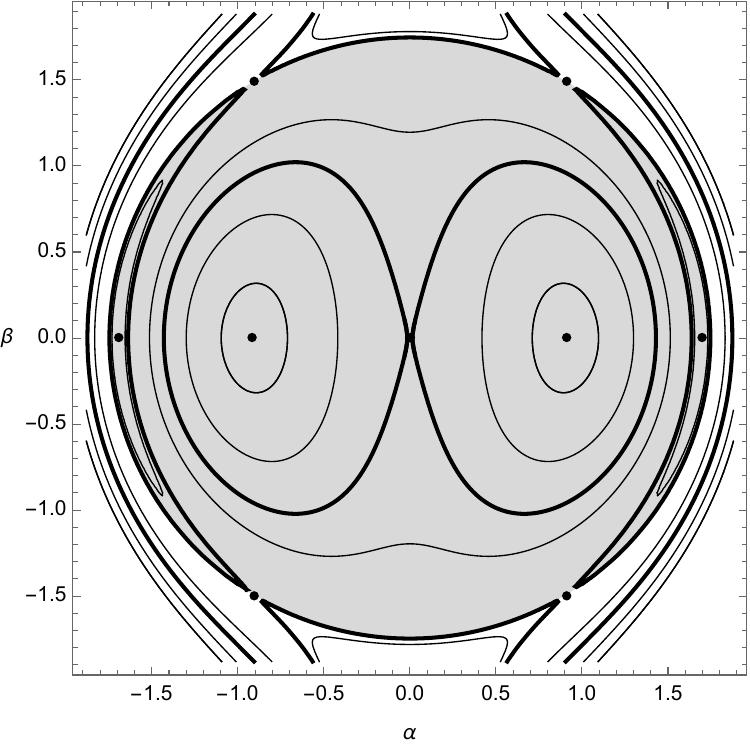}}
			\subfigure[$N=3.07$]{\label{fig:phase5}\includegraphics[width = 0.3\linewidth]{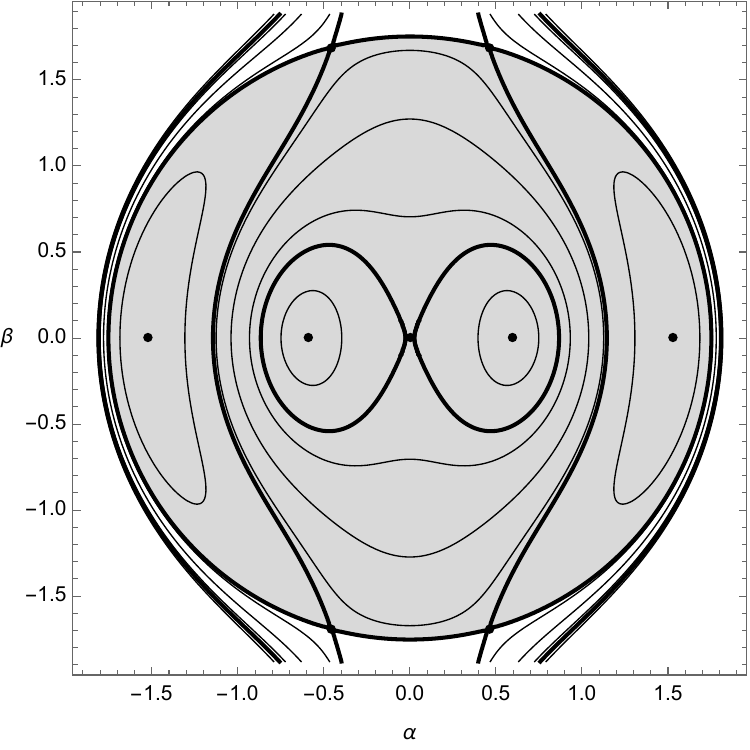}}
			\subfigure[$N=3.15$]{\label{fig:phase6}\includegraphics[width = 0.3\linewidth]{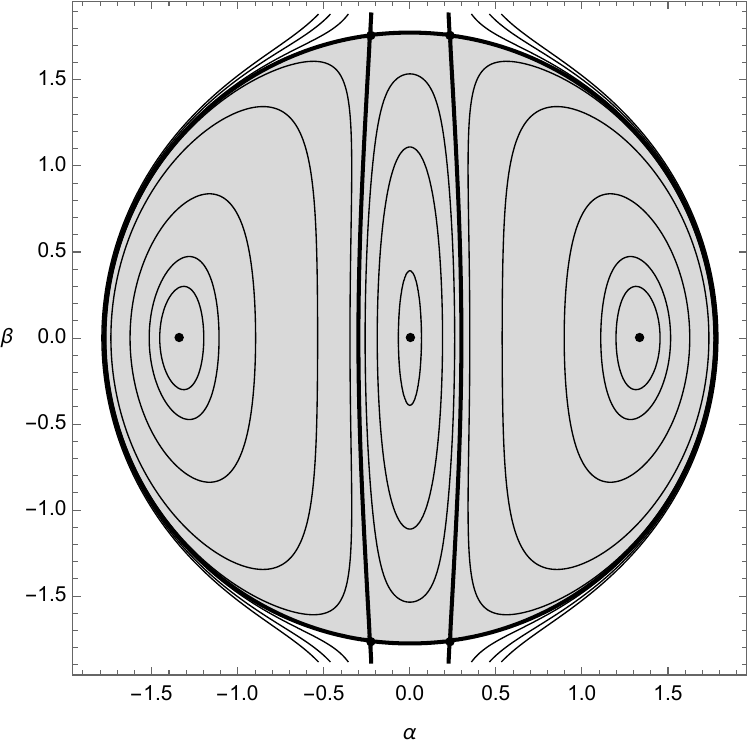}}
		\end{center}
		\caption{Phase portraits for the closed system \eqref{closed_al_be_system}  -- with $h=1$, potential $V(x)$ as in \cref{fig_bifurcation_diagram_reduced_system}, $\Omega_0, \Omega_1$ as in \eqref{Om0_Om1_example}, and values of $N$ indicated -- in the $\alpha\beta$-plane, where orbits are represented as level sets of the Hamiltonian \eqref{Hamiltonian_full_system_with_Ks}. Since $A,\al,\be \in \R$, the conservation condition \eqref{N_finite_diml_conservation} implies that only orbits in the (grey-shaded) regions $\al^2 + \be^2 \leq N$ represent valid solutions. On the boundary $\al^2+\be^2=N$ where $A=0$, the polar chart degenerates, cf. \cref{rem_A_nonzero}, and every point therein represents the same antisymmetric state modulo global phase: $c_0=0, |c_1|=\sqrt N.$ Thus the off-axis boundary saddles are not distinct physical equilibria in these co-ordinates.}
		\label{fig_phase_portraits}
	\end{figure}

	\renewcommand{\thesubfigure}{(\alph{subfigure})}
	\begin{figure}
		\begin{center}
			\subfigure{\includegraphics[width = 0.4\linewidth]{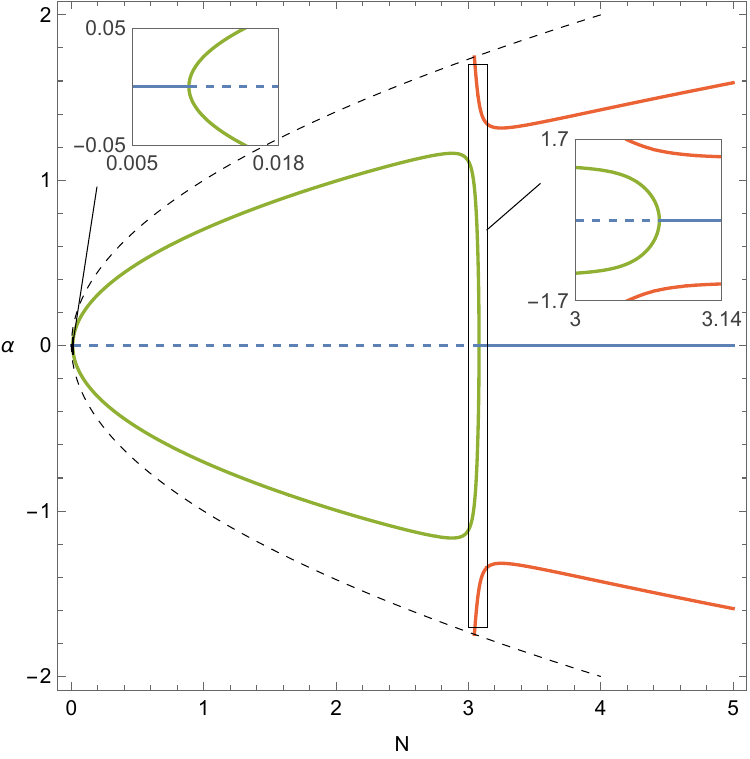}}
		\end{center}
		\caption{Bifurcation diagram of the fixed points of system \eqref{closed_al_be_system} on the $\al$ axis (for which $\be=0$) as a function of $N$ (solid stable, dashed unstable). The blue, green and red branches represent the symmetric, asymmetric I and asymmetric II states respectively. Supercritical pitchfork bifurcations occur at $\Nsm \approx 0.010$ and $\Nsp \approx 3.080$. Adjacent stable elliptic fixed points (for $N>\Na\approx3.045$) are permissible since they are separated by heteroclinic connections between the saddles existing on the boundary of the circular validity region in $\al\be$-phase space, see \cref{fig_phase_portraits}. Since the fixed points satisfy $A^2 +\al^2 = N$, $A,\al\in\R$, this diagram is only valid in the region $\al^2 \leq N$; its boundary is the thin black dashed parabola.}
		\label{fig_alpha_N_bifurcation_diagram}
	\end{figure}
	
	We plot the bifurcation diagram for the reduced ODE system in the $\Om N$-plane in \cref{fig_bifurcation_diagram_reduced_system}. Solution branches describing the symmetric, antisymmetric, and asymmetric I and II states, described by \eqref{symmetric_states}, \eqref{antisymmetric_Omega_N}, \eqref{asymmetric_I} and \eqref{asymmetric_II} respectively, correspond to the blue, orange, green and red branches, respectively. In \cref{fig_phase_portraits} we also plot the corresponding phase diagrams for the closed $\al\be$ system \eqref{closed_al_be_system}. Finally, in \cref{fig_alpha_N_bifurcation_diagram}, we give the bifurcation diagram in the $\al N$-plane, representing the $\al$-values of the symmetric states and both asymmetric families as a function of $N$; recall that the antisymmetric states are not visible in $\al,\be,A,\theta$ co-ordinates, see \cref{rem_A_nonzero}.

	We summarize \cref{fig_bifurcation_diagram_reduced_system} as follows. The symmetric states are stable elliptic points for $0<N<\Nsm$, and undergo a super-critical pitchfork bifurcation at $\Nsm$. There, the symmetric states destabilize to saddles, while a pair of asymmetric states (family I) bifurcate into existence as stable elliptic points. A super-critical pitchfork then occurs at $\Nsp$, where the asymmetric family I branch reconnects to the symmetric branch, the latter regaining stability in a symmetry-restoring bifurcation. Meanwhile, the branch of antisymmetric solutions is stable for $0<N<\Na$. It destabilizes in a super-critical pitchfork bifurcation at $\Na$, where the stable asymmetric family II branch bifurcates into existence for $N>\Na$. Fold bifurcations for asymmetric family I are described by critical points of $\Omega_{*,\rm I}(N)$ that lie in the open interval $\left (\Nsm, \Nsp \right )$.

	\section{The shadowing theorem}\label{sec:main_theorem}
	
	Having established the bifurcation structure of the reduced ODE system, we now focus our attention on the shadowing theorem occurring at small $N$. We work in a regime near the critical value $\Nsm$ which hereafter we denote
	\begin{equation}
		\Ncr \coloneqq N_{\mathrm{s}}^- =  \frac{ 3K_{22} - K_{40} - \sqrt{(3K_{22}-K_{40})^2 - 4 h  (5K_{42}-K_{60}) \Om_{10}}}{ 2 h (5K_{42}-K_{60})} 
	\end{equation}
	and introduce an asymptotic parameter $\tau$ as follows. 
	\begin{hypo}\label{hypo:parameters}
		We assume that
		\begin{align}\label{tau_critical_regime}
			|\Ncr - N |= \tau, \qquad \Ncr = \tau^\gamma,
		\end{align} 
		for some $0<\tau \ll 1$ and some $0<\gamma < 1$ to be chosen later. Thus, we work in the regime of power values $N$ such that 
		\begin{equation}
			0 < |N - \Ncr | = \tau \ll \Ncr = \tau^\gamma \ll 1.
		\end{equation}
	\end{hypo}
	We are ready to state the shadowing theorem. Roughly speaking, the theorem states that, \emph{if} there exists a periodic solution to \eqref{ODE_polar2} whose period is not too large as a function of $\tau$, and whose fundamental solution matrix associated with the linearized dynamics is "small enough" in norm, \emph{then} there exists a solution to the NLS/GP equation \eqref{NLSGP_original} that shadows this periodic orbit on long but finite timescales. 
	
	\begin{thm}\label{thm:main_theorem}
		Assume \cref{hypo:parameters}. There exists $\tau_0>0$ sufficiently small such that for all $0<\tau<\tau_0$ and $\f{7}{9} <\gamma <1$, the following holds. Denote by 
		\[
		\tilde\sigma(t) = \left (\tilde\al(t), \tilde\be(t), \tilde A(t)\right )
		\]
		a periodic solution to \eqref{ODE_polar2} satisfying the following three assumptions:
		\begin{enumerate}
			\item Its period $\Tp(\tau)$ satisfies the growth bound
			\begin{equation}\label{Tperiod}
				\Tp(\tau) \lesssim \tau^{-\f{\gamma+1}{2}}.
			\end{equation}
			\item The fundamental solution matrix of the linearized dynamics associated with $\tilde{\sigma}(t)$ satisfies:
			\begin{equation}\label{duhamel_bound}
				0<s, t < T_*(\tau) \im \|\tilde M(t)\tilde M^{-1}(s)\| \lesssim  \tau^{\f{\gamma-1}{2}}, \qquad T_*(\tau) \coloneqq T_{\rm{period}}(\tau)\tau^{-\e} \,\,\,\text{for}\,\,\e>0 \,\,\,\text{fixed below}.
			\end{equation}
			\item It is a small amplitude orbit about one of the elliptic equilibria of \eqref{ODE_polar2}, i.e. symmetric states when $N < \Ncr$ and asymmetric states when $N > \Ncr$, satisfying the bounds \eqref{amplitude_bounds}, see \cref{prop_existence}. 
		\end{enumerate}
		Fix $\e>0$ sufficiently small. Then, there exist $\delta_0, \delta_1>0$ depending on $\e, \gamma$ such that the following holds. Consider initial data of the form
		\begin{align*}
			u_0(x) = e^{i \theta_0} \left ( \tilde A(0) \psi_0(x) + [\tilde \al(0) + i \tilde \be(0)] \psi_1(x) \right )
		\end{align*}
		with $\theta_0\in\R$ chosen arbitrarily. Then, there exists a solution $u(x,t)$ of \eqref{NLSGP_original} shadowing the periodic orbit $\tilde{\sigma}$ of \eqref{ODE_polar2} of the form
		\begin{equation}\label{shadowing_soln}
			u(x,t) = e^{i\theta(t)} \left (  (\tilde A(t) + \eta_A(t)) \psi_0(x) + [(\tilde \al(t)+\eta_\al(t) ) + i(\tilde \be(t)+\eta_\be(t))]\psi_1(x)  + \tilde R(x,t) +w(x,t) \right ).
		\end{equation} 
		Here, $\theta$ is $C^1[0,T_*(\tau)]$, and the remainder terms $\eta_\al, \eta_\be, \eta_A, \tilde R, w$ are all ``small enough" in the following sense:
		\begin{enumerate}
			\item The function $\tilde R$ satisfies
			\[
			\| \tilde R\|_{L_t^\infty(I; L_x^\infty)} \lesssim \tau^{1+\delta_0}
			\]
			and is the solution of
			\begin{equation}\label{R_tilde_driven}
				i \tR_t =(H_L - \Omega_0) \tR + v(\tilde\sigma)
				\tR + P_c F_b(\tilde{\sigma}), \qquad \tilde R(0) = 0,
			\end{equation}
			where $F_b$ is given in \eqref{Fb1} and $v(\sigma)$ is given in \eqref{v_sigma_phase_equation}.
			\vspace{2mm}
			\item We have $\eta = \left (\eta_\al, \eta_\be, \eta_A\right ) \in C^1([0,T_*(\tau)], \R^3)$ and $w \in L_t^\infty H_x^1 \cap L_t^4 L_x^\infty$ with the bounds 
			\begin{equation}\label{eta_w_bound_theorem}
				\|\eta \|_{L_t^\infty([0,T_*(\tau)])}+\|w\|_{L_t^\infty([0,T_*(\tau)];H_x^1)} + \| w \|_{L_t^4([0,T_*(\tau)];L_x^\infty)} \lesssim \tau^{\f{1}{2}+\delta_1},
			\end{equation}
			for all $t\in I = [0,T_*(\tau)]$. 
		\end{enumerate}
	\end{thm}
	\begin{remark}
		The inequalities that $\delta_1, \e$ and $\gamma$ must satisfy are given in \eqref{final_constraints}. An instance where this holds, for example, is $\gamma = 8/9,$ $\varepsilon = 5/144$ and $\delta_1 = 5/48$.
	\end{remark}
	
	Our goal hereafter will be to prove \cref{thm:main_theorem}, as well as to show that \emph{there indeed exist} periodic orbits of the finite-dimensional model that satisfy the three conditions of \cref{thm:main_theorem} (and hence are shadowed by solutions to NLS/GP). The latter is given in the following proposition.

	\begin{prop}\label{prop_existence}
		Assume \cref{hypo:parameters}, and fix $7/9<\gamma<1, \e>0$ and $\delta>1+2\e -\gamma$. There exists $\tau_0>0$ such that for $0<\tau<\tau_0$, the system \eqref{closed_al_be_system} has periodic solutions $(\tilde\al(t), \tilde \be(t))$, which via conservation of $N$ i.e. \eqref{N_finite_diml_conservation} determine a periodic function $\tilde A(t)$ such that:
		\begin{align}\label{amplitude_bounds}
			\begin{split}
				\text{Sub-critical} \,\,\, (N < \Ncr):  \quad  \tilde A(t)^2 & \lesssim \tau^\gamma, \quad \tilde{\al}(t)^2 + \tilde\be(t)^2 \lesssim\tau^{1+\delta}, \\
				\text{Super-critical} \,\,\, (N > \Ncr): \quad \tilde A(t)^2 & \lesssim \tau^\gamma, \quad |\tilde{\al}(t)-\al_{\rm{eq}}|^2 + \tilde\be(t)^2 \lesssim\tau^{1+\delta}, \quad \tilde{\al}(t)^2 + \tilde\be(t)^2 \lesssim\tau,\\
			\end{split}
		\end{align}
		uniformly in $t$. The periods of these orbits satisfy the bound \eqref{Tperiod} required in \cref{thm:main_theorem}, while the fundamental matrix solution $\tilde M(t)$ of the linearized system \eqref{linearised_system_tilde} associated with these periodic orbits satisfies the bound \eqref{duhamel_bound}.
	\end{prop}
	
\begin{figure}
		\begin{center}
			\includegraphics[width = 0.3\linewidth]{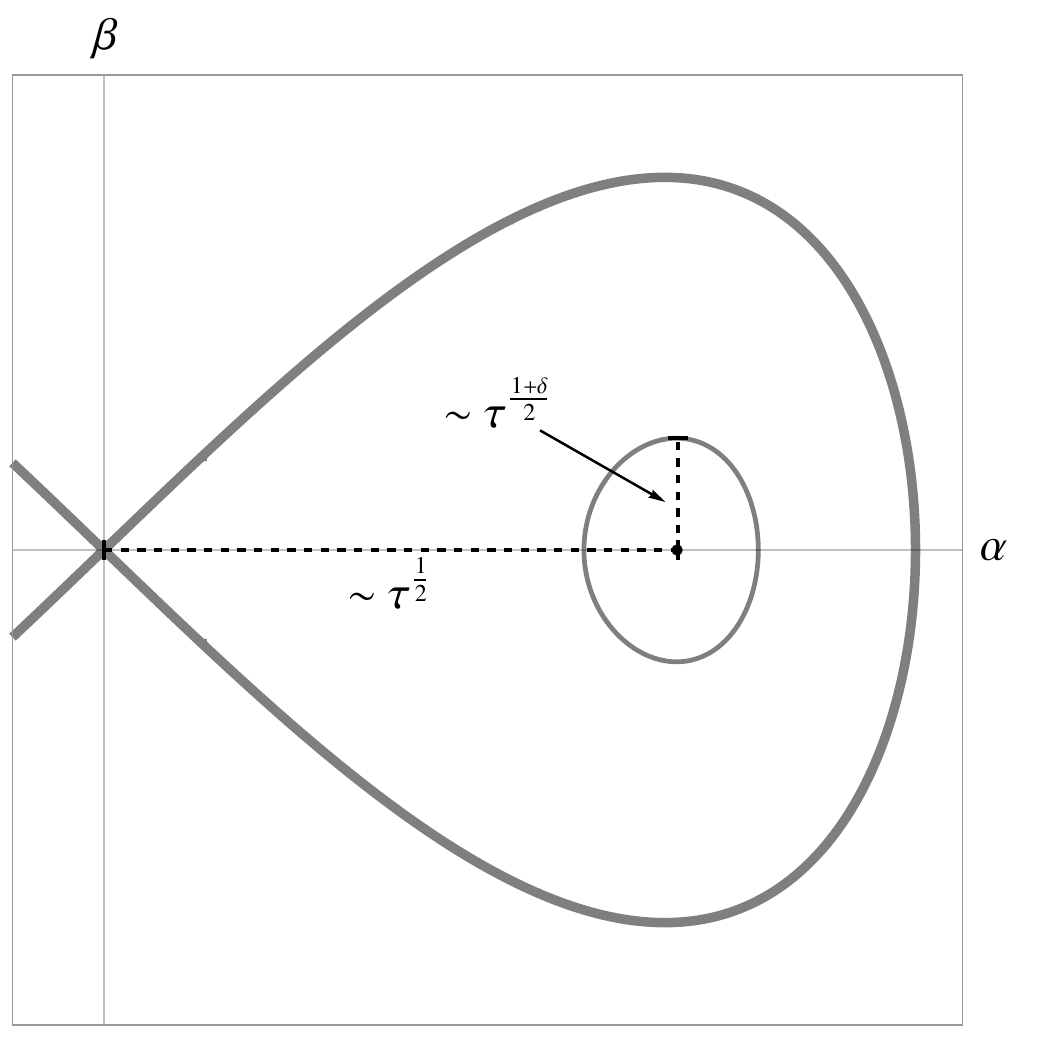}
		\end{center}
		\caption{A schematic of the orbits we consider in the super-critical case indicating the size of the orbit amplitude relative to the equilibrium $(\tau^{\f{1+\delta}{2}} )$, which is smaller than the equilibrium amplitude ($\tau^{\f{1}{2}}$), where $\delta>0$. Thus $|\al_{\rm{eq}}|^2 + |\be_{\rm{eq}}|^2 = |\al_{\rm{eq}}|^2 \sim \tau$, while the orbits we consider satisfy $|\tilde{\al} - \al_{\rm{eq}}|^2 + |\tilde{\be}|^2 \sim \tau^{1+\delta}$.}
		\label{fig_schematic_tau_delta}
	\end{figure}

	\begin{remark}
		Following \cite{MW}, we introduce the exponent $\delta$ to restrict our analysis to orbits of \eqref{closed_al_be_system} about the equilibria whose amplitudes are small \emph{relative to} the asymptotic parameter $\tau$. In the super-critical case, the nonzero equilibria $(\pm\alpha_{\mathrm{eq}},0)$ satisfy $|\alpha_{\mathrm{eq}}|^2\lesssim \tau$. Hence, in this case, the relevant orbits remain close to these equilibria and well separated from the homoclinic orbit. This justifies estimating the norm of the principal fundamental solution matrix for the associated linearized system via that of the equilibrium linearization. See \cref{fig_schematic_tau_delta}. Note  the lower bound for $\delta$ ensures that the orbit is close enough to the equilibrium to ensure the propagator estimate holds over the time interval $T_*(\tau)$ defined by $\epsilon$, see \cref{lem_MtMs_inv_estimate}. The lower bound of 7/9 for $\gamma$ will be proven in \cref{sec:contraction_mapping}.
	\end{remark}

	\section{Existence of the relevant orbits of the reduced system}\label{sec:existence_orbits}
	
	This section is dedicated to the proof of \cref{prop_existence}, in which we prove the existence of orbits satisfying the assumptions of \cref{thm:main_theorem}.
	
	First, note that the neighbourhoods of the stable elliptic fixed points in \eqref{closed_al_be_system} (i.e. \eqref{symmetric_states} for $N = \Ncr - \tau$ and \eqref{asymmetric_I} for $N = \Ncr +\tau$) are foliated by periodic orbits. The proof is identical to that of \cite[Proposition 3.1]{MW}. For the amplitude bounds \eqref{amplitude_bounds}, in the sub-critical case $N=\Ncr - \tau$, the order of $A^2$ is immediate from \eqref{symmetric_states} and our assumption \eqref{tau_critical_regime}, while the order of $|\tilde\al|^2+ |\tilde{\be}|^2$ can be chosen arbitrarily due to the foliation of phase space by elliptic orbits about zero. In the super-critical case ($N=\Ncr+\tau$), the bounds follow from leading order expansions of \eqref{asymmetric_I} in $\tau$. 
	
	Next, we show that the relevant small-amplitude periodic orbits can be chosen to satisfy the required period estimate.

	\begin{lem}\label{lemma:periods}
		Assume \cref{hypo:parameters}. Periodic orbits of \eqref{closed_al_be_system} existing near the elliptic equilibria and satisfying the amplitude bounds in \eqref{amplitude_bounds} can be chosen so that their period satisfies $\Tp(\tau) \lesssim  \tau^{-\f{\gamma+1}{2}}$.
	\end{lem}
	\begin{proof}
		We consider the sub- and super-critical cases separately. For the sub-critical case, we linearize by substituting
		\begin{align}
			\al(t) = \rho h_1(t), \qquad \be(t) = \rho h_2(t),
		\end{align}
		with $\rho>0$ small into \eqref{closed_al_be_system}. After eliminating $h_2$, we find that
		\begin{align}\label{h1_system_N}
			\ddot{h}_1 =  - P_{\rm{s}}(N) Q_{\rm{s}}(N)  h_1 +  \cO( \rho^2 |\pmb{h}|^3), \qquad \pmb{h}=(h_1,h_2)^\top.
		\end{align} 
		The period for orbits near the origin thus satisfies
		\begin{align}\label{T0_minus}
			T =  T_0^- + \cO(\rho^2), \qquad T_0^- = \f{2\pi}{\big [ P_{\mathrm s}(N)Q_{\mathrm s}(N) \big ]^{1/2}}.
		\end{align}
		To determine the size of $T_0^-$ in terms of $\tau$, note that rearranging $Q_{\mathrm{s}}(\Ncr)=0$ yields  
		\begin{equation}\label{o10_Ncr}
			\Om_{10} = (3K_{22} - K_{40}) \Ncr - h (5K_{42} - K_{60}) \Ncr^2, 
		\end{equation}
		so that, from \eqref{Q2Q1Q0}, \eqref{more_signed_quadratics},
		\begin{equation}\label{PsQs_Ncr}
			\begin{aligned}
				P_{\mathrm s}(N)
				&=(3K_{22}-K_{40})N_{\mathrm{cr}}
				+(K_{40}-K_{22})N + h(K_{42}-K_{60})N^2
				-h(5K_{42}-K_{60})N_{\mathrm{cr}}^2, \\
				Q_{\mathrm s}(N)
				&=(N_{\mathrm{cr}}-N)
				\bigl[3K_{22}-K_{40}
				-h(5K_{42}-K_{60})(N+N_{\mathrm{cr}})\bigr].
			\end{aligned}
		\end{equation}
		Now using $\Ncr = \tau^\gamma$, $ \Ncr - N = \tau$ and \eqref{PsQs_Ncr}, we find
		\begin{align*}
			T_0^- &= 2\pi \big [ P_{\mathrm s}(\tau^\gamma - \tau)\big]^{-1/2} \big[Q_{\mathrm s}(\tau^\gamma - \tau) \big ]^{-1/2}, \\
			&=  2\pi \big [ (3K_{22}-K_{40})\tau^\gamma
			+(K_{40}-K_{22})(\tau^\gamma - \tau) + h(K_{42}-K_{60})(\tau^\gamma - \tau)^2
			-h(5K_{42}-K_{60})\tau^{2\gamma} \big ]^{-1/2}  \times \\
			& \qquad \qquad \times \big[ \tau
			\big( 3K_{22}-K_{40}
			-h(5K_{42}-K_{60})( 2\tau^\gamma - \tau ) \big)\big]^{-1/2}, \\
			&= 2\pi\tau^{-\f{\gamma+1}{2}}
			\Bigl[2K_{22} + \cO(\tau^{1-\gamma} + \tau^\gamma)
			\Bigr]^{-1/2}
			\bigl[3K_{22}-K_{40} +\cO(\tau^{\gamma})
			\bigr]^{-1/2}  \lesssim\tau^{-\f{\gamma+1}{2}}.
		\end{align*}
		Note that since $K_{22}>0$ and $3K_{22}-K_{40}>0$, the upper bound is justified provided $\tau$ is sufficiently small.
		For the super-critical case we use a similar calculation. Linearizing \eqref{closed_al_be_system} about the elliptic fixed points \eqref{asymmetric_I} via
		\begin{equation}
			\al(t) = \al_{\rm{*,I}} + \rho h_1(t) =  \pm\left(
			\frac{Q_1(N)-\sqrt{Q_1(N)^2+4hQ_0Q_{\rm s}(N)}}{2hQ_0}
			\right)^{1/2}+\rho h_1(t), \qquad \be(t) = \rho h_2(t),
		\end{equation}
		with $\rho>0$ small, one can show the relevant second order equation in $h_1$ is now (recall \eqref{Q2Q1Q0})
		\begin{equation}\label{eq:period_supercritical_second_order_K}
			\begin{split}
				\ddot h_1
				&=-4 \al_{\rm{*,I}}  ^2(N - \al_{\rm{*,I}} ^2)
				\bigl[K_{22}-2hK_{42}(N- \al_{\rm{*,I}} ^2)
				-2hK_{24} \al_{\rm{*,I}} ^2\bigr]
				\sqrt{Q_1(N)^2+4hQ_0Q_{\rm s}(N)}\,
				h_1 +\cO(\rho|\pmb h|^2).	
			\end{split}
		\end{equation}
		Thus the period of oscillation near these equilibria satisfies
		\begin{equation}\label{T0_plus}
			T = T_0^+ +  \cO(\rho), \quad T_0^+ = \f{\pi}{\Big[   \al_{\rm{*,I}}^2 (N - \al_{\rm{*,I}} ^2)
				\bigl[K_{22}-2hK_{42}(N- \al_{\rm{*,I}} ^2)
				-2hK_{24} \al_{\rm{*,I}} ^2\bigr]
				\sqrt{Q_1(N)^2+4hQ_0Q_{\rm s}(N)}  \Big]^{1/2}}.
		\end{equation}
		Substituting $\Ncr = \tau^\gamma$, $N - \Ncr = \tau$, as in the sub-critical case we expand the expression under the square root in $\tau$. Using the expansion
		\begin{equation}
			\al_{\rm{*,I}}^2  = \f{3K_{22} - K_{40}}{6K_{22} -K_{40} - K_{04}} \tau + \cO( \tau^{1+\gamma} + \tau^2 )
		\end{equation}
		a tedious calculation shows that, with $7/9 < \gamma <1$, 
		\begin{equation}
			\begin{aligned}
				\al_{\rm{*,I}}^2 \left (\tau^\gamma+\tau - \al_{\rm{*,I}} ^2\right )
				\bigl[K_{22}
				-2hK_{42}\left (\tau^\gamma+\tau - \al_{\rm{*,I}} ^2\right )
				-2hK_{24} \al_{\rm{*,I}} ^2\bigr] &\sqrt{Q_1(\tau^\gamma+\tau)^2+4hQ_0Q_{\rm s}(\tau^\gamma+\tau)} 
				\\
				&= 
				K_{22}(3K_{22}-K_{40})\,\tau^{1+\gamma} + \cO(\tau^2 +\tau^{2+\gamma}),
			\end{aligned}
		\end{equation}
		from which it follows that $T_0^+ \lesssim \tau^{-\f{\gamma+1}{2}}$.
		To justify that the higher order terms in $\rho$ in \eqref{T0_minus} and \eqref{T0_plus} are also $\cO(\tau^{-(1+\gamma)/2})$, a Poincar\'e continuation argument, as in \cite[Appendix B]{MW}, yields a family of nearby periodic orbits whose periods converge to the linearized period \(T_0^\pm(\tau)\) as their amplitude tends to zero.  We omit the details. Choosing the orbits sufficiently small for each \(\tau\), we can ensure that both the amplitude bounds in \eqref{amplitude_bounds} and the period estimate \eqref{Tperiod} hold. 
	\end{proof}
	
	Towards \cref{prop_existence}, it remains to prove the norm bound \eqref{duhamel_bound} for the propagator of the linearized system associated with small-amplitude periodic orbits. We first give bounds on the propagators at the fixed points. 
	
	\begin{lem}\label{lemma:PFSM_bound_equilibria}
		Assume \cref{hypo:parameters}.  The principal fundamental solution matrices solving the linearized systems \eqref{linearised_system_tilde} associated with the symmetric equilibrium at $N = \Ncr -\tau$ and the family I asymmetric equilibria at $N = \Ncr +\tau$ satisfy
		\begin{align}\label{asym_PFSM_bound}
			\sup_{t \geq 0}\left \|e^{\Bsymt t} \right \| \lesssim \tau^{\f{\gamma-1}{2}}, \qquad   \sup_{t\geq 0} \left \|e^{\Bast t} \right \| \lesssim \tau^{\f{\gamma-1}{2}}.
		\end{align}
	\end{lem}
	\begin{proof}
		For the symmetric states in the sub-critical case (so $\tau = \Ncr - N>0$), recalling \eqref{B_sym_section_stability} and \eqref{PsQs_Ncr} we have
		\begin{align}\label{B_tilde_sym}
			\Bsymt &= \begin{bmatrix}
				0 & B_{12} &  0 \\
				B_{21} & 0  & 0  \\
				0 & 0 & 0 
			\end{bmatrix},
		\end{align}
		where
		\begin{equation}
			\begin{aligned}
				B_{12} &= P_{\rm s}(N) = 2K_{22}\tau^\gamma+(K_{22}-K_{40})\tau
				-4hK_{42}\tau^{2\gamma}-2h(K_{42}-K_{60})\tau^{1+\gamma}
				+h(K_{42}-K_{60})\tau^2, \\
				B_{21} &= -Q_{\rm s}(N) = -\tau\bigl[
				3K_{22}-K_{40}
				-h(5K_{42}-K_{60})(2\tau^\gamma-\tau)
				\bigr].
			\end{aligned}
		\end{equation}
		It follows from \eqref{signed_constants_K} that for sufficiently small $\tau$ we have $B_{12}>0$ and $B_{21} <0$. Hence 
		\begin{align}
			e^{\Bsymt t} = \begin{bmatrix}
				\cos(\sqrt{B_{12} \,|B_{21}|} t) & \sqrt{\f{B_{12}}{|B_{21}|}} \sin (\sqrt{ B_{12} |B_{21} |} t) & 0 \\
				-  \sqrt{\f{|B_{21}|}{B_{12}}} \sin (\sqrt{ B_{12} \,|B_{21}|} t) & \cos(\sqrt{ B_{12} \,| B_{21} |} t) & 0 \\ 0 & 0 & 1
			\end{bmatrix}.
		\end{align}
		Expanding the coefficients in the off-diagonal entries of the upper two by two submatrix in $\tau$ yields
		\begin{align}
			\sqrt{\frac{B_{12}}{|B_{21}|}}
			=
			\sqrt{\frac{2K_{22}}{3K_{22}-K_{40}}}\,
			\tau^{\f{\gamma-1}{2}}
			\bigl[1+ \cO(\tau^\gamma + \tau^{1-\gamma})\bigr], \qquad 
			\sqrt{\frac{|B_{21}|}{B_{12}}} 
			= 
			\sqrt{\frac{3K_{22}-K_{40}}{2K_{22}}}\,
			\tau^{\f{1-\gamma}{2}}
			\bigl[1+ \cO(\tau^\gamma + \tau^{1-\gamma})\bigr].
		\end{align}
		Since $0<\gamma<1$, it follows that $\sup_{t\geq 0}\|e^{\Bsymt t}\|\lesssim \tau^{\frac{\gamma-1}{2}}$. On the other hand, for the asymmetric states above the critical threshold ($\tau = N-\Ncr>0$), using \eqref{asymmetric_I} and \eqref{o10_Ncr} in \eqref{Basym} and (arduously) expanding in $\tau$ shows
		\begin{align}\label{B_tilde_asym}
			\Bast &= \begin{bmatrix}
				0 & B_{12} & 0  \\
				B_{21} & 0 & B_{23} \\
				0 & B_{32} & 0
			\end{bmatrix},
		\end{align}
		where
		\begin{equation}\label{asym_B_tau_expansions}
			\begin{aligned}
				B_{12}
				={}&2K_{22}\tau^\gamma-4hK_{42}\tau^{2\gamma}
				+\frac{2K_{22}(3K_{22}-K_{04})}
				{6K_{22}-K_{40}-K_{04}}\,\tau
				+O(\tau^{1+\gamma}),\\
				B_{21}
				={}&-\frac{2(3K_{22}-K_{40})(3K_{22}-K_{04})}
				{6K_{22}-K_{40}-K_{04}}\,\tau
				+O(\tau^{1+\gamma}),\\
				B_{23}
				=&2\sgn  \al_*(3K_{22}-K_{40})
				\sqrt{\frac{3K_{22}-K_{40}}{6K_{22}-K_{40}-K_{04}}}\,
				\tau^{(1+\gamma)/2}
				\bigl[1+\cO(\tau^\gamma + \tau^{1-\gamma})\bigr],\\
				B_{32}
				=&-\sgn \al_* 2 K_{22}
				\sqrt{\frac{3K_{22}-K_{40}}{6K_{22}-K_{40}-K_{04}}}\,
				\tau^{(1+\gamma)/2}
				\bigl[1+\cO(\tau^\gamma + \tau^{1-\gamma})\bigr].
			\end{aligned}
		\end{equation} 
		For $\tau$ small we see that $B_{12}>0, B_{21} <0$, $\sgn B_{23} = \sgn  \al_*$ and $\sgn B_{32} = -\sgn \al_*$. Exponentiating \eqref{B_tilde_asym} in this regime then produces the exact formula 
		\begin{align*}
			e^{\Bast t} = \begin{bmatrix}
				\dfrac{B_{12} \left| B_{21}\right|  \cos \left(t |\lam_{3}|  \right)+ |B_{23}| \left| B_{32}\right| }{|\lam_{3}|^2 } 
				& \dfrac{B_{12} \sin \left(t |\lam_{3}| \right)}{|\lam_{3}|}
				& -\sgn\al_*\dfrac{B_{12} |B_{23}| \left(\cos \left(t |\lam_{3}|\right)-1\right)}{|\lam_{3}|^2  } \vspace{1.5mm}\\
				-\dfrac{\left| B_{21}\right|  \sin \left(t |\lam_{3}| \right)}{|\lam_{3}| }  
				& \cos \left(t |\lam_{3}| \right) 
				& \sgn\al_*\dfrac{ |B_{23}| \sin \left(t |\lam_{3}| \right)}{|\lam_{3}| }  \vspace{1.5mm}\\
				-\sgn\al_*\dfrac{\left| B_{21}\right|  \left| B_{32}\right|  \left(\cos \left(t |\lam_{3}| \right)-1\right)}{|\lam_{3}|^2 } 
				& -\sgn\al_*\dfrac{\left| B_{32}\right|  \sin \left(t |\lam_{3}| \right)}{|\lam_{3}|} 
				& \dfrac{ |B_{23}| \left| B_{32}\right|  \cos \left(t |\lam_{3}| \right) + B_{12} \left| B_{21}\right| }{|\lam_{3}|^2  }
			\end{bmatrix},
		\end{align*} 
		where we recall from \eqref{lambda34_asym} that $|\lam_{3}| = \sqrt{\left| B_{12} B_{21} + B_{23} B_{32}\right|} = \sqrt{B_{12} \left| B_{21}\right| + |B_{23}| \left| B_{32}\right|}.$
		Expanding each of the entries of $e^{\Bast t}$ in $\tau$ via \eqref{asym_B_tau_expansions}, and using that 
		\begin{equation}
			|\lambda_3 | 
			=
			2\sqrt{K_{22}(3K_{22}-K_{40})}\,
			\tau^{(1+\gamma)/2}
			\bigl[1+ \cO(\tau^\gamma + \tau^{1-\gamma}) \bigr],
		\end{equation}
		cf. \eqref{lambda34_asym}, \eqref{B1221_B2332}, we find that $e^{\Bast t}= \left [b_{ij}\right ]$, $i,j\in\{1,2,3\}$ where
		\begin{align*}
			&|b_{11}|\le 1+\frac{2|B_{12}B_{21}|}{|\lam_3|^2} = \cO(1), 
			&\qquad & 
			|b_{12}|\le\frac{|B_{12}|}{|\lam_3|}
			=\cO \left(\tau^{(\gamma-1)/2}\right),
			&\qquad & 
			|b_{13}|\le\frac{2|B_{12}B_{23}|}{|\lam_3|^2}
			= \cO \left(\tau^{(\gamma-1)/2}\right),
			\\
			& | b_{21}|\le\frac{|B_{21}|}{|\lam_3|}
			= \cO \left(\tau^{(1-\gamma)/2}\right),
			&\qquad & 
			|b_{22}| \le 1,
			&\qquad &
			|b_{23}|\le\frac{|B_{23}|}{|\lam_3|} = \cO(1), \\
			&|b_{31}|\le\frac{2|B_{21}B_{32}|}{|\lam_3|^2}
			=\cO \left(\tau^{(1-\gamma)/2}\right), 
			&\qquad & 
			|b_{32}|\le\frac{|B_{32}|}{|\lam_3|}=\cO(1),
			&\qquad & 
			|b_{33}|\le1+\frac{2|B_{23}B_{32}|}{|\lam_3|^2} = \cO(1).
		\end{align*}
		The largest term is $\cO\left(  \tau^{\f{\gamma-1}{2}}\right )$, hence $\sup_{t\geq 0}\left \|e^{\Bast t} \right \| \lesssim \tau^{\f{\gamma-1}{2}}$.
	\end{proof}
	
	Finally, we show that the norm of the fundamental solution matrices of the small-amplitude periodic orbits can be estimated by that of the fundamental solution matrix at the fixed point. 
	
	\begin{lem}\label{lem_MtMs_inv_estimate}
		Assume \cref{hypo:parameters}. For the periodic orbits $\tilde{\sigma}(t)$ described by \cref{prop_existence} with associated principal fundamental solution matrix $\tilde{M}$ solving \eqref{linearised_system_tilde}, the propagator $U(t,s) \coloneqq \tilde{M}(t)\tilde{M}^{-1}(s)$ satisfies the estimate \eqref{duhamel_bound} for $\e>0$ and $0 \leq s < t \leq T_*(\tau)$, 
		where the orbit is sufficiently close to the equilibrium so that $\delta > 1+ 2\e-\gamma$.
	\end{lem}
	\begin{proof}
		The small periodic orbits $\tilde{\sigma}(t)$ surrounding an elliptic equilibrium $\sigma_{\mathrm{eq}}$ described in \cref{prop_existence} satisfy 
		\begin{equation}\label{sup_sigma_tilde_minus_sigma}
			\sup_{t\geq 0} |\tilde{\sigma}(t) - \sigma_{\mathrm{eq}} | \lesssim \tau^{\f{1+\delta}{2}}.
		\end{equation}
		Indeed, from \eqref{amplitude_bounds} in both sub- and super-critical cases we have $|\tilde\al(t) - \al_{\rm{eq}}| + |\tilde \be| \lesssim \tau^{\f{1+\delta}{2}}$. For the $A$ component, in the sub-critical case we have $A^2_{\mathrm{eq}}= N = \tau^\gamma + \cO(\tau)$, and since $\tilde{A}^2 = N-\tilde{\alpha}^2-\tilde{\beta}^2$ this implies
		\begin{align*}
			\big|\tilde{A}-A_{\mathrm{eq}}\big| =
			\f{ 	\big|\tilde{A}^2 - A_{\mathrm{eq}}^2\big| }{ \tilde{A} + A_{\mathrm{eq} } }   
			=
			\f{ \tilde{\alpha}^2+\tilde{\beta}^2 }{ \tilde{A}+A_{\mathrm{eq}} }   
			\lesssim
			\frac{\tau^{1+\delta}}{\tau^{\f{\gamma}{2}}}
			= \tau^{1+\delta-\f{\gamma}{2}}
			\lesssim 
			\tau^{\f{1+\delta}{2}},
		\end{align*}
		since $\gamma<1$. In the super-critical case, since $\beta_{\mathrm{eq}}=0$ conservation of $N$ gives
		\[
		\tilde{A}^2-A_{\mathrm{eq}}^2
		=
		-\left(\tilde{\alpha}^2
		-\alpha_{\mathrm{eq}}^2\right)
		-\tilde{\beta}^2.
		\]
		Therefore, using the triangle inequality, that $|\alpha_{\mathrm{eq}}|\lesssim\tau^{\f{1}{2}}$ and that $1-\f{\gamma}{2} \geq \f{1}{2}$, we have
		\begin{align*}
			\left|\tilde{A}-A_{\mathrm{eq}}\right| \leq
			\frac{
				\left|\tilde{\alpha}-\alpha_{\mathrm{eq}}\right|
				\left|\tilde{\alpha}+\alpha_{\mathrm{eq}}\right|
				+\tilde{\beta}^2 }{ \tilde{A}+A_{\mathrm{eq}} }
			\lesssim
			\frac{
				|\alpha_{\mathrm{eq}}|
				\left|\tilde{\alpha}-\alpha_{\mathrm{eq}}\right|
				+\left|\tilde{\alpha}-\alpha_{\mathrm{eq}}\right|^2
				+\tilde{\beta}^2}{ \tilde{A}+A_{\mathrm{eq}} }  
			&\lesssim\frac{ \tau^{\f{1}{2}}\tau^{\f{1+\delta}{2}}+ \tau^{1+\delta} }{ \tau^{\f{\gamma}{2}} }
			\lesssim
			\tau^{1+\f{\delta}{2}-\f{\gamma}{2}}
			\lesssim
			\tau^{\f{1+\delta}{2}},
		\end{align*}
		as claimed. Next, recall $\tilde{B}(t)$ from \eqref{linearised_system_tilde}, and denote by $\tilde B_{\mathrm{eq}}$ the coefficient matrix of the $3\times 3$ system \eqref{linearised_system_tilde} at the elliptic equilibria, so $\tilde B_{\rm{eq}}= \tilde B_{\mathrm{sym}}$ or $\tilde B_{\mathrm{asym}}$.
		Since $F_{\mathrm{FD}}(\sigma)$, cf. \eqref{F_FD_definition}, has terms linear, cubic and quintic in $\sigma$, differentiating twice shows that
		\begin{equation}
			\| D^2_\sigma \ffd (\sigma) \| \lesssim |  \sigma| + h |  \sigma|^3 \lesssim \tau^{\f{\gamma}{2}},
		\end{equation}
		uniformly for all $|\sigma| \lesssim  \tau^{\f{\gamma}{2}}$. Since $|\tilde \sigma| = |\sigma_{\mathrm{eq}}| = \sqrt{N} \lesssim \tau^{\f{\gamma}{2}}$, it follows from the mean value theorem that for each $t$,
		\begin{equation*}
			\| \tilde{B}(t) - \tilde B_{\mathrm{eq}} \| = \| D_\sigma \ffd\left (\tilde\sigma(t) \right ) - D_\sigma \ffd(\sigma_{\mathrm{eq}})\| 
			\leq \sup_{r\in[0,1]}
			\| D^2_\sigma \ffd \big (\tilde\sigma(t) r + (1-r) \sigma_{\mathrm{eq}} \big) \|  \,| \tilde{\sigma}(t) - \sigma_{\mathrm{eq}} | \lesssim \tau^{\f{\gamma}{2}}| \tilde{\sigma}(t) - \sigma_{\mathrm{eq}} |.
		\end{equation*}
		Hence, using \eqref{sup_sigma_tilde_minus_sigma} we obtain
		\begin{equation}\label{E_bound}
			\| \tilde{B} - \tilde B_{\mathrm{eq}} \|_{L^\infty} \lesssim \tau^{\f{1+\delta+\gamma}{2}}.
		\end{equation}
		The propagator $U(t,s)$ associated with \eqref{linearised_system_tilde} satisfies
		\begin{equation*}
			\partial_t U(t,s) = \tilde{B}(t) U(t,s),  \qquad U(s,s)=I.
		\end{equation*}
		For $0\leq s\leq t$, Duhamel's formula gives
		\begin{equation}\label{eq:two-parameter-duhamel}
			U(t,s)
			=
			e^{\tilde B_{\mathrm{eq}}(t-s)}
			+
			\int_s^t
			e^{\tilde B_{\mathrm{eq}}(t-r)}
			\left ( \tilde{B}(r) - \tilde B_{\mathrm{eq}}  \right ) U(r,s)\,dr.
		\end{equation}
		Taking norms, and using \eqref{asym_PFSM_bound} and \eqref{E_bound}, we obtain
		\begin{equation*}
			\left\|U(t,s)\right\|
			\lesssim
			\tau^{\frac{\gamma-1}{2}}
			+
			\tau^{\frac{\gamma-1}{2}} \tau^{\frac{1+\delta+\gamma}{2}}
			\int_s^t
			\left\|U(r,s)\right\|\,dr.
		\end{equation*}
		Gronwall's inequality then gives
		\begin{equation}\label{eq_propagator_gronwall}
			\left\|U(t,s)\right\|
			\lesssim
			\tau^{\frac{\gamma-1}{2}}
			\exp\left(
			C \tau^{\frac{\gamma-1}{2}}\tau^{\frac{1+\delta+\gamma}{2}}(t-s)
			\right).
		\end{equation}
		Now
		\begin{align*}
			\tau^{\frac{\gamma-1}{2}}\tau^{\frac{1+\delta+\gamma}{2}}(t-s)
			\leq
			\tau^{\frac{\gamma-1}{2}}\tau^{\frac{1+\delta+\gamma}{2}}T_*(\tau) \lesssim
			\tau^{\frac{\gamma-1}{2}}
			\tau^{\frac{1+\delta+\gamma}{2}}
			\tau^{-\frac{1+\gamma}{2}-\e}
			=
			\tau^{\frac{\delta+\gamma-1}{2}-\e}.
		\end{align*}
		The latter exponent is strictly positive provided $\delta>1+2\e- \gamma$, in which case the exponential factor in \eqref{eq_propagator_gronwall} is bounded uniformly for all sufficiently small $\tau$. 
		Therefore
		\begin{equation*}
			\sup_{0\leq s \leq t\leq T_*(\tau)}
			\left\|U(t,s)\right\| \lesssim \tau^{\frac{\gamma-1}{2}}. \qedhere
		\end{equation*}
	\end{proof}

	\section{Proof of the shadowing theorem: contraction mapping principle}
	\label{sec:contraction_mapping}
	
	This section is dedicated to the proof of \cref{thm:main_theorem}. To that end, let $\tilde{\sigma}(t) = (\tilde\al(t), \tilde\be(t),\tilde A(t))$ be an exact periodic orbit of \eqref{ODE_polar2} satisfying \cref{prop_existence}, and let us consider the vector-valued perturbation
	\begin{equation}\label{perturbed_solution}
		\sigma(t) = \tilde{\sigma}(t) + \eta(t) = (\tilde\al(t)+\eta_\al(t), \tilde\be(t)+\eta_\be(t), \tilde A(t) + \eta_A(t))^\top \in \R^3,
	\end{equation}
	corresponding to a solution to \eqref{NLSGP_original} of the form 
	\begin{equation}
		u(x,t) = e^{i\theta(t)} \left (  (\tilde A(t) + \eta_A(t)) \psi_0(x) + [(\tilde \al(t)+\eta_\al(t) ) + i(\tilde \be(t)+\eta_\be(t))]\psi_1(x)  + R(x,t)\right ),
	\end{equation}
	with initial condition
	\begin{equation}
		u(x,0)  = u_0(x) \coloneqq e^{i\theta(0)} \left (  \tilde A(0)  \psi_0(x) + [\tilde \al(0) + i \tilde \be(0)]\psi_1(x)\right ), \qquad R(x,0) = \eta(0)=0.
	\end{equation}
	The vector $\eta = (\eta_\al, \eta_\be, \eta_A)$ accounts for the error with respect to bound state co-ordinates $\al,\be,A$ in gluing the finite-dimensional periodic orbit $\tilde\sigma$ into the full PDE \eqref{NLSGP_original}, while $R(x,t)$ accounts for the dispersive error. Substituting the ansatz \eqref{perturbed_solution} into \eqref{NLS_polar_substituted_system} and rearranging terms, we obtain:
	\begin{subequations}\label{1st_order_sys}
		\begin{align}
			\begin{split}\label{64a}
				\dot\eta &= D_\sigma \ffd(\tilde{\sigma} )\eta + \left [ \ffd({\tilde{\sigma}} + \eta) - \ffd({\tilde{\sigma}} ) - D_\sigma \ffd({\tilde{\sigma}})\eta\right ] + \gfd({\tilde{\sigma}}+\eta; R, \bar{R}), 
			\end{split}   \\
			\begin{split}
				i R_t &=(H_L - \Omega_0) R + v(\tilde{\sigma}) R + \left ( v(\tilde\sigma+\eta) - v(\tilde{\sigma}) \right )R   +P_c F_b ({\tilde{\sigma}} +\eta) + P_c F_R ({\tilde{\sigma}} +\eta ; R, \bar{R}) + G_\theta( \tilde\sigma + \eta; R, \bar{R} ) R,
			\end{split}\\
			\begin{split}\label{64c}
				\dot\theta& = -\Omega_0 + v(\tilde\sigma + \eta) + G_\theta ({\tilde{\sigma}} +\eta; R, \bar{R}) ,
		\end{split}\end{align}
	\end{subequations}
	where we recall $\ffd, \gfd, G_\theta$ from \eqref{ffd_gfd} and $v(\tilde\sigma)$ from \eqref{v_sigma_phase_equation}.
	
	As in \cite{MW,GMW}, we decompose $R =\tilde R + w$, where $\tilde R$ is the leading order part of $R$ driven by the periodic solution $\tilde\sigma(t)$, i.e. the solution to \eqref{R_tilde_driven} with $\tilde{R}(x,0)=0$, and $w$ is a correction term. Recalling that $\tilde{M}(t)$ is the fundamental matrix solution to the first-order system 
	\begin{equation}
		\dot \eta = D_\sigma \ffd(\tilde\sigma(t))\eta = \tilde{B}(t) \eta,
	\end{equation}
	we will study the following system of integral equations on $\eta,\theta$ and $w = R -\tilde{R}$:
	\begin{subequations}\label{integral_system_eqns}
		\begin{align}
			\eta(t) &= \int_{0}^{t}\tilde M(t)\tilde M(s)^{-1}
			\Big \{ [ \ffd({\tilde{\sigma}} + \eta) 
			- \ffd({\tilde{\sigma}}) - D_\sigma \ffd({\tilde{\sigma}} )\eta\big  ]
			+ \gfd\big({\tilde{\sigma}}+\eta; \tilde R+w, \overline{\tilde{R}+w}\big) \Big \} ds,  \label{eta_integral_eqn}\\
			\begin{split}\label{w_integral_eqn}
				w(x,t) &= -i\int_{0}^{t} e^{-iH_L(t-s)+i\Omega_0(t-s)- i\int_{s}^{t} v(\tilde\sigma(r)) dr} P_c \Big[F_b({\tilde{\sigma}} +\eta) 
				- F_b({\tilde{\sigma}}) + F_R\big ({\tilde{\sigma}}+\eta; \tilde R+w, \overline{\tilde{R}+w}\big)\\
				&\qquad \qquad \qquad 
				\qquad \qquad \qquad \qquad  
				\qquad 
				+ \left (v(\tilde\sigma+\eta) - {v}(\tilde\sigma)   +G_\theta(\tilde\sigma+\eta;  \tilde{R}+w, \overline{\tilde{R}+w}) \right )
				\left (\tilde{R}+w\right )\Big]ds,  
			\end{split}\\
			\begin{split}
				\theta(t) &= \theta_0 +  \int_{0}^{t}\big [ 
				-\Omega_0 + v(\tilde\sigma +\eta) + G_\theta (\tilde\sigma + \eta; \tilde R+w, \overline{\tilde R+w})
				\big ] ds.
			\end{split} 
		\end{align}
	\end{subequations}
	We view a solution of the system of integral equations \eqref{eta_integral_eqn}--\eqref{w_integral_eqn} as the fixed point of a mapping $\mathcal{M}$,
	\begin{equation}\label{cM_mapping}
		(\eta, w) \mapsto \cM(\eta,w) = (\cM_1(\eta,w), \cM_2(\eta,w)),
	\end{equation}
	defined in a function space in both $x$ and $t$ that is designed to optimally measure the dynamics of both $\eta$ and $w$. To that end, we denote the Strichartz space 
	\begin{equation}
		L_t^p W_x^{k,q} \coloneqq L^p(I; W^{k,q}(\R)), \qquad I \coloneqq [0,T_*(\tau)],
	\end{equation}
	where $\f{2}{p} + \f{1}{q} = \f{1}{2}$, and $T_*$ is given in \eqref{duhamel_bound}. Following \cite{MW,GMW} we define the space 
	\begin{align}
		\begin{split}
			X(I) &\coloneqq L_t^\infty(I; \R^3) \times \left (L_t^\infty H_x^1 \cap L_t^4 L_x^\infty   \right ) \\
			&= \{ (\eta,w) : \eta \in L_t^\infty([0,T_*(\tau)], \R^3), w\in L_t^\infty([0,T_*(\tau)], H_x^1) \cap L_t^4([0,T_*(\tau)], L_x^\infty) \},
		\end{split}
	\end{align} 
	equipped with the norm
	\begin{equation}\label{sum_norm_XI}
		\| (\eta,w)\|_{X(I)} \coloneqq \| \eta \|_{L_t^\infty(I)} + \|w\|_{L_t^4(I, L_x^\infty)} + \|w\|_{L_t^\infty(I,H_x^1) }.
	\end{equation}
	We define the closed ball $B_\tau(I) \subset X(I)$ such that $(\eta, w) \in B_\tau(I)$ if and only if 
	\begin{equation}
		\| (\eta,w) \|_{X(I)} \leq \tau^{\f{1}{2} + \delta_1},
	\end{equation}
	where $\delta_1>0$ will be chosen in the course of our analysis. We note that $X(I)$ is Banach with the sum norm \eqref{sum_norm_XI}, and hence $B_\tau(I)$ is complete. 
	
	We are ready to state the contraction mapping result required to prove \cref{thm:main_theorem}.
	\begin{prop}\label{prop_contraction_mapping}
		The mapping $\cM : X(I) \to X(I)$ defined by \eqref{cM_mapping} has the following properties:
		\begin{enumerate}
			\item $\cM : B_\tau(I) \to B_\tau(I)$.
			\item There exists $\kappa<1$ such that given $(\eta_j,w_j) \in B_\tau(I)$, $j=1,2$, we have
			\begin{equation*}
				\left \| \cM(\eta_1,w_1) - \cM(\eta_2,w_2)\right \|_{X(I)} \leq \kappa \left \| (\eta_1,w_1) - (\eta_2,w_2)\right \|_{X(I)}.
			\end{equation*}
			Thus, $\cM$ has a unique fixed point $(\eta,w) \in B_\tau(I)$. 
		\end{enumerate}
	\end{prop}
	
	The proof of the previous proposition will require some intermediate results. First, we will need the following bounds on $\tilde{R}$.
	\begin{lem}\label{prop_Rtilde_bounds}
		Given a solution $\tilde{\sigma} = (\tilde{\al}, \tilde{\be},\tilde{A})$ to \eqref{ODE_polar2} as in \cref{prop_existence}, there exists $\tau_0 > 0, \delta_0 > 0$ such that for all $0<\tau < \tau_0$ we have the following: for all $t\in I$, and with $\tilde{R}$ defined by \eqref{R_tilde_driven}, i.e. 
		\begin{equation}\label{R_tilde_integral_form}
			\tilde{R} = -i\int_{0}^{t} e^{-i H_L(t-s) +i \Om_0(t-s) -i\int_{s}^{t} {v}(\tilde\sigma(r))dr} P_c F_b(\tilde{\sigma}) ds,
		\end{equation}
		where ${v}(\tilde\sigma)$ is given in \eqref{v_sigma_phase_equation}, we have
		\begin{equation}\label{R_tx_infty_bound}
			\| \tilde{R}\|_{L_t^\infty(I; L_x^\infty)} \lesssim \tau^{1+\delta_0}.
		\end{equation}
		In addition, 
		\begin{align}
			\| \tilde{R}\|_{L_t^\infty(I; H^1_x)} & \lesssim \|\tilde{A}\|_{L_t^\infty}^3 |I|^{\f{3}{4}}. \label{Rtilde_bound1}
		\end{align}
	\end{lem}
	\begin{proof}
		We only need to control the magnitude of the components $\tilde{\sigma}$, which enter into \eqref{R_tilde_integral_form} via $P_cF_b(\tilde{\sigma})$. Recalling the expression for $F_b$ in \eqref{Fb1}, we know from \cref{prop_existence} that $|\tilde{\al}(t)|, |\tilde{\be}(t)| \lesssim \tau^{\f{1}{2}}$, so $|\tilde\sigma (t)| \lesssim \tilde{A}(t)\lesssim \tau^{\f{\gamma}{2}}$. Thus the term of largest order in $F_b$ is 
		\begin{equation*}
			\tilde A^3 \psi_0^3  \lesssim \tau^{\f{3\gamma}{2}}.
		\end{equation*}
		The proof of \eqref{R_tx_infty_bound} is now identical to the proof given for \cite[Proposition 5.3]{MW} (up to the term involving $v(\tilde\sigma)$). In particular, an integration by parts estimate shows that
		\begin{equation*}
			\|\tilde{R} \|_{L_{t,x}^\infty} \lesssim \tau^{\f{3\gamma}{2}} +  \tau^{\f{3\gamma}{2}}\tau |I|  \lesssim \tau^{\f{3\gamma}{2}} +  \tau^{\gamma + \f{1}{2} - \e}.
		\end{equation*} 
		Hence, choosing $\delta_0$ such that $0<\delta_0<\min\left \{ \f{3\gamma}{2}-1, \gamma - \f{1}{2}-\e  \right \}$ ensures that \eqref{R_tx_infty_bound} holds. The proof of \eqref{Rtilde_bound1} is identical to the proof of \cite[Lemma 5.4]{MW}. 
	\end{proof}
	
	The following Strichartz estimates will also be required, see \cite[Appendix C]{MW} or \cite{Weder99} for more details. It is known that for any Strichartz pair, i.e. a pair $(p,q)$ satisfying
	\[
	\f{2}{p} = \f{1}{2} - \f{1}{q}, \qquad 2\leq q < \infty,
	\]
	we have 
	\begin{equation}\label{strichartz_estimate}
		\Big \| \int_{0}^{t} e^{i H_L(t-s)}P_c f  \Big \|_{L_t^p W_x^{k,q}}  \lesssim \left \| f  \right \|_{L_t^{\tilde{p}'}W_x^{k,\tilde{q}'}},
	\end{equation}
	where $\tilde{p}',\tilde{q}'$ are the dual exponents (H\"older conjugates) of \emph{any} Strichartz pair $(\tilde{p},\tilde{q})$. Using \cite[Theorem 1.1]{Weder00} and \cite[Theorem 1.1, Lemma 2.3]{Weder99}, \eqref{strichartz_estimate} can be extended to the pair $(\tilde{p},\tilde{q})=(4,\infty)$ (with $\left (\tilde{p}', \tilde{q}' \right )= \left (\f{4}{3}, 1\right )$) for $k=0,1$. Whence
	\begin{align}\label{required_strichartz_estimates}
		\begin{split}
			\Big \| \int_{0}^{t} e^{i H_L(t-s)}P_c f  \Big \|_{\stric} &= \Big \| \int_{0}^{t} e^{i H_L(t-s)}P_c f  \Big \|_{L_t^\infty H_x^1} + \Big \| \int_{0}^{t} e^{i H_L(t-s)}P_c f  \Big \|_{L_t^4 L_x^\infty}, \\ &\lesssim \begin{cases}
				\| f  \|_{L_t^{\f{4}{3}} W_x^{1,1}} +  \|f  \|_{L_t^{\f{4}{3}} L_x^1} \lesssim \| f  \|_{L_t^{\f{4}{3}} W_x^{1,1}}, \qquad \qquad &\left (\tilde{p}', \tilde{q}' \right )= \left (\f{4}{3}, 1\right ), \\
				\| f  \|_{L_t^1H_x^{1}} +  \|f  \|_{L_t^{1} L_x^2} \lesssim \| f  \|_{L_t^1 H_x^{1}}, \qquad \qquad &\left (\tilde{p}', \tilde{q}' \right )= \left (1,2\right ).
			\end{cases}
		\end{split}
	\end{align}

	\begin{proof}[Proof of \cref{prop_contraction_mapping}]
		Towards statements (1) and (2), we need to prove pointwise and contraction bounds, respectively, on the outputs of the mapping $\cM$:
		\begin{align}\label{eta_bound_equation}
			\begin{split}
				\left \| \cM_1 \right \|_{L_t^\infty} &= \Big\|\int_{0}^{t} \tilde M(t)\tilde M(s)^{-1} \big \{ [ \ffd({\tilde{\sigma}} + \eta) - \ffd({\tilde{\sigma}}) - D_\sigma \ffd({\tilde{\sigma}} )\eta\big  ] + \gfd({\tilde{\sigma}} + \eta; \tilde{R}+w, \overline{\tilde{R}+w}) \big \} ds \Big\|_{L^\infty_t},
			\end{split}
		\end{align}
		\begin{align} \label{w_bound_equation}
			\begin{split}
				\left \| \cM_2  \right \|_{\stric} = \bigg \| \int_{0}^{t} &e^{-i H_L(t-s) + i \Om_0(t-s) -i \int_{s}^{t} \tilde{v}(r)dr} P_c\Big [ F_b(\tilde{\sigma}+\eta) - F_b(\tilde{\sigma}) + F_R( \tilde{\sigma} +\eta;  \tilde{R}+w, \overline{\tilde{R}+w}) +\\
				& \qquad \quad \, + 
				\left (v(\tilde\sigma+\eta) - {v}(\tilde\sigma) +G_\theta(\tilde\sigma+\eta;  \tilde{R}+w, \overline{\tilde{R}+w})  \right)
				\left (\tilde{R}+w\right ) \Big ] ds \bigg \|_{\stric},
			\end{split}		
		\end{align}
		where $(\eta,w)\in B_\tau(I)$. After expanding the integrands, we are left with a number of terms that either stem from the cubic or quintic part of the nonlinearity. For the terms coming from the cubic part, the necessary pointwise and contraction bounds were rigorously proven in \cite[\S 5.3]{MW}. It remains to handle the quintic terms. In what follows, we show that the cubic-quintic problem reduces to the cubic problem by showing that quintic terms are dominated by cubic terms.

		We first focus on the $\cM_1$ equation \eqref{eta_bound_equation}. Note that  
		\begin{align}\label{rules1_contraction}
			0<\gamma <1, \,\,\delta_1>0 \,\,\, \im \,\,\, 
			\| \eta\|_{L_t^\infty} \leq \tau^{\f{1}{2}+\delta_1} = o( \tau^{\f{\gamma}{2}}) \im \| \eta \|_{L_t^\infty} \leq \|\tilde{A} \|_{L_t^\infty},
			\qquad |\tilde{\al}|,|\tilde{\be}| < \tilde{A},
		\end{align}
		where the last inequality is immediate from \cref{prop_existence}. Using \cref{lemma_F_DF_esimtate} and $|\tilde{\sigma}| \lesssim |\tilde{A}|$, after expanding the integrand and throwing away relatively smaller terms according to \eqref{rules1_contraction}, we need only control the schematic expression:
		\begin{equation}\label{model_eta_eqn}
			\begin{split}
				| \cM_1 | &= \int_{0}^{t} \|  \tilde M(t) \tilde M(s)^{-1} \| 
				\bigg[
				\tilde{A}  |\eta|^2   + h \tilde{A}^3 |\eta|^2
				+  \tilde A^2 \langle \chi, \tilde{R} + w\rangle 
				+ \tilde{A}  \left \langle \chi,\big (\tilde{R} +  w\big )^2 \right \rangle
				+ \Big\langle \chi, \big (\tilde{R} +  w\big )^3\Big \rangle \\
				& \,\,\,\,\,\,  
				+ h \Big\{   \tilde A^4 \langle \chi, \tilde{R} +  w \rangle 
				+  \tilde{A} ^3\left  \langle \chi,\big (\tilde{R} +  w\big )^2 \right \rangle 
				+  \tilde{A} ^2\left  \langle \chi,\big (\tilde{R} +  w\big )^3 \right \rangle  
				+  \tilde{A}  \left  \langle \chi,\big (\tilde{R} +  w\big )^4 \right \rangle  
				+	\left  \langle \chi,\big (\tilde{R} +  w\big )^5 \right \rangle 
				\Big\}
				\bigg] ds,
			\end{split}
		\end{equation}
		where, in an abuse of notation, we denote all products and powers of eigenfunctions $\psi_0,\psi_1$ as a single Schwartz function $\chi\in\mathcal{S}$. After expanding powers, inside the square brackets we are left with  31 terms, each of which has one of the forms:
		\begin{equation}\label{forms_of_terms_of_M1_eqn}
			\tilde A |\eta|^2, \quad h \tilde A^3 |\eta|^2, \quad \tilde A^k\langle \chi, \tilde R^m w^n\rangle
		\end{equation}
		for non-negative integers $k,m,n$ satisfying either $k+m+n =3$ or $k+m+n=5$. Denote by $H_i^\eta$, $i=1,..., 10$ the terms of cubic order, e.g.
		\begin{align*}
			\int_{0}^{t}  \| \tilde M(t) \tilde M(s)^{-1} \|  \Big[ \tilde{A} |\eta|^2 + \tilde A^2 \langle \chi, \tilde{R} \rangle   +  \tilde A^2 \langle \chi, w \rangle + \dots \Big] ds = H_1^\eta + H_2^\eta + H_3^\eta + \dots
		\end{align*}
		Assuming $(\eta,w) \in B_\tau(I)$, it was shown in \cite[\S 5.3]{MW}, using \cref{prop_Rtilde_bounds} and \cref{prop_existence}, i.e. $\| \tilde A \| \lesssim \tau^{\f{\gamma}{2}}$, and $|I|\lesssim\tau^{-\f{\gamma}{2} - \f{1}{2} - \e}$, that the terms of largest order amongst these terms satisfy the pointwise bounds
		\begin{equation}\label{H_i_bound}
			\| H_i^\eta\|_\Lt \leq \tau^{\f{1}{2}+\delta_1}
		\end{equation}
		provided
		\begin{align}\label{inequalities_MW10}
			\delta_1 > \f{1-\gamma}{2} + \e, 
			\qquad  \gamma  > \f{1}{2} + \delta_1+ \e,  \qquad \gamma > \f{7}{9} + \f{2}{3} \e.
		\end{align}
		Towards statement (1) of the Proposition, for the $\cM_1$ equation it remains to handle quintic terms. To that end, we note that in proving the bounds \eqref{H_i_bound}, one requires the following estimates for integers $m\geq0, k\geq 0, n\geq1$,
		\begin{align}
			\Big\| \int_{0}^{t} \| \tilde M(t) \tilde M(s)^{-1} \| \tilde{A}^k \langle \chi, \tilde{R}^m \rangle ds  \Big\|_\Lt  
			&\lesssim 
			\tau^{\f{\gamma-1}{2}} \| \tilde{A}\|_\Lt^k  \big\| \tilde{R} \big\|_{L_{t,x}^\infty}^m |I|,   \label{eta_estimates_ARw_2}
			\\
			\label{eta_estimates_ARw_3}
			\Big\| \int_{0}^{t} \| \tilde M(t) \tilde M(s)^{-1} \| \tilde{A}^k \langle \chi, \tilde{R}^m w^n \rangle ds  \Big\|_\Lt  
			&\lesssim \tau^{\f{\gamma-1}{2}} \| \tilde{A}\|_\Lt^k
			\big\| \tilde{R} \big\|_{L_{t,x}^\infty}^m 
			\big \| w \big\|_{L_{t}^{\infty} H_x^1}^n |I|, \\
			\left\|\int_0^t
			\|\tilde M(t)\tilde M(s)^{-1}\|\,
			\tilde A^k
			\langle\chi,\tilde R^m w^n\rangle
			\,ds\right\|_{L_t^\infty} 
			&\lesssim
			\tau^{\f{\gamma-1}{2}} 
			\|\tilde A\|_{L_t^\infty}^{k}
			\big\| \tilde{R} \big\|_{L_{t,x}^\infty}^m 
			\|w\|_{L_t^\infty H_x^1}^{n-1}
			\|w\|_{L_t^4L_x^\infty} |I|^{3/4}. \label{eta_estimates_ARw_4}
		\end{align}
		Estimates \eqref{eta_estimates_ARw_2}, \eqref{eta_estimates_ARw_3} and \eqref{eta_estimates_ARw_4} follow from the fixed-time spatial estimates 
		\begin{align}\label{eta_estimates_ARw}
			\Big| \langle \chi, \tilde{R}^m \big \rangle \Big|  \leq \big\| \tilde{R} \big\|^m_{L_x^\infty} \| \chi \|_{L_x^1},
			\qquad \Big| \langle \chi, \tilde{R}^m w^n \big \rangle \Big|  \leq \big\| \tilde{R} \big\|^m_{L_x^\infty} \|\chi \|_{L_x^2} \| w^n \|_{L_x^2} \lesssim \big\| \tilde{R} \big\|^m_{L_x^\infty} \|\chi \|_{L_x^2} \| w \|^n_{H_x^1},
		\end{align}
		and 
		\begin{equation}
			\big|\langle\chi,\widetilde R^m w^n\rangle\big|
			\le \|\chi\|_{L_x^1}\|\widetilde R\|_{L_x^\infty}^m
			\|w\|_{L_x^\infty}^n
			\lesssim \|\chi\|_{L_x^1}\|\widetilde R\|_{L_x^\infty}^m
			\|w\|_{H_x^1}^{n-1}\|w\|_{L_x^\infty},
		\end{equation}
		respectively. Now, since 
		\begin{equation}\label{smaller_than_one}
			\|  \tilde{A}  \|_{\Lt} \lesssim \tau^{\f{\gamma}{2}} \ll 1, \qquad \| \tilde{R} \|_{L_{x,t}^\infty} \lesssim \tau^{1+\delta_0} \ll 1, \qquad \| w \|_{L_t^\infty H_x^1},  \| w \|_{L_t^4 L_x^\infty} \lesssim \tau^{\f{1}{2}+\delta_1}\ll 1,
		\end{equation}
		it trivially follows that 
		\begin{equation}\label{higher_power_bounds}
			\| \tilde{A} \|_\Lt^m \leq \| \tilde{A} \|_\Lt^n, \quad \| \tilde{R} \|^m_{L_{x,t}^\infty}  \leq \| \tilde{R} \|^n_{L_{x,t}^\infty}, \quad \| w \|_{L_t^4 L_x^\infty}^m \leq \| w \|_{L_t^4 L_x^\infty}^n,  \quad \| w \|_{L_t^\infty H_x^1}^m \leq \| w \|_{L_t^\infty H_x^1}^n \qquad \text{for} \,\,\, m \geq n \geq 0.
		\end{equation}
		Therefore
		\begin{equation}
			\tilde{A} |\eta|^2  + h \tilde{A}^3 |\eta|^2 = \cO(\tilde{A} |\eta|^2 ),
		\end{equation}
		and using \eqref{higher_power_bounds} in conjunction with \eqref{eta_estimates_ARw_2}, \eqref{eta_estimates_ARw_3}, \eqref{eta_estimates_ARw_4}, it follows that all terms of quintic order in \eqref{model_eta_eqn}, i.e. the second and third expressions in \eqref{forms_of_terms_of_M1_eqn} with $k+m+n=5$, are bounded from above by expressions that bound cubic terms. Consequently, the pointwise bound \eqref{H_i_bound} also holds for all quintic terms. For the contraction bounds needed to prove statement (2), observe that for integers $\ell,n\geq 1$, we have the elementary Lipschitz-type estimates:
		\begin{subequations}\label{eta_w_lipschitz_bounds}
			\begin{align}
				\Big\| \left (\eta_1^\ell - \eta_2^\ell \right )\Big\|_{L_t^\infty}  
				&\leq 
				\left ( \|\eta_1 \|_{L_t^\infty}    +   \|\eta_2 \|_{L_t^\infty} \right )^{\ell-1} 
				\| \eta_1 - \eta_2 \|_{L_t^\infty} \lesssim  \tau^{\left (\f{1}{2}+\delta_1\right )  ( \ell-1 )}   \| \eta_1 - \eta_2 \|_{L_t^\infty}, \\
				\begin{split}
					\Big\|\big \langle \chi, |\tilde{R}|^m |w_1^n - w_2^n| \big \rangle \Big\|_{L_t^\infty}
					&\leq 
					\big\| \tilde{R} \big\|_{L_{t,x}^\infty}^m 
					\left (  \|w_1\|_{L_t^\infty H_x^1}  +  \| w_2\|_{L_t^\infty H_x^1}    \right )^{n-1}
					\|w_1 - w_2\|_{L_t^\infty H_x^1}, \\
					&
					\lesssim 
					\big\| \tilde{R}  \big\|_{L_{t,x}^\infty}^m  
					\tau^{\left (\f{1}{2}+\delta_1\right )  ( n-1 )} \|w_1 - w_2\|_{L_t^\infty H_x^1},
				\end{split} \\
				\begin{split}
					\Big\|  \eta_1^\ell \big \langle \chi, |\tilde{R}|^m |w_1|^n \big \rangle 
					-
					\eta_2^\ell \big \langle &\chi, |\tilde{R}|^m |w_2|^n \big \rangle
					\Big\|_{L_t^\infty} 
					\lesssim \big\| \tilde{R}  \big\|_{L_{t,x}^\infty}^m  
					\Big(
					\tau^{\left (\f{1}{2}+\delta_1\right )  ( \ell-1+n )} 
					\| \eta_1 - \eta_2 \|_{L_t^\infty} \\
					& \qquad \qquad \qquad  \qquad \qquad \qquad \qquad \qquad \qquad + \tau^{\left (\f{1}{2}+\delta_1\right )  ( \ell+ n-1 )} \|w_1 - w_2\|_{L_t^\infty H_x^1} \Big).
				\end{split}
			\end{align}		
		\end{subequations}
		Assuming $(\eta_i,w_i)\in B_\tau(I)$, $i=1,2$, in \cite{MW} the authors used these estimates to rigorously prove the contraction bounds 
		\begin{align}\label{contraction_bounds_H}
			\| H_i^{\eta_1} - H_i^{\eta_2} \|_{L_t^\infty} \lesssim \tau^{\nu} \| (\eta_1,w_1) - (\eta_2, w_2) \|_{X(I)}
		\end{align}
		for all cubic terms, uniformly for a common $\nu>0$. The contraction bounds for the quintic terms use the exact same estimates, and can be shown to satisfy \eqref{contraction_bounds_H} for the same $\nu$. We omit the details. This completes the proof for the $\cM_1$ equation.

		For the $\cM_2$ equation \eqref{w_bound_equation}, after expanding the integrand and using the triangle inequality, we can bound individual terms using the Strichartz estimates \eqref{strichartz_estimate} with $(\tilde{p},\tilde{q})=(\infty,2)$ or $(4,\infty)$. Each term is then controlled using the $L^\infty_t$ norm of individual factors. Hence, similar to the prior calculation for the $\cM_1$ equation, we may use \eqref{rules1_contraction} to discard all (relatively smaller) terms involving $|\eta|,\al,\be$. Indeed, it follows from \eqref{rules1_contraction} that we obtain the following leading order terms in the integrand:
		\begin{align}
			|F_b(\tilde \sigma +\eta) - F_b(\tilde\sigma)| &= \cO(\tilde A^2 |\eta| \chi + h \tilde A^4 |\eta| \chi),   \label{W_Fb} \\
			F_R( \tilde{\sigma} +\eta;  \tilde{R}+w, \overline{\tilde{R}+w}) &= \sum_{i=1}^{3} \tilde A^{3-i} (\tilde R + w)^i \chi + h \sum_{i=1}^{5} \tilde A^{5-i} (\tilde R + w)^i \chi, \label{W_FR} \\
			|v(\tilde\sigma+\eta) - v(\tilde\sigma)| &= \cO \left ( \tilde A |\eta| + |\eta|^2 + h( \tilde A^3 |\eta| + \tilde A^2 |\eta|^2 + \tilde A |\eta| ^3 + |\eta| ^4) \right ),  \label{W_v}\\
			G_\theta(\tilde\sigma+\eta;  \tilde{R}+w, \overline{\tilde{R}+w})(\tilde R + w)&=  \Bigg[ \sum_{i=1}^{3} \tilde A^{2-i} \left \langle \chi, (\tilde R + w)^i \right \rangle + h \sum_{i=1}^{5} \tilde A^{4-i} \left \langle \chi, (\tilde R + w)^i \right \rangle \Bigg] (\tilde R + w) \label{W_Gtheta}.
		\end{align}
		After expanding all brackets, we denote the terms of cubic order across \eqref{W_Fb}--\eqref{W_Gtheta} by $W_i^w$, e.g.
		\begin{align*}
			\int_{0}^{t} e^{-i H_L(t-s) + i\Om_0(t-s) - i \int_{s}^{t} \tilde{v}(r) dr}P_c\bigg [ \tilde{A}^2 |\eta| \, \chi&
			+  \tilde A^2 \tilde R\chi + \tilde A^2 w\chi + \tilde A \tilde R w \,\chi + \dots  
			\bigg ]ds
			\eqqcolon W^w_{1} + W^w_{2} + W^w_{3} + W^w_{4} + \dots
		\end{align*}
		Again, the authors in \cite{MW} show that the terms of largest order amongst the $W_i^i$ satisfy the pointwise estimates
		\begin{equation}\label{W_i_constraints}
			\| W_i^w \|_{\stric} \lesssim \tau^{\f{1}{2}+\delta_1}.
		\end{equation}
		We note here that enforcing \eqref{W_i_constraints} in fact requires some stricter conditions than in \eqref{inequalities_MW10}. Indeed, with $W_2^w, W_4^w$ defined as above, 
		using \eqref{required_strichartz_estimates}, as well as that $\| \tilde{R}(\cdot,t)\chi \|_{W_x^{1,1}} \lesssim \|\tilde{R}(\cdot,t) \|_{H_x^1}$ by Cauchy-Schwarz, and \cref{prop_Rtilde_bounds}, we obtain:
		\begin{equation}
			\| W_2^w \|_{\stric} \lesssim \big\|\tilde{A}^2  \tilde{R}\,\chi \big \|_{L_t^{\f{4}{3}} W_x^{1,1}} 
			\lesssim \tau^\gamma \big\| \tilde{R} \big \|_{L_t^{\f{4}{3}} H_x^{1}} 
			\leq \tau^\gamma |I|^{\f{3}{4}} \| \tilde{R} \|_{L_t^\infty H_x^1} 
			\lesssim \tau^\gamma |I|^{\f{3}{4}} |I|^{\f{3}{4}} \tau^{\f{3\gamma}{2}} 
			\lesssim \tau^{\f{7\gamma}{4}  -\f{3}{4}- \f{3\e}{2}}.
		\end{equation}
		On the other hand, the term $W_4^w$ is controlled using \eqref{required_strichartz_estimates} with $\left (\tilde{p}', \tilde{q}' \right )= \left (1,2\right )$:
		\begin{align}
			\| W_4^w \|_{\stric} &\lesssim \big\|\tilde{A}  \tilde{R} w \chi \big \|_{L_t^{1} H_x^{1}} \lesssim \tau^{\f{\gamma}{2}} \|w\|_{L_t^\infty H_x^1} \|\tilde R\|_{L_t^\infty H_x^1} |I| \lesssim \tau^{\f{\gamma}{2}}  |I|^{\f{7}{4}} \tau^{\f{3\gamma}{2}} \|w\|_{L_t^\infty H_x^1} \lesssim \tau^{\f{9\gamma}{8} -\f{7}{8} -\f{7\e}{4}} \|w\|_{L_t^\infty H_x^1} .
		\end{align}
		Thus, solving the resulting inequalities one can ensure that these terms satisfy the pointwise bounds \eqref{W_i_constraints} provided 
		\begin{equation}\label{w_constraints_stricter}
			W_2: \gamma > \f{5}{7} + \f{6\e}{7} + \f{4\delta_1}{7}, \qquad W_4: \gamma > \f{7}{9}+\f{14\e}{9}.
		\end{equation}
		These inequalities do not automatically follow from \eqref{inequalities_MW10}. A complete list of independent constraints is thus:
		\begin{align}\label{final_constraints}
			\delta_1 > \f{1-\gamma}{2} + \e, 
			\qquad  \gamma  > \f{1}{2} + \delta_1+ \e,
			\qquad \gamma > \f{5}{7} + \f{4\delta_1}{7} + \f{6\e}{7}, 
			\qquad \gamma > \f{7}{9}+\f{14\e}{9}.
		\end{align}
		Under \eqref{final_constraints}, it follows that the bounds \eqref{W_i_constraints} hold for all cubic terms appearing in \eqref{w_bound_equation}. It remains to show that quintic terms are bounded by cubic terms. The argument trivially follows from \eqref{smaller_than_one}, \eqref{higher_power_bounds}. Indeed, for the terms appearing in \eqref{W_Fb} and \eqref{W_v} we have
		\begin{align}
			&\cO(\tilde A^2 |\eta| \chi + h \tilde A^4 |\eta| \chi) = \cO(\tilde A^2 |\eta| \chi ),  \\
			&\cO \left ( \tilde A |\eta| + |\eta|^2 + h( \tilde A^3 |\eta| + \tilde A^2 |\eta|^2 + \tilde A |\eta| ^3 + |\eta| ^4) \right ) = \cO\left ( \tilde A |\eta|  \right ).
		\end{align}
		For the terms in \eqref{W_FR}, in proving the pointwise bounds \eqref{W_i_constraints} one requires estimates of the form, for non-negative integers $k,m,n$ with $k+m+n = 3$ or $5$, 
		\begin{align}\label{W7_10}
			\begin{split}
				\| \tilde A^k \tilde{R}^{m}w^n \chi \|_{L_t^1 H_x^1}
				\lesssim 
				\begin{cases}
					\displaystyle
					\|\tilde A \|_\Lt^k \|\tilde{R}\|_{L_{t,x}^\infty}^{m-1}
					\|\tilde{R}\|_{L_t^\infty H_x^1}
					\|w\|_{L_t^\infty H_x^1}^{n}|I|,
					& m\geq 1. 
					\\[2mm]
					\displaystyle
					\|\tilde A \|_\Lt^k \|w\|_{L_t^\infty H_x^1}^{n}|I|,
					& m=0.\ 
				\end{cases}
			\end{split}
		\end{align}
		Now using \eqref{W7_10} in conjunction with \eqref{higher_power_bounds}, it follows that quintic terms in \eqref{W_FR} are bounded from above by expressions that bound the cubic terms. Thus, all quintic terms in \eqref{W_FR} satisfy the pointwise bounds \eqref{W_i_constraints}. Finally, for the quintic terms in \eqref{W_Gtheta}, note that in proving the bound \eqref{W_i_constraints} for the terms in \eqref{W_Gtheta}, one uses the estimates
		\begin{equation}
			\| \tilde A^k \langle \chi, \tilde R^m w^n\rangle f \|_{L_t^1 H_x^1} \lesssim  
			\begin{cases}
				\|\tilde  A\|_{L_t^\infty}^{k}
				\|\tilde R\|_{L^\infty_{t,x}}^{m}
				\|f\|_{L_t^\infty H_x^1} |I|, & n=0,\\[2pt]
				\|\tilde  A\|_{L_t^\infty}^{k}
				\|\tilde R\|_{L^\infty_{t,x}}^{m}
				\| f\|_{L_t^\infty H_x^1}\|w\|_{L_t^\infty H_x^1}^{n} |I|, & n\ge1,
			\end{cases}
		\end{equation}
		for $ k\ge-1$, $m+n\ge1$, and $k+m+n=2$ or $4$, and $f\in\{\tilde R,w\}$. Note that in the case $k=-1$, we used \eqref{tau_critical_regime} and \eqref{amplitude_bounds} to conclude that $\tilde A^2 = \tau^{\gamma} + \cO(\tau)$, hence $c\tau^{\f{\gamma}{2}} \leq \tilde{A} \leq C \tau^{\f{\gamma}{2}}$ uniformly in $t$ for some $C>c >0$. Thus $\| \tilde A^{-1} \|_\Lt \lesssim \| \tilde A \|^{-1}_\Lt$. Again, in conjunction with \eqref{higher_power_bounds}, it follows that quintic terms satisfy \eqref{W_i_constraints}. This completes the proof of the pointwise bounds required for statement (1) in the proposition for the cubic-quintic problem. For the contraction bounds, note that similar Lipschitz-type estimates \eqref{eta_w_lipschitz_bounds} also hold in the Strichartz norm. Therefore, as in \cite{MW}, one can show
		\begin{equation}
			\| W_i^{w_1} - W_i^{w_2} \|_{\stric} \lesssim \tau^{\mu} \| (\eta_1,w_1) - (\eta_2, w_2) \|_{X(I)},
		\end{equation}
		for the cubic terms $W_i^w$ for a common $\mu>0$. Again, the proof carries over to the quintic terms using the exact same estimates. We omit the details. This completes the proof of both statements (1) and (2) in the proposition.
	\end{proof}
	
	\begin{proof}[Proof of \cref{thm:main_theorem}]
		The leading order dispersive term $\tilde{R}$ is controlled as per \cref{prop_Rtilde_bounds}. The proof of the existence of a shadowing solution \eqref{shadowing_soln} satisfying the estimate \eqref{eta_w_bound_theorem} follows immediately from \cref{prop_contraction_mapping}; indeed, such solution is the unique fixed point of the contraction mapping $(\eta,w) \mapsto \cM(\eta,w)$ describing the right hand side of the system of integral equations \eqref{integral_system_eqns}. Having solved for $\eta$ and $w$, the Duhamel representations of \(\widetilde R\) in \eqref{R_tilde_integral_form} and \(w\) in \eqref{w_integral_eqn} give \(R=\widetilde R+w\in C(I;H^1)\). It follows that the right-hand sides of \eqref{64a} and \eqref{64c} are continuous in time, i.e. \(\eta,\theta\in C^1(I)\).
	\end{proof}

	\section{Numerical comparison with the PDE bifurcation structure}
	\label{sec:numerics}
	\begin{figure}
		\begin{center}
			\subfigure{\includegraphics[width = 8.5cm]{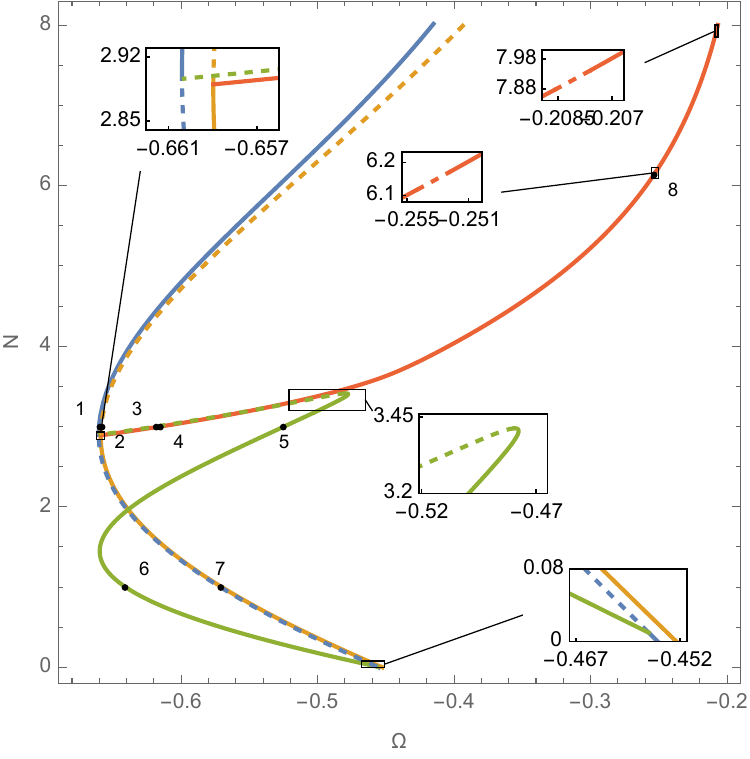}}
		\end{center}
		\caption{Bifurcation diagram for standing wave solutions to the full PDE \eqref{NLSGP_original} with $h=1$, $g=-1$ and potential $V$ given by \eqref{V_x_step_double_well_potential}, where standing waves have squared $L^2$-norm $\cN$ and temporal frequency $\Omega$. The blue branch corresponds to the family of symmetric states; the orange branch the antisymmetric states; and the green and red branches the two families of asymmetric states. A solid branch is stable while dashed is unstable. For comparison, the corresponding bifurcation diagram for the reduced ODE system is shown in \cref{fig_bifurcation_diagram_reduced_system}. For plots of the squared-amplitude profiles of the standing waves and their linearized spectra at the sample points indicated, see \cref{fig_waves_and_spectra}. }
		\label{fig_full_bif_diag_w_insets_PDE}
	\end{figure}

	We conclude our work with numerical computations of the bifurcation structure of nonlinear bound states in the NLS/GP equation \eqref{NLSGP_original}. We observe that the bifurcation structure of the ODE system \eqref{reduced_ODE_sys_rotating_frame} accurately predicts that of the full PDE for small power; at greater $N$, agreement appears to improve for larger values of $h$.

	We compute stationary solutions satisfying \eqref{SWE} using Newton’s method implemented in {\it Mathematica} and verified using bifurcation tools in {\it QGLab} \cite{goodman2025qglab}. Specifically, we use a centered finite-difference discretization of the equation on the spatial interval $[-20,20]$ with grid spacing $\Delta x = 0.05$ and Dirichlet conditions at the endpoints. We track solution branches using natural parameter continuation in $\Omega$, employing pseudo-arclength continuation to follow branches through folds where  $\Omega$ ceases to locally uniquely determine the branch. 
	\begin{figure}[tbhp]
		\begin{center}
			\subfigure{\includegraphics[width = 10.5cm]{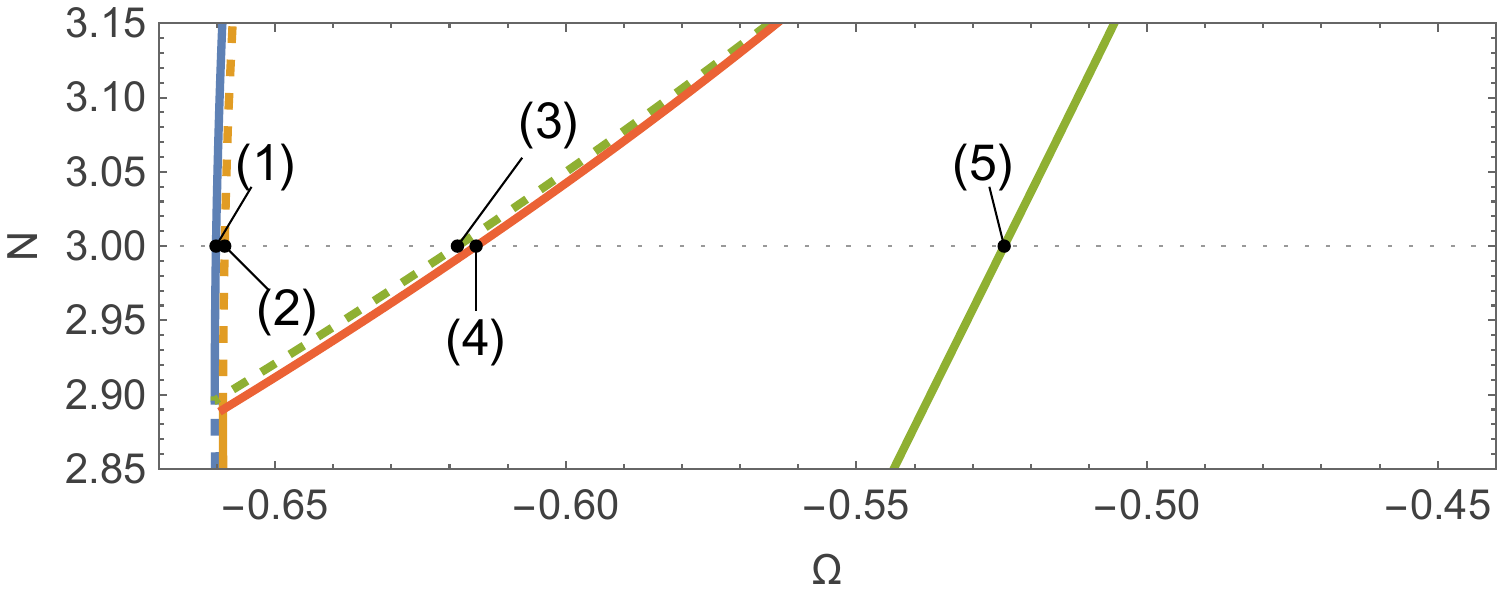}}\\
			\subfigure{\includegraphics[width = 7.5cm]{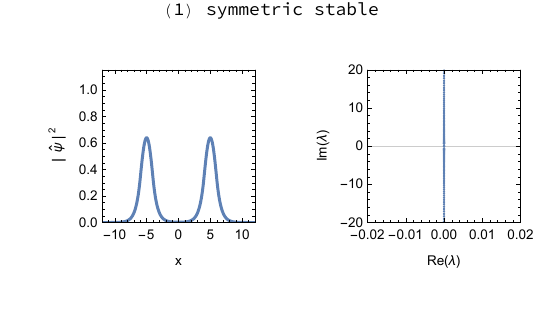}}
			\subfigure{\includegraphics[width = 7.5cm]{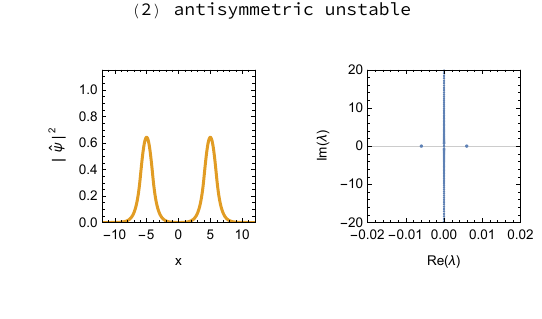}}
			\subfigure{\includegraphics[width = 7.5cm]{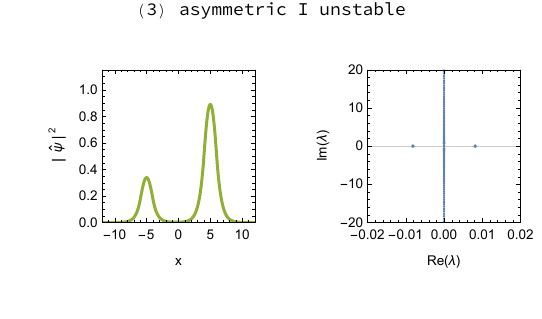}}
			\subfigure{\includegraphics[width = 7.5cm]{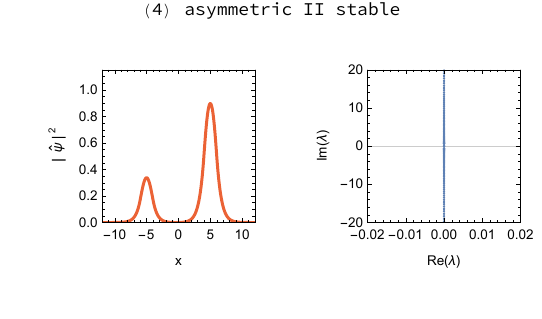}}
			\subfigure{\includegraphics[width = 7.5cm]{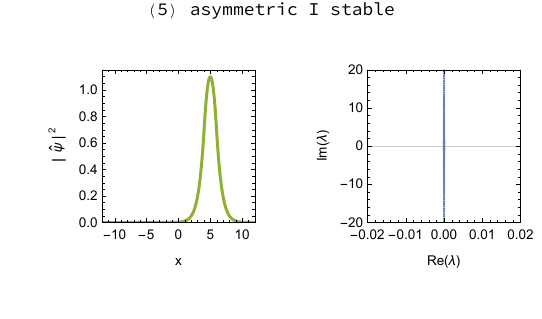}}
			\subfigure{\includegraphics[width = 7.5cm]{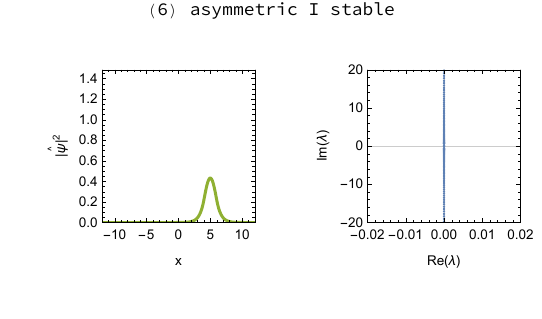}}
			\subfigure{\includegraphics[width = 7.5cm]{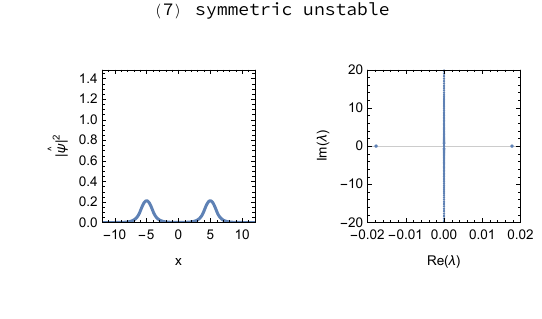}}
			\subfigure{\includegraphics[width = 7.5cm]{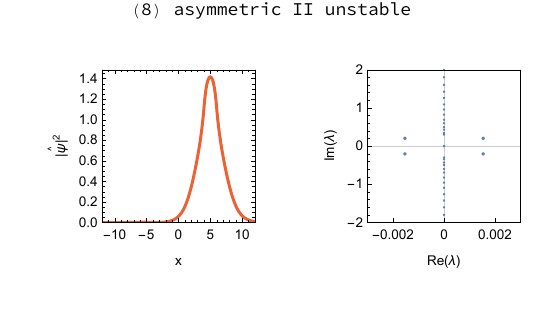}}
		\end{center}
		\vspace{-4mm}
		\caption{Zoom in of the bifurcation diagram in \cref{fig_full_bif_diag_w_insets_PDE} around $N=3$, as well as squared-amplitude profiles $|\hat\psi|^2$ and their associated linearized spectra of standing wave solutions to \eqref{NLSGP_original} (with $g=-1, h=1$ and $V(x)$ given by \eqref{V_x_step_double_well_potential}). States (1)--(5) are indicated in the zoom-in, while states (6), (7) ($N=1$) and (8) ($N=6.15$) are indicated in \cref{fig_full_bif_diag_w_insets_PDE}.}
		\label{fig_waves_and_spectra}
	\end{figure}
	Linear stability of the solutions is determined numerically by computing eigenvalues of the (discretized) linearized operator. Precisely, we consider perturbations of the form
	\begin{align*}
		\psi(x,t) = \left(\hat\psi + \epsilon\big ( u(x)+iv(x) \big )e^{\lambda t} \right)e^{-i\Omega t}
	\end{align*}
	around a stationary solution $\hat\psi$.  This yields the eigenvalue problem
	\begin{eqnarray}\label{evp_old_notes}
		\cL \begin{pmatrix}
			u \\ v
		\end{pmatrix}
		= \lambda
		\begin{pmatrix}
			u \\ v
		\end{pmatrix}, 
		\qquad \cL = \begin{pmatrix}
			0 & L_- \\
			- L_+ & 0 
		\end{pmatrix}, 
		\label{evps}
	\end{eqnarray}
	where 
	\begin{align}
		\begin{pmatrix}
			u \\ v
		\end{pmatrix} \in \dom(\cL) =  H^2(\R) \oplus H^2(\R), \qquad 
		\begin{cases}
			L_- = -\p_{xx} + V(x) - \Omega -  \hat\psi^2 +  h\hat \psi^4, \\
			L_+ = -\p_{xx} + V(x) - \Omega - 3 \hat\psi^2 + 5 h\hat \psi^4.
		\end{cases}
	\end{align}
	Owing to the Hamiltonian structure of $\cL$, its spectrum is symmetric with respect to the real and imaginary axes in the complex plane. Thus, instability of $\hat\psi$ is guaranteed by the existence of any eigenvalue $\lambda$ of \eqref{evp_old_notes} with $\Re (\lambda) \neq 0$.

	We present the bifurcation diagram in the $\Omega \cN$-plane in \cref{fig_full_bif_diag_w_insets_PDE}. Solution branches corresponding to the family of symmetric (blue) and antisymmetric (orange) states emanate from $\Omega = \Omega_0 \approx -0.455$ and $\Omega=\Omega_1\approx -0.452$ at $\cN=0$, which correspond to the ground and first-excited states of $H_L$. As in the reduced system of ODEs, both families of states emerge as stable solutions; as $\cN$ increases, the symmetric family destabilizes in a symmetry-breaking bifurcation, at which point a family of stable asymmetric (I) states (green branch) bifurcates into existence. As $\cN$ increases further, this asymmetric family undergoes two folds; immediately after the second, the family destabilizes where, locally, $\de{\cN}{\Omega}=0$. The unstable branch then decreases in $\cN$ as $\Om$ decreases, finally reconnecting to the symmetric branch. At this point the symmetric branch stabilizes, and  remains stable for all higher values of $\cN$. On the other hand, the antisymmetric branch remains stable for all small $\cN$, and destabilizes at a critical value $\cN$ ($\approx 2.89$), remaining unstable for all $\cN$ thereafter. At the bifurcation point, a second branch of stable asymmetric solutions (red) bifurcates into existence. This branch increases in $\cN$ value for increasing $\Om$; it remains stable for almost all $\cN$ for which it exists, save for two  windows of instability near  $\cN \approx 6.15, 7.90$ arising due to Hamiltonian-Hopf bifurcations. To better understand solution profiles on the branches, in \cref{fig_waves_and_spectra} we plot standing wave (amplitude squared) profiles at representative points in the bifurcation diagram and associated linearized spectra. Here, points (1)--(5) all have $\cN=3$, while points (6), (7), (8) (with powers $\cN=1,1,6.15$) are indicated in \cref{fig_full_bif_diag_w_insets_PDE}.  On both the asymmetric I and II (green and red) branches, profiles become concentrated in one of the wells as  the power is increased.

\begin{figure}
		\begin{center}
			\subfigure[]{\includegraphics[width = 0.296\linewidth]{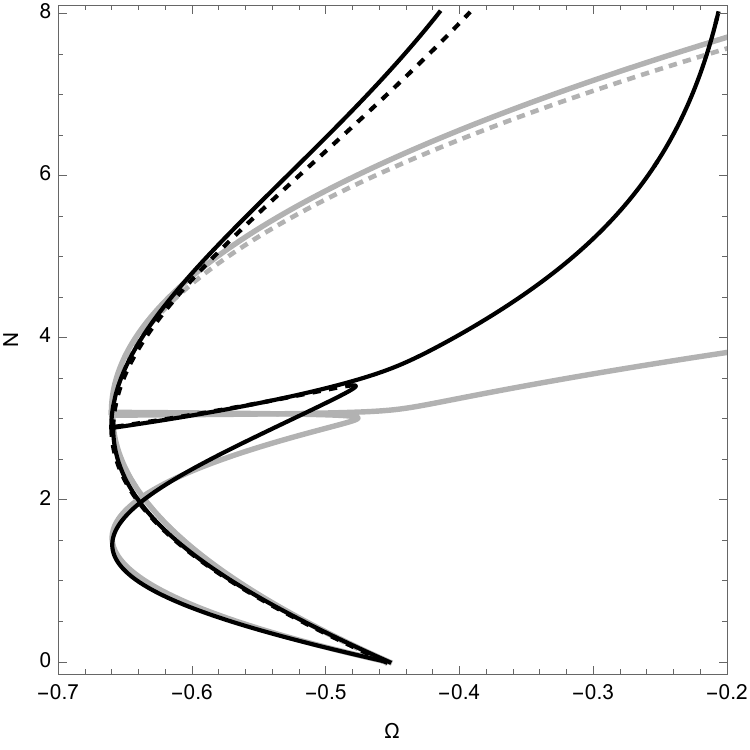}}
			\subfigure[]{\includegraphics[width = 0.305\linewidth]{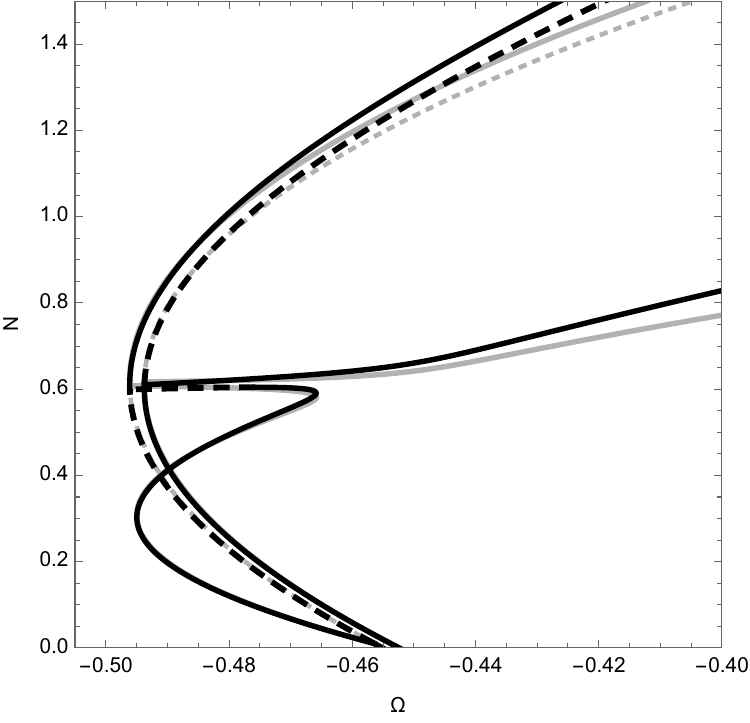}}
		\end{center}
		\caption{Comparison of the bifurcation diagrams for nonlinear bound states of the full PDE \eqref{NLSGP_original} (black) and for the fixed points of the reduced system of ODEs \eqref{NLS_rotating_reduced_system_K} (grey) for (a) $h=1$ and (b) $h=5$. The remaining parameters are as in \cref{fig_full_bif_diag_w_insets_PDE} in both cases. 
		}
		\label{fig_comparison_BDs}
	\end{figure}

	In \cref{fig_comparison_BDs}, we compare the bifurcation diagrams of the full PDE \eqref{NLSGP_original} (black) and the reduced ODE system \eqref{NLS_rotating_reduced_system_K} (grey) for \(h=1\) and \(h=5\). In accordance with \cite{KKSW} and our shadowing result, the coupled mode approximation captures the full system very well at small power. At large power the approximation deviates rather rapidly. While the reduced system reproduces the qualitative structure of the symmetry-breaking and symmetry-restoring bifurcations of the full PDE, it does not capture the full stability structure. In particular, it does not capture the numerically obtained destabilization of asymmetric family I or the Hamiltonian–Hopf instability windows on family II. As \cref{fig_comparison_BDs} suggests, increasing \(h\) from 1 to 5 moves the higher-power bifurcations to lower \(N\) and improves agreement.

	\section*{Use of AI tools declaration}
	
	AI was used as an auxiliary tool in the preparation of this manuscript, including for language editing, checking mathematical calculations, discussing aspects of the mathematical arguments, and generating code for numerical computations. All numerical code was executed locally and independently verified by the authors. The authors have independently verified the mathematical and numerical content of the manuscript and take full responsibility for the results and conclusions presented in this work.

	\appendix
	\crefalias{section}{appendix}
	
	\section{Error terms for the finite-dimensional ansatz}
	\label{sec:appendix_error_terms}
	The projections appearing in the error terms \eqref{error_vector} are given by
	\begin{align*}
		\begin{split}
			\pi_0 F_R(\al&,\be,A; R, \overline{R}) = -\Big[
			2 A^2 \langle \psi_0^3, R \rangle 
			+ 4 A \langle  \alpha \psi_0^2 \psi_1, R \rangle 
			+ 2  (\alpha^2 + \beta^2) \langle  \psi_0 \psi_1^2, R \rangle 
			- 3hA^4  \langle  \psi_0^5, R \rangle
			- 3h(\alpha^2 + \beta^2)^2  \langle  \psi_1^4 \psi_0, R\rangle  \\
			&  - 6h A^2 (\alpha^2 - \beta^2) \langle \psi_0^3 \psi_1^2, R \rangle
			- 12 h A^3 \alpha \langle \psi_0^4 \psi_1, R \rangle- 12 h A (\alpha^3 + \alpha\beta^2) \langle \psi_0^2 \psi_1^3, R \rangle 
			- 12h A^2 (\alpha^2 + \beta^2) \langle \psi_0^3 \psi_1^2, R \rangle \Big]  \\
			&-\big[ A^2 \langle \psi_0^3, \bar{R} \rangle 
			+ (\alpha + i \beta)^2 \langle \psi_0 \psi_1^2, \bar{R} \rangle
			+ 2 A (\alpha + i \beta)\langle \psi_0^2 \psi_1, \bar{R} \rangle  - 2h A^4 \langle \psi_0^5, \bar{R} \rangle \\
			& \qquad
			- 2h (\alpha^2 + \beta^2) (\alpha + i \beta)^2 \langle \psi_0 \psi_1^4, \bar{R} \rangle
			- 2h A^3 (\alpha - i \beta) \langle \psi_0^4 \psi_1, \bar{R} \rangle  
			- 2h A (\alpha + i \beta)^3 \langle \psi_0^2 \psi_1^3, \bar{R} \rangle   \\
			& \qquad
			- 12h A^2 \alpha (\alpha + i \beta) \langle \psi_0^3 \psi_1^2, \bar{R} \rangle
			- 6h A^3 (\alpha + i \beta) \langle \psi_0^4 \psi_1, \bar{R} \rangle 
			- 6h A (\alpha^2 + \beta^2) (\alpha + i \beta) \langle \psi_0^2 \psi_1^3, \bar{R} \rangle
			\big] \\
			&-\big[ A \langle \psi_0^2, R^2 \rangle + (\alpha - i \beta) \langle \psi_0 \psi_1 , R^2 \rangle - 3 h A (\alpha - i \beta)^2 \langle \psi_0^2 \psi_1^2 , R^2 \rangle - 3 h A^2 (\alpha + i \beta) \langle \psi_0^3 \psi_1 , R^2\rangle  \\
			&\qquad -3 h A^3 \langle \psi_0^4 , R^2\rangle - 3 h (\alpha^2 + \beta^2) (\alpha - i \beta) \langle \psi_0 \psi_1^3 , R^2\rangle - 6 h A^2 (\alpha - i \beta) \langle \psi_0^3 \psi_1 , R^2 \rangle - 6 h A (\alpha^2 + \beta^2) \langle \psi_0^2 \psi_1^2 , R^2\rangle \big] \\
			&- \big[ 2 A \langle \psi_0^2, |R|^2 \rangle + 2 (\alpha + i \beta) \langle \psi_0 \psi_1, |R|^2 \rangle - 6 h A^2 (\alpha - i \beta) \langle \psi_0^3 \psi_1 , |R|^2\rangle \\
			&\qquad -6 h A (\alpha + i \beta)^2 \langle \psi_0^2 \psi_1^2 , |R|^2 \rangle - 6 h A^3 \langle \psi_0^4 , |R|^2 \rangle - 6 h (\alpha^2 + \beta^2) (\alpha + i \beta) \langle \psi_0 \psi_1^3 , |R|^2\rangle  \\
			&\qquad -12 h A^2 (\alpha + i \beta) \langle \psi_0^3 \psi_1 , |R|^2 \rangle - 12 h A (\alpha^2 + \beta^2) \langle \psi_0^2 \psi_1^2 , |R|^2\rangle\big] \\
			& - \big[ \langle \psi_0, |R|^2 R \rangle - 6 h A^2 \langle \psi_0^3 , |R|^2 R \rangle - 6 h (\alpha^2 + \beta^2) \langle \psi_0 \psi_1^2 , |R|^2 R \rangle - 12 h A \alpha \langle \psi_0^2 \psi_1 , |R|^2 R\rangle \big] \\
			&+\left[ h A^3 \langle \psi_0^4 , \bar{R}^2 \rangle + 3 h A^2 (\alpha + i \beta) \langle \psi_0^3 \psi_1 , \bar{R}^2 \rangle + 3 h A (\alpha + i \beta)^2 \langle \psi_0^2 \psi_1^2 , \bar{R}^2 \rangle + h (\alpha + i \beta)^3 \langle \psi_0 \psi_1^3 , \bar{R}^2 \rangle \right] \\
			& + \left[ h A^2 \langle \psi_0^3 , R^3 \rangle + h (\alpha - i \beta)^2 \langle \psi_0 \psi_1^2 , R^3 \rangle + 2 h A (\alpha - i \beta) \langle \psi_0^2 \psi_1 , R^3 \rangle\right] \\
			& + \left[ 3 h A^2 \langle \psi_0^3 , |R|^2 \bar{R} \rangle + 3 h (\alpha + i \beta)^2 \langle \psi_0 \psi_1^2 , |R|^2 \bar{R} \rangle + 6 h A (\alpha + i \beta) \langle \psi_0^2 \psi_1 , |R|^2 \bar{R} \rangle\right] \\
			& + \left[ 3 h A \langle \psi_0^2 , |R|^4 \rangle + 3 h (\alpha + i \beta) \langle \psi_0 \psi_1 , |R|^4 \rangle \right] + \left [  2h A \left \langle \psi_0^2, |R|^2 R^2   \right \rangle + 2h (\al - i \be) \left  \langle \psi_1\psi_0, |R|^2 R^2 \right \rangle    \right ] +
			\left[ h \langle \psi_0 , |R|^4 R\rangle\right],
		\end{split}
	\end{align*}
	\begin{align*}
		\pi_1 F_R(\al&,\be,A; R,\overline{R}) =-\big[ 2 A^2\langle \psi_0^2\psi_1, R \rangle 
		+ 4 A \alpha \langle \psi_0 \psi_1^2, R \rangle
		+ 2 (\alpha^2 + \beta^2) \langle \psi_1^3, R \rangle
		- 3h A^4 \langle \psi_0^4\psi_1, R \rangle
		- 3h (\alpha^2 + \beta^2)^2 \langle \psi_1^5, R \rangle  \\
		&  - 6h A^2 (\alpha^2 - \beta^2) \langle \psi_0^2 \psi_1^3, R \rangle
		- 12 h A^3 \alpha \langle \psi_0^3 \psi_1^2, R \rangle  - 12 h A (\alpha^3 + \alpha\beta^2) \langle \psi_0 \psi_1^4, R \rangle
		- 12h A^2 (\alpha^2 + \beta^2) \langle \psi_0^2 \psi_1^3, R \rangle \Big] \\
		&-\big[ A^2 \langle\psi_0^2\psi_1, \bar{R} \rangle
		+ (\alpha + i \beta)^2 \langle \psi_1^3, \bar{R} \rangle
		+ 2 A (\alpha + i \beta) \langle \psi_0 \psi_1^2, \bar{R} \rangle  - 2h A^4 \langle \psi_0^4 \psi_1, \bar{R}\rangle \\
		&\qquad - 2h (\alpha^2 + \beta^2) (\alpha + i \beta)^2 \langle \psi_1^5, \bar{R} \rangle 
		- 2h A^3 (\alpha - i \beta) \langle \psi_0^3 \psi_1^2, \bar{R} \rangle
		- 2h A (\alpha + i \beta)^3 \langle \psi_0 \psi_1^4, \bar{R} \rangle\\
		& \qquad
		- 12h A^2 \alpha (\alpha + i \beta) \langle \psi_0^2 \psi_1^3, \bar{R} \rangle  - 6h A^3 (\alpha + i \beta) \langle \psi_0^3 \psi_1^2, \bar{R} \rangle
		- 6h A (\alpha^2 + \beta^2) (\alpha + i \beta) \langle \psi_0 \psi_1^4, \bar{R} \rangle\big] \\
		& - \big[ A \langle \psi_0 \psi_1, R^2 \rangle + (\alpha - i \beta) \langle \psi_1^2 , R^2 \rangle - 3 h A (\alpha - i \beta)^2 \langle \psi_0 \psi_1^3 , R^2 \rangle - 3 h A^2 (\alpha + i \beta) \langle \psi_0^2 \psi_1^2 , R^2\rangle \\
		&  \qquad   - 3 h A^3 \langle \psi_0^3 \psi_1 , R^2\rangle - 3 h (\alpha^2 + \beta^2) (\alpha - i \beta) \langle \psi_1^4 , R^2\rangle 
		  -6 h A^2 (\alpha - i \beta) \langle \psi_0^2 \psi_1^2 , R^2 \rangle - 6 h A (\alpha^2 + \beta^2) \langle \psi_0 \psi_1^3 , R^2\rangle \big] \\
		&    -\big[ 2 A \langle \psi_0 \psi_1, |R|^2 \rangle + 2 (\alpha + i \beta) \langle \psi_1^2, |R|^2 \rangle - 6 h A^2 (\alpha - i \beta) \langle \psi_0^2 \psi_1^2 , |R|^2\rangle\\
		& \qquad   - 6 h A (\alpha + i \beta)^2 \langle \psi_0 \psi_1^3 , |R|^2 \rangle - 6 h A^3 \langle \psi_0^3 \psi_1 , |R|^2 \rangle - 6 h (\alpha^2 + \beta^2) (\alpha + i \beta) \langle \psi_1^4 , |R|^2\rangle \\
		&  \qquad  - 12 h A^2 (\alpha + i \beta) \langle \psi_0^2 \psi_1^2 , |R|^2 \rangle - 12 h A (\alpha^2 + \beta^2) \langle \psi_0 \psi_1^3 , |R|^2\rangle\big] \\
		&    -\left[ \langle \psi_1, |R|^2 R \rangle - 6 h A^2 \langle \psi_0^2 \psi_1 , |R|^2 R \rangle - 6 h (\alpha^2 + \beta^2) \langle \psi_1^3 , |R|^2 R \rangle - 12 h A \alpha \langle \psi_0 \psi_1^2 , |R|^2 R\rangle \right] \\
		&   + \left[ h A^3 \langle \psi_0^3 \psi_1 , \bar{R}^2 \rangle + 3 h A^2 (\alpha + i \beta) \langle \psi_0^2 \psi_1^2 , \bar{R}^2 \rangle + 3 h A (\alpha + i \beta)^2 \langle \psi_0 \psi_1^3 , \bar{R}^2 \rangle + h (\alpha + i \beta)^3 \langle \psi_1^4 , \bar{R}^2 \rangle \right] \\
		&   + \left[ h A^2 \langle \psi_0^2 \psi_1 , R^3 \rangle + h (\alpha - i \beta)^2 \langle \psi_1^3 , R^3 \rangle + 2 h A (\alpha - i \beta) \langle \psi_0 \psi_1^2 , R^3 \rangle\right] \\
		&   + \left[ 3 h A^2 \langle \psi_0^2 \psi_1 , |R|^2 \bar{R} \rangle + 3 h (\alpha + i \beta)^2 \langle \psi_1^3 , |R|^2 \bar{R} \rangle + 6 h A (\alpha + i \beta) \langle \psi_0 \psi_1^2 , |R|^2 \bar{R} \rangle\right] \\
		&  + \left[ 3 h A \langle \psi_0 \psi_1 , |R|^4 \rangle + 3 h (\alpha + i \beta) \langle \psi_1^2 , |R|^4 \rangle \right] + \left [  2h A \left \langle \psi_0 \psi_1, |R|^2 R^2   \right \rangle + 2h (\al - i \be) \left  \langle \psi_1^2, |R|^2 R^2 \right \rangle    \right ]
		+ \left[ h \langle \psi_1 , |R|^4 R\rangle\right].
	\end{align*}

	\section{Linearization of the finite dimensional reduced system }\label{sec:appendix_linearisation}

	Linearizing \eqref{NLS_rotating_reduced_system_K} leads to the system \eqref{linearised_system}, where
	\begin{align*}
		\begin{split}
			B_{11}
			&=2\alpha_*\beta_*\Bigl[
			3K_{22}-K_{04}
			+2h(3K_{24}-5K_{42})A_*^2
			+2h(K_{06}-5K_{24})\alpha_*^2
			+2h(K_{06}-3K_{24})\beta_*^2
			\Bigr],
			\\
			B_{12}
			&=\Omega_{10}
			+(K_{40}-K_{22})A_*^2
			+(3K_{22}-K_{04})\alpha_*^2
			+3(K_{22}-K_{04})\beta_*^2
			\\
			&\qquad
			+h(K_{42}-K_{60})A_*^4
			+2hA_*^2\Bigl(
			(3K_{24}-5K_{42})\alpha_*^2
			+3(K_{24}-K_{42})\beta_*^2
			\Bigr)
			\\
			&\qquad \qquad 
			+h(K_{06}-5K_{24})\alpha_*^4
			+6h(K_{06}-3K_{24})\alpha_*^2\beta_*^2
			+5h(K_{06}-K_{24})\beta_*^4,
			\\
			B_{13}
			&=2A_*\beta_*\Bigl[
			K_{40}-K_{22}
			+2h(K_{42}-K_{60})A_*^2
			+2h(3K_{24}-5K_{42})\alpha_*^2
			+2h(K_{24}-K_{42})\beta_*^2
			\Bigr],
			\\
			B_{21}
			&=-\Bigl[
			\Omega_{10}
			+(K_{40}-3K_{22})A_*^2
			+3(3K_{22}-K_{04})\alpha_*^2
			+(K_{22}-K_{04})\beta_*^2
			\\
			&\qquad \quad 
			+h(5K_{42}-K_{60})A_*^4
			+2hA_*^2\Bigl(
			15(K_{24}-K_{42})\alpha_*^2
			+(3K_{24}-K_{42})\beta_*^2
			\Bigr)
			\\
			&\qquad \qquad \quad 
			+5h(K_{06}-5K_{24})\alpha_*^4
			+6h(K_{06}-3K_{24})\alpha_*^2\beta_*^2
			+h(K_{06}-K_{24})\beta_*^4
			\Bigr],
			\\
			B_{22}
			&=-2\alpha_*\beta_*\left (
			K_{22}-K_{04}
			+2h(3K_{24}-K_{42})A_*^2
			+2h(K_{06}-3K_{24})\alpha_*^2
			+2h(K_{06}-K_{24})\beta_*^2
			\right ),
			\\
			B_{23}
			&=-2A_*\alpha_*\left (
			K_{40}-3K_{22}
			+2h(5K_{42}-K_{60})A_*^2
			+10h(K_{24}-K_{42})\alpha_*^2
			+2h(3K_{24}-K_{42})\beta_*^2
			\right ),
			\\
			B_{31}
			&=A_*\beta_*\left (
			-2K_{22}
			+4hK_{24}(3\alpha_*^2+\beta_*^2)
			+4hK_{42}A_*^2
			\right ),
			\\
			B_{32}
			&=A_*\alpha_*\left (
			-2K_{22}
			+4hK_{24}(\alpha_*^2+3\beta_*^2)
			+4hK_{42}A_*^2
			\right ),
			\\
			B_{33}
			&=\alpha_*\beta_*\left (
			-2K_{22}
			+4hK_{24}(\alpha_*^2+\beta_*^2)
			+12hK_{42}A_*^2
			\right ),
			\\
			B_{41}
			&=2\alpha_*\left (
			3K_{22}
			-10hK_{42}A_*^2
			-2hK_{24}(5\alpha_*^2+3\beta_*^2)
			\right ),
			\\
			B_{42}
			&=2\beta_*\left (
			K_{22}
			-2hK_{42}A_*^2
			-2hK_{24}(3\alpha_*^2+\beta_*^2)
			\right ),
			\\
			B_{43}
			&=2A_*\left ( K_{40} -2hK_{60}A_*^2 -2hK_{42}(5\alpha_*^2+\beta_*^2) \right ).
		\end{split}
	\end{align*}

	\parskip=0em
	
	\bibliographystyle{alpha}
	\bibliography{mybib}
	
\end{document}